\documentclass[11pt,letterpaper]{amsart}

\usepackage{pgfplots}
\usepgfplotslibrary{units}
\usetikzlibrary{positioning}

\usepackage{amscd,amsthm,amsfonts,amssymb,amsmath,esint}
\usepackage{amsmath,tikz-cd}
\usepackage[colorlinks=true]{hyperref}
\hypersetup{allcolors=black}
\usepackage[headings]{fullpage}
\usepackage[all]{xy}
\usepackage{mathtools}
\usepackage{enumitem}

    \newcommand{\BQ}{{\mathbb {Q}}}

     \newcommand{\BZ}{{\mathbb {Z}}}

     \newcommand{\CL}{{\mathcal {L}}}

    \newcommand{\Gal}{{\mathrm{Gal}}} \newcommand{\GL}{{\mathrm{GL}}}
    
    \newcommand{\Hom}{{\mathrm{Hom}}}

    \newcommand{\ord}{{\mathrm{ord}}}

    \newcommand{\ra}{\rightarrow}

    \theoremstyle{plain}
    \newtheorem{thm}{Theorem}[section] \newtheorem{cor}[thm]{Corollary}
    \newtheorem{lem}[thm]{Lemma}  \newtheorem{prop}[thm]{Proposition}
    \newtheorem {conj}[thm]{Conjecture}

\newtheorem*{quesunnumbered}{Question}

\theoremstyle{remark} \newtheorem{remark}[thm]{Remark}
\theoremstyle{remark} 
\theoremstyle{remark}

    \numberwithin{equation}{section}

    \newcommand{\dfn}[1]{\textsf{#1}}

\author{Wei He}
\address{Wei He: School of Mathematics and Statistics, Xi'an Jiaotong University, Xi'an 710049, P.R. China.}
\email{hewei0714@xjtu.edu.cn}
\author{Xiaojun Yan}
\address{Xiaojun Yan: Academy of Mathematics and Systems Science, Chinese Academy of Sciences, Beijing 100190, China.}
\email{xjyan95@amss.ac.cn}
\title[Cusp Distribution and $\ell$-Divisibility of $L$-Values]
{Cusp Distribution and $\ell$-Divisibility of Cyclotomic $L$-Values}
\date{}
\begin{document}
\begin{abstract}
In this paper, we study the distribution of cusps with prime-power
denominators in the fibres of finite noncongruence covers of congruence
modular curves. We formulate a conjecture on their joint equidistribution.
We also consider arithmetic applications.

Assuming joint cusp surjectivity, we determine the divisibility of
algebraic central $L$-values in cyclotomic $\mathbb Z_p$-twist families
of weight-two newforms in terms of the boundary congruence depth of
the normalized $p$-depleted modular symbol.
For $\ell\ne p$, the valuation equals this depth for every sufficiently
ramified twist. For $\ell=p$, the minimum valuation in each sufficiently
large layer differs from the depth by a bounded amount, for any $p$.
We obtain pointwise valuation formulas in the ordinary and supersingular
cases, and express the ordinary and signed supersingular $\mu$-invariants
in terms of the boundary congruence depth.
For elliptic curves, a comparison with N\'eron periods yields the
analytic $\mu$-vanishing conjectures of Greenberg and Pollack under
the same cusp surjectivity hypothesis.

The single-coordinate cusp equidistribution and surjectivity conjectures
also yield results related to the conjectures of Mazur and Rubin on
residual distributions and of Sun on homology generation, respectively.

Unconditionally, we prove single-coordinate cusp surjectivity using
arithmetic group methods, combining the congruence subgroup property
with the splitting of adelic central extensions.
This yields unconditional results on cyclotomic $L$-values and
$\mu$-invariants for $p=2,3$, residual coverage related
to the Mazur--Rubin conjecture, and single-coordinate homology generation
toward Sun's conjecture.

\end{abstract}

\maketitle
\thispagestyle{plain}
\markboth{HE and YAN}{\shorttitle}
{\hypersetup{linkcolor=red}
\tableofcontents
}

\section{Introduction}

A general principle in arithmetic geometry is that the geometry of a space
and the distribution of special cycles on it govern the arithmetic properties
of its periods. Hence, via period formulas, they also govern the arithmetic
properties of special $L$-values.
For example, see \cite{Washington1978,FerreroWashington1979} for rational
points on real tori, \cite{Hida2004} for CM points on Hilbert modular
varieties, and \cite{Vatsal2003,CornutVatsal2007} for CM points on Shimura curves and Shimura sets.
The present paper gives another instance of this principle through the
distribution of cusps in finite covers of modular curves.

More precisely, we study the distribution of cusps represented by
reduced fractions with prime-power denominators in the fibres of
certain finite abelian noncongruence covers of congruence modular curves.
We formulate a joint equidistribution conjecture and a weaker joint
surjectivity conjecture, and prove the latter in the single-coordinate
case.

We also consider three arithmetic applications: cyclotomic $L$-values and
$\mu$-invariants, residual distributions of modular symbols, and homology
generation.

These applications use period homomorphisms to identify reductions of
modular-symbol values with cusp labels in finite covers of modular curves. We first state
the cusp conjectures and the unconditional surjectivity theorem, then
describe the three applications and the methods connecting them.

\subsection{Conjectures on the distribution of cusps}\label{sec:intro-cusp-conjectures}
The questions below concern equidistribution and eventual occurrence of cusps in prescribed fibres of a finite cover.

Let $\Gamma$ be a finite-index subgroup of $\mathrm{SL}_2(\mathbb Z)$,
and let $\overline{\Gamma}$ be its congruence closure, that is, the smallest
congruence subgroup containing $\Gamma$.
Assume that $\Gamma$ is normal in $\overline{\Gamma}$ with finite abelian
quotient $\Delta=\Gamma\backslash\overline{\Gamma}$.
Suppose further that $\Gamma$ contains translation by $1$ and that
$\operatorname{Stab}_{\overline{\Gamma}}(x)\subseteq\Gamma$
for every $x\in\mathbb P^1(\mathbb Q)$.
 Let
\[
c:\Gamma\backslash\mathbb P^1(\mathbb Q)
  \longrightarrow\overline{\Gamma}\backslash\mathbb P^1(\mathbb Q)
\]
be the natural projection.\footnote{The inclusion $\Gamma\subseteq\overline{\Gamma}$ induces a finite abelian cover of
compactified modular curves with deck group $\Delta$,  which  is unramified above every cusp.}

Fix a prime $p$, an integer $r\ge1$, and units
$\alpha_1,\ldots,\alpha_r\in\mathbb Z_p^\times$.
Choose an integer $M\ge1$ with $\Gamma(M)\subseteq\overline{\Gamma}$
and an integer $s\ge\max\{1,\operatorname{ord}_p(M)\}$.
Here $\operatorname{ord}_p$ denotes the $p$-adic valuation normalized by $\operatorname{ord}_p(p)=1$. 

For a subgroup $G$ of $\mathrm{SL}_2(\mathbb Z)$ and $x\in\mathbb P^1(\mathbb Q)$, denote by ${}_G[x]$  the $G$-orbit of $x$. Fix $u_0\in\mathbb Z_p^\times$. For $n\ge s$, put
\[
U_n=\left\{u\in(\mathbb Z/p^n\mathbb Z)^\times\ \middle|\ 
u\equiv u_0\pmod{p^s}\right\}.
\]
Let $c^r:(\Gamma\backslash\mathbb P^1(\mathbb Q))^r\ra (\overline{\Gamma}\backslash\mathbb P^1(\mathbb Q))^r$ be the coordinatewise projection induced by $c$, and define $f_n: U_n\ra (\Gamma\backslash\mathbb P^1(\mathbb Q))^r$ by
\[
f_n(u)=\left({}_{{\Gamma}}\left[\frac{\alpha_i u}{p^n}\right]\right)_{i=1}^r.
\]
Here we choose an integer representative of each numerator modulo $p^n$.
The cusp class is independent of this choice because translation
by $1$ belongs to $\Gamma$.
The map $c^r\circ f_n$ is constant with value
$({}_{{\overline{\Gamma}}}[\frac{\alpha_i u_0}{p^n}])_{i=1}^r$
(see Section~\ref{sec:cusp-conjectures}).

Let 
\[
\mathcal C_n=\prod_{i=1}^r c^{-1}({}_{{\overline{\Gamma}}}[\frac{\alpha_i u_0}{p^n}]),
\]
and let
$\iota_n:\mathcal C_n\to\Delta^r$ be the bijection
$$({}_{{\Gamma}}[g_i \frac{\alpha_i u_0}{p^n}])_{i=1}^r\mapsto({}_{{\Gamma}}[g_i])_{i=1}^r,$$
where each $g_i$ belongs to $\overline{\Gamma}$ and ${}_{{\Gamma}}[g_i]$ denotes its class in $\Delta$.
Let $m_n$ and $m_\Delta$ be the  normalized counting measures on $U_n$
and $\Delta$, respectively.

\begin{conj}\label{conj:joint-cusp-equidistribution}
If $\alpha_i/\alpha_j\notin\mathbb Q$ for $i\ne j$, then
\[
\lim_{n\to\infty}\iota_{n,*}f_{n,*}m_n
=m_\Delta^{\otimes r}.
\]
\end{conj}

For applications to valuations of special $L$-values, the following
weaker surjectivity statement suffices.

\begin{conj}\label{conj:joint-cusp-coverage}
If $\alpha_i/\alpha_j\notin\mathbb Q$ for $i\ne j$, then for all sufficiently
large $n$,
\[
f_n(U_n)=\mathcal C_n .
\]
\end{conj}

\begin{remark}
The inclusion $f_n(U_n)\subset \mathcal C_n$ is immediate. If $\Gamma$ is a congruence subgroup,
the equality is trivial. In the applications where these conjectures are needed,
$\Gamma$ is noncongruence.
\end{remark}

Our main unconditional result establishes single-coordinate surjectivity
for every prime $p$.

\begin{thm}\label{thm:single-cusp-coverage}
Conjecture~\ref{conj:joint-cusp-coverage} holds for $r=1$.
\end{thm}

Its proof uses arithmetic group methods,
as outlined in Section~\ref{sec:intro-methods}.

\subsection{Applications to special L-values}\label{sec:intro-l-values}
We now apply joint cusp surjectivity to the arithmetic of cyclotomic twists
of weight-two newforms. The boundary congruence depth governs both the $\ell$-adic valuations of
algebraic central $L$-values and the $\mu$-invariants of the associated $p$-adic
$L$-functions. We treat the cases $\ell\ne p$ and $\ell=p$ separately.

\subsubsection[Questions]{\texorpdfstring{Questions}{Questions}}

Let $p$ and $\ell$ be primes, and let $f=\sum_{n\ge1}a_n(f)q^n$ be a newform of weight two, level $N$, and trivial nebentypus.
Fix an embedding $\overline{\mathbb Q}\hookrightarrow\overline{\mathbb Q}_\ell$,
and let $A$ be the ring of integers of a finite extension of $\mathbb Q_\ell$
containing the Hecke eigenvalues $a_n(f)$ of $f$.
We normalize the valuation by $\operatorname{ord}_\ell(\ell)=1$.

As in Section~\ref{sec:cyclotomic-modular-symbols}, choose an
$\ell$-primitive integral plus modular symbol
\[
F\in\operatorname{Hom}_{\Gamma_0(N)}
\bigl(A[\mathbb P^1(\mathbb Q)]^0,A\bigr)
\]
with the same Hecke eigenvalues as $f$, and let $\Omega_f^+$ be the
corresponding period.
Here the superscript $0$ denotes degree-zero divisors, and $A$ has
trivial $\Gamma_0(N)$-action.

Let $\BQ_\infty/\BQ$ be the cyclotomic $\BZ_p$-extension.
By a cyclotomic character we mean a finite-order continuous
character of $\Gal(\BQ_\infty/\BQ)$, viewed as a primitive
Dirichlet character via Artin reciprocity.
For a nontrivial cyclotomic character $\chi$ of conductor $p^n$, write
\[
\tau(\chi)=\sum_{a\in(\mathbb Z/p^n\mathbb Z)^\times}
\chi(a)e^{2\pi i a/p^n}
\]
for its Gauss sum. The algebraic central $L$-value
\begin{equation}\label{eq:algebraic-twisted-value}
L^{\mathrm{alg}}(1,f\otimes\chi^{-1})
=\frac{\tau(\chi)L(1,f\otimes\chi^{-1})}{2\Omega_f^+}
\end{equation}
lies in $A[\operatorname{Im}\chi]$.

\begin{quesunnumbered}
How does $\operatorname{ord}_\ell\!\left(L^{\mathrm{alg}}(1,f\otimes\chi^{-1})\right)$ vary as the conductor $p^n$ of $\chi$ tends to infinity?
\end{quesunnumbered}

These valuations are governed by the boundary congruence depth of the normalized $p$-depletion. Let $F^{[p]}$ be the modular symbol of the $p$-depletion of $f$ with the same period as $F$, and define the $A$-valued symbol
\[
 F^\ast=
 \begin{cases}
 pF^{[p]},&p^2\nmid N,\\
 F^{[p]},&p^2\mid N.
 \end{cases}
\]
A boundary symbol on a congruence subgroup $H$ has the form
$B[x,y]=\beta({}_{{H}}\mathopen{[}x\mathclose{]})-\beta({}_{{H}}\mathopen{[}y\mathclose{]})$ for a function
$\beta:H\backslash\mathbb P^1(\mathbb Q)\to A$.
Define the boundary congruence depth by
\begin{equation}\label{eq:p-congruence-depth}
 m_\ell(F;p)=\sup\left\{t\in\mathbb Q_{\ge0}\ \middle|\
 \begin{array}{l}
 F^\ast\equiv B\pmod{\ell^t}\text{ for some boundary symbol }B\\
 \text{on a congruence subgroup of }\mathrm{SL}_2(\mathbb Z)
 \end{array}
 \right\}.
\end{equation}
Here we use the convention that congruence modulo $\ell^t$ for
$t\in\mathbb Q_{\ge0}$ means that every
value of the difference has $\ell$-adic valuation at least $t$.
The depth is finite and, for fixed $f$ and $p$, vanishes for all but
finitely many $\ell$ (see Remark~\ref{rem:depth-almost-all-primes}).

\subsubsection[The case $\ell\ne p$]{\texorpdfstring{The case $\ell\ne p$}{The case ell not equal to p}}

The following theorem determines the $\ell$-adic divisibility of algebraic
central $L$-values in cyclotomic $\mathbb Z_p$-twist families with $p\ne\ell$.
\begin{thm}\label{thm:cyclotomic-away-p}
Assume $\ell\ne p$.
  Suppose that there exists  a complete set  $\alpha_1=1,\ldots,\alpha_r$ of representatives of
$(\mathbb Z_p^\times)_{\mathrm{tors}}/\{\pm1\}$ such that Conjecture~\ref{conj:joint-cusp-coverage} holds.
Then, for all sufficiently large $n$ and every cyclotomic character
$\chi$ of conductor $p^n$,
\[
\operatorname{ord}_\ell\!\left(L^{\mathrm{alg}}(1,f\otimes\chi^{-1})\right)
=m_\ell(F;p).
\]
\end{thm}

\subsubsection[The case $\ell=p$]{\texorpdfstring{The case $\ell=p$}{The case ell = p}}

Under joint cusp surjectivity, we obtain $p$-adic valuation bounds and
pointwise formulas for algebraic central $L$-values in
Theorems~\ref{thm:cyclotomic-p} and~\ref{thm:cyclotomic-p-pointwise}.
We derive ordinary and signed $\mu$-invariant formulas and vanishing results
in Corollaries~\ref{cor:cyclotomic-mu-depth}, \ref{cor:cyclotomic-mu-irreducible}
and~\ref{cor:elliptic-mu}, including the analytic conjectures of Greenberg
and Pollack for elliptic curves.

\begin{thm}\label{thm:cyclotomic-p}
Assume $\ell=p$.
Suppose that Conjecture~\ref{conj:joint-cusp-coverage} holds for
some complete set of representatives $\alpha_1=1,\ldots,\alpha_r$
of $(\mathbb Z_p^\times)_{\mathrm{tors}}/\{\pm1\}$. Then there exists a nonnegative constant $C_{F,p}$ such that, for all sufficiently large $m$,
\begin{equation}\label{eq:uniform-layer-valuation}
m_p(F;p)\leq \min_{\operatorname{ord}(\chi)=p^m}
\operatorname{ord}_p\!\left(L^{\mathrm{alg}}(1,f\otimes\chi^{-1})\right)
\leq m_p(F;p)+C_{F,p},
\end{equation}
where $\chi$ runs over cyclotomic characters of order $p^m$.
\end{thm}

When $p^2\nmid N$,
the Iwasawa-theoretic structure of the Mazur--Tate polynomials gives a pointwise refinement.
\dfn{Recall that $f$ is good supersingular at $p$ if $p\nmid N$ and
$\operatorname{ord}_p(a_p(f))>0$, and ordinary at $p$ if
$\operatorname{ord}_p(a_p(f))=0$. If $f$ is ordinary at $p$, let
$\beta$ be the unit root of $X^2-a_p(f)X+p$ when $p\nmid N$, and
put $\beta=a_p(f)$ when $p\parallel N$.}
We use the Mazur--Tate polynomials of Section~\ref{sec:at-p-main}, writing
$\Theta_k=\Theta_{F_{\mathrm{ord}},k}$ in the ordinary case and
$\Theta_k=\Theta_{F,k}$ otherwise. Here $F_{\mathrm{ord}}$ is the ordinary
stabilization defined there using $\beta$.
For $k$ sufficiently large, write
\[
\Theta_k(1+T)=\sum_{j=0}^{p^k-1}b_{k,j}T^j
\]
and put
\[
\lambda_k=\min\left\{0\le j<p^k\;\middle|\;
\operatorname{ord}_p(b_{k,j})
=\min_{0\le i<p^k}\operatorname{ord}_p(b_{k,i})\right\}.
\]
If $f$ is ordinary at $p$, we prove that $\lambda_k$ is eventually
constant, with eventual value $\lambda$ (see Section~\ref{sec:at-p-pointwise-proof}). 

If $f$ is good supersingular at $p$, put
$\beta_p=\operatorname{ord}_p(a_p(f))$, with the convention
$\operatorname{ord}_p(0)=+\infty$.
For $k\ge1$, the conductor of a cyclotomic character of order
$p^k$ is $p^{n_k}$, where
\[
 n_k=\begin{cases}
 k+1,&p\text{ odd},\\
 k+2,&p=2.
 \end{cases}
\]
Set $\epsilon_k=+$ when $n_k$ is even and $\epsilon_k=-$ when $n_k$
is odd. Set
\[
q_k=\sum_{\substack{1\le i<k\\i\not\equiv k\;(\mathrm{mod}\,2)}}\varphi(p^i),
\]
where $\varphi$ is Euler's totient function.

If $f$ is good supersingular at $p$, we prove that $\lambda_k-q_k$
is eventually constant for each parity of $n_k$. Denote the constants
for even and odd $n_k$ by $\lambda^+$ and $\lambda^-$, respectively. Thus
\[
\lambda_k=q_k+\lambda^{\epsilon_k}
\]
for $k$ sufficiently large (see Section~\ref{sec:at-p-pointwise-proof}).

\begin{thm}\label{thm:cyclotomic-p-pointwise}
Under the hypotheses of Theorem~\ref{thm:cyclotomic-p},
the following formulas hold.
\begin{enumerate}
\item If $f$ is ordinary at $p$ (including $p\parallel N$), then for all sufficiently large $m$ and every cyclotomic character
$\chi$ of order $p^m$,
\begin{equation}\label{eq:ordinary-valuation}
\begin{aligned}
\operatorname{ord}_p\!\left(L^{\mathrm{alg}}(1,f\otimes\chi^{-1})\right)
=m_p(F;p)+\frac{\lambda}{\varphi(p^m)}.
\end{aligned}
\end{equation}
\item If $f$ is good supersingular at $p$, then for all sufficiently large $m$ and every cyclotomic character
$\chi$ of order $p^m$,
\begin{equation}\label{eq:nonordinary-valuation}
\begin{aligned}
&\operatorname{ord}_p\!\left(L^{\mathrm{alg}}(1,f\otimes\chi^{-1})\right)\\
&\quad=m_p(F;p)+\min_{0\le j<m}
\left\{j\beta_p+\frac{q_{m-j}+\lambda^{\epsilon_{m-j}}}{\varphi(p^m)}\right\}.
\end{aligned}
\end{equation}
If $\beta_p=+\infty$, the minimum is taken only at $j=0$,
with the convention $j\beta_p=0$.
\end{enumerate}
\end{thm}

The pointwise formulas determine the ordinary and signed
$\mu$-invariants in terms of the boundary congruence depth $m_p(F;p)$. We specify the period
normalizations before stating the consequences for newforms and elliptic
curves.

Suppose that $p^2\nmid N$, and put $K=\operatorname{Frac}(A)$.
Fix a topological generator $\gamma$ of $\Gal(\BQ_\infty/\BQ)$,
compatible with the generator used for the Mazur--Tate polynomials.
If $f$ is ordinary at $p$, put $\xi=\beta$, with $\beta$ as above.
If $f$ is good supersingular at $p$, choose a root ${\xi}$ of
$X^2-a_p(f)X+p$.
Enlarging $K$ and its ring of integers $A$ if necessary, assume $\xi\in K$.
The construction of Amice--V\'elu \cite{AmiceVelu1975} and Vi\v{s}ik \cite{Vishik1975} gives a
$p$-adic $L$-function $L_p(f,{\xi},T)\in K[[T]]$
 such that for any non-trivial cyclotomic character $\chi$ of  conductor $p^n$,
 \begin{equation}\label{eq:intro-av-interpolation}
 L_p(f,{\xi},\chi(\gamma)-1)
 =
 {\xi}^{-n}\frac{p^n}{\tau(\chi^{-1})}
 \frac{L(1,f\otimes\chi^{-1})}{\Omega_f^+}.
\end{equation}
If $f$ is ordinary at $p$, then
\[
 \mathcal L_{\mathrm{ord}}(T):=\tfrac12 L_p(f,\beta,T)
\]
is a bounded power series.
If $f$ is good supersingular at $p$ with $a_p(f)=0$, there exist
bounded signed power series $\mathcal L^\pm(T)$
(cf.~\cite[Theorems~5.1 and~5.6]{Pollack2003}) such that
\begin{equation}\label{eq:intro-signed-decomposition}
  L_p(f,\rho,T)=
 \begin{cases}
  2\mathcal L^+(T)\log_p^+(T)
   +2\rho\mathcal L^-(T)\log_p^-(T),&p\text{ odd},\\[3pt]
  2\mathcal L^+(T)\log_2^-(T)
   +\rho\mathcal L^-(T)\log_2^+(T),&p=2
 \end{cases}
\end{equation}
for $\rho=\pm {\xi}$,
where $\log_p^\pm(T)\in \BQ_p[[T]]$ are the half-logarithms defined in
\cite[Section~4]{Pollack2003} (see also Section~\ref{sec:at-p}).

For a nonzero bounded power series $G(T)=\sum_{j\ge0}b_jT^j\in K[[T]]$, put
\[
 \mu(G)=\min_j\operatorname{ord}_p(b_j),
\]
and set $\mu(0)=+\infty$. Write
\[
 \mu_{\mathrm{ord}}=\mu(\mathcal L_{\mathrm{ord}}),\qquad
 \mu^\pm=\mu(\mathcal L^\pm).\]
\begin{cor}\label{cor:cyclotomic-mu-depth}
Under the hypotheses of Theorem~\ref{thm:cyclotomic-p-pointwise},
if $f$ is ordinary at $p$, then
\[
 \mu_{\mathrm{ord}}=m_p(F;p).
\]
If $f$ is good supersingular at $p$ with $a_p(f)=0$, then
\[
 \mu^+=\mu^-=m_p(F;p).
\]
\end{cor}

Let $\kappa$ be the residue field of $K$, and let
$\bar\rho_f:G_\BQ\ra\GL_2(\kappa)$ be the residual Galois representation
associated to $f$. By Proposition~\ref{prop:irreducible-boundary-depth-zero},
if $\bar\rho_f$ is absolutely irreducible, then $m_p(F;p)=0$.
Combining this with Corollary~\ref{cor:cyclotomic-mu-depth}, we obtain the following vanishing result.
\begin{cor}\label{cor:cyclotomic-mu-irreducible}
Under the hypotheses of Theorem~\ref{thm:cyclotomic-p-pointwise},
suppose moreover that the residual Galois representation $\bar\rho_f$
 is absolutely irreducible. Then $\mu_{\mathrm{ord}}=0$ if $f$ is ordinary at $p$,
and $\mu^+=\mu^-=0$ if $f$ is good supersingular at $p$ with $a_p(f)=0$.
\end{cor}

When $f$ is associated to an elliptic curve $E/\BQ$, put
\[
  \CL_p(E,T)=\frac{2\Omega_f^+}{\Omega_E}\mathcal L_{\mathrm{ord}}(T),
  \qquad
  \CL_p^\pm(E,T)=\frac{2\Omega_f^+}{\Omega_E}\mathcal L^\pm(T)
\]
in the ordinary case (including good ordinary and multiplicative reduction) and in the good supersingular
case with $a_p(E)=0$, respectively.
Here $\Omega_E=\int_{E(\mathbb R)}|\omega_E|$ is the real N\'eron period
of $E$, with $\omega_E$ a N\'eron differential.

We consider the following analytic $\mu$-vanishing statements associated
with the conjectures of Greenberg
(see \cite[Conjectures~1.11 and~1.13]{Greenberg1999}) and Pollack
\cite[Conjecture~6.3]{Pollack2003} in the ordinary and supersingular
cases, respectively.

\begin{conj}\label{conj:elliptic-mu}
Let $E/\BQ$ be an elliptic curve of conductor $N$, and let $p$
be a prime of good reduction or multiplicative reduction.
\begin{enumerate}
\item If $E$ has good ordinary or multiplicative reduction at $p$,
then there exists a $\BQ$-isogenous elliptic curve $E'$ such that
\[
  \mu\bigl(\CL_p(E',T)\bigr)=0.
\]
\item If $E$ has good supersingular reduction at $p$ with $a_p(E)=0$,
then
\[
  \mu\bigl(\CL_p^+(E,T)\bigr)
  =0=\mu\bigl(\CL_p^-(E,T)\bigr).
\]
\end{enumerate}
\end{conj}
We will show that for every prime $p$, if $E$ is the optimal elliptic quotient of $J_1(N)$ attached to $f$, then
\[
m_p(F;p)=\operatorname{ord}_p\!\left(\frac{\Omega_E}{2c_1\Omega_f^+}\right),
\]
where $c_1$ is the Manin constant of the optimal parametrization
$X_1(N)\to E$ (Proposition~\ref{prop:boundary-depth-neron-period}).
As a corollary, we have the following.
\begin{cor}\label{cor:elliptic-mu}
Under the hypotheses of Theorem~\ref{thm:cyclotomic-p-pointwise},
Conjecture~\ref{conj:elliptic-mu} holds.
\end{cor}

\subsubsection[Unconditional consequences and related work]{\texorpdfstring{Unconditional consequences and related work}{Unconditional consequences and related work}}
When $p=2$ or $3$, the torsion quotient $(\mathbb Z_p^\times)_{\mathrm{tors}}/\{\pm1\}$ is trivial.
  Thus
Theorem~\ref{thm:single-cusp-coverage} yields the following unconditional results.
\begin{thm}\label{thm:cyclotomic-two}
If $p=2$ or $3$, then Theorems~\ref{thm:cyclotomic-away-p}, \ref{thm:cyclotomic-p}
and~\ref{thm:cyclotomic-p-pointwise}, Corollaries~\ref{cor:cyclotomic-mu-depth},
\ref{cor:cyclotomic-mu-irreducible} and~\ref{cor:elliptic-mu}, and
Conjecture~\ref{conj:elliptic-mu} hold without assuming
Conjecture~\ref{conj:joint-cusp-coverage}.
\end{thm}

The next corollary follows from Theorem~\ref{thm:cyclotomic-two}.
\begin{cor}\label{cor:small-prime-mu-irreducible}
Let $p=2$ or $3$. Suppose that the residual Galois representation
$\bar\rho_f$ is absolutely irreducible. Then $\mu_{\mathrm{ord}}=0$
if $f$ is ordinary at $p$, and $\mu^+=\mu^-=0$ if $f$ is good
supersingular at $p$ with $a_p(f)=0$.
\end{cor}

\begin{remark}\label{rem:nonordinary-cyclotomic}
When $p^2\mid N$, the relation $U_pF=0$ gives
$\Theta_m(X)=(X^{p^{m-1}}-1)Q_m(X)$ by~\eqref{eq:p-additive-factor}.
The difficulty lies in controlling the $p$-adic valuations of $Q_m$
at primitive $p^m$-th roots of unity as $m$ grows and in establishing
compatibility between successive $Q_m$ beyond this factorization.
\end{remark}
\begin{remark}\label{rem:fixed-tame-twist}
Analogous results hold after twisting by a fixed auxiliary
Dirichlet character of conductor prime to $p$. Suitable congruences with weight-two
forms also provide a route to analogous results in higher weight.
We do not pursue these extensions here.
\end{remark}

\begin{remark}
Lin--Yin \cite{LinYin2026} prove that if a rational elliptic curve $E$ has good ordinary reduction at an odd prime $p$ and its residual representation is reducible, then $\mu(\CL_p(E',T))=0$ for some elliptic curve $E'$ that is
$\BQ$-isogenous to $E$.
\end{remark}

\subsection[Residual distributions and the Mazur--Rubin conjecture]{\texorpdfstring{Residual distributions and the Mazur--Rubin conjecture}{Residual distributions and the Mazur--Rubin conjecture}}\label{sec:intro-residual-distributions}
Our second application concerns residual values of modular symbols along
a fixed prime-power tower. The single-coordinate equidistribution
conjecture determines their limiting frequencies, while our unconditional surjectivity
theorem ensures that every admissible value occurs.
We first consider a single symbol. The results in
Section~\ref{sec:mazur-rubin} apply to finite collections of integral
symbols.

We return to arbitrary primes $p$ and $\ell$ and retain
the notation $f,F,A,N$ from above. 
Put
$G=\Gamma_1(N)\subseteq\Gamma_0(N)$, so $F$ is $G$-invariant.
Let $\varpi$ be a uniformizer of $A$ and define the period homomorphism
\[
 c_F:G\longrightarrow(A,+),\qquad
 \gamma\longmapsto F[\gamma\infty,\infty].
\]
Fix an integer $k\ge1$. Set $R_k=A/\varpi^kA$, and write $\overline F$
for the reduction of $F$ modulo $\varpi^k$, so that
\[
 \overline F[x,y]=F[x,y]\bmod\varpi^k\in R_k
 \qquad(x,y\in\mathbb P^1(\mathbb Q)).
\]

Put
\[
 D_{F,k}=\operatorname{im}(c_F\bmod\varpi^k).
\]
Fix an integer $s\ge\max\{1,\operatorname{ord}_p(N)\}$ and an integer $u_0$ prime to $p$.
For integers $n\ge s$, let $U_n$ be as defined in
Section~\ref{sec:intro-cusp-conjectures}, and put
\[
 \mathcal A_n=\overline F[u_0/p^n,\infty]+D_{F,k}\subseteq R_k.
\]
Let $\mathbf1_{\mathcal A_n}$ denote the indicator of $\mathcal A_n$.

\begin{thm}\label{thm:mr-equidistribution-intro}
Assume Conjecture~\ref{conj:joint-cusp-equidistribution} holds 
for $r=1$. Then
\[
 \max_{b\in R_k}\left|
 \frac{\#\{u\in U_n:\overline F[u/p^n,\infty]=b\}}{p^{n-s}}
 -\frac{\mathbf1_{\mathcal A_n}(b)}{|D_{F,k}|}
 \right|\longrightarrow0
 \qquad(n\to\infty).
\]
\end{thm}

Let $\ell$ be an odd prime, and let $E/\mathbb Q$ be an elliptic curve
with good ordinary reduction at $\ell$. Suppose that the residual
representation $E[\ell]$ is irreducible.
    Mazur and Rubin (\cite{Mazur2016}, see also
\cite[Conjecture~B]{LeeSun}) proposed a conjecture
on the uniform distribution of modular symbols modulo
 $\ell$ on
\[
  \Sigma_q=\{a/q:0<a<q,\ (a,q)=1\},
\]
as $q$ tends to infinity.
Applying Theorem~\ref{thm:mr-prime-power}, the general form of
Theorem~\ref{thm:mr-equidistribution-intro}, to
N\'eron-normalized elliptic-curve symbols gives the prime-power case of
the Mazur--Rubin conjecture for both signs and modulo every power of
$\ell$, as stated in Corollary~\ref{cor:mr-prime-power-classical}.

We now return to the general setup above, with arbitrary primes $p$ and $\ell$.
Theorem~\ref{thm:single-cusp-coverage}, together with the
cusp-cover construction in the proof of
Theorem~\ref{thm:mr-equidistribution-intro}, implies the following
unconditional result.

\begin{thm}\label{thm:mr-coverage-intro}
For $n$ sufficiently large,
\[
 \{\overline F[u/p^n,\infty]:u\in U_n\}=\mathcal A_n.
\]
\end{thm}

These results will be proved in Section~\ref{sec:mr-proofs}.

\begin{remark}
    Lee--Sun \cite[Theorem~E]{LeeSun} and Constantinescu--Nordentoft
\cite[Theorem~1.2]{CN2022}  prove \emph{averaged versions} of Mazur--Rubin's conjecture. For $N\ge3$ and $\ell\nmid2N$, Lee--Sun \cite[Theorem~D]{LeeSun} also obtain a version of the mod $\ell$
non-vanishing result for special $L$-values in the residually
irreducible case \dfn{for horizontal twists:} as the modulus $n$ of Dirichlet characters
ranges up to $M$, there are $\gg M$ such characters whose
modified special $L$-values are nonzero modulo
$\varpi^{\,1+\operatorname{ord}_\ell(\varphi(n))/\operatorname{ord}_\ell(\varpi)}$.
Constantinescu--Nordentoft \cite[Theorem~1.6 and Remark~3.3]{CN2022}
also prove equidistribution in certain Eisenstein cases without
averaging over denominators.
\end{remark}

\subsection[Homology generation]{\texorpdfstring{Homology generation}{Homology generation}}\label{sec:intro-homology}
Our third application concerns the generation of homology by modular
symbols with prime-power denominators. Sun \cite{Sun2007} and
Kim--Sun \cite{KimSun} study joint integral homology generation and its
consequences for residual non-vanishing of special $L$-values and for
cyclotomic $\mu$-invariants. Kwon \cite{Kwon2023,Kwon2026} develops this
homological approach in the Bianchi setting.

Let $N\ge1$, and let $p$ and $\ell$ be primes. Put
\[
 H=H_1(X_0(N),\mathbb Z).
\]
For cusps $a,b$ in the same $\Gamma_0(N)$-orbit, write $\{a,b\}\in H$
for the class of the projected path from $a$ to $b$.

Define
\[
 \Gamma_H=\{\gamma\in\Gamma_0(N):\{0,\gamma(0)\}\in\ell H\}.
\]
The associated cusp cover is
\[
 \Gamma_H\backslash\mathbb P^1(\mathbb Q)
 \longrightarrow\Gamma_0(N)\backslash\mathbb P^1(\mathbb Q).
\]
Choose representatives $\alpha_1,\ldots,\alpha_r$ of
$(\mathbb Z_p^\times)_{\mathrm{tors}}/\{\pm1\}$. We have the following result toward
Sun's conjecture \cite[Conjecture~8]{Sun2007}. In the symbols below, numerators are read modulo $p^n$.
\begin{thm}\label{thm:joint-homology-intro}
Assume that $p\nmid N$ and $\ell\nmid\varphi(N)$,
and that Conjecture~\ref{conj:joint-cusp-coverage} holds for the directions
$\alpha_1,\ldots,\alpha_r$.
Then for all sufficiently large $n$, the tuples
\[
 \left(\{0,\alpha_i u/p^n\}\right)_{i=1}^r,
 \qquad u\in(\mathbb Z/p^n\mathbb Z)^\times,
\]
generate $H^r\otimes_{\mathbb Z}\mathbb Z_\ell$ over $\mathbb Z_\ell$.
\end{thm}

\begin{remark}\label{rem:homology-prime-restrictions}
The condition $p\nmid N$ ensures that the paths from $0$ to $u/p^n$
define absolute homology classes.
The condition $\ell\nmid\varphi(N)$ rules out the congruence quotient
obstruction by forcing the congruence closure of $\Gamma_H$ to equal
$\Gamma_0(N)$, as shown in Section~\ref{sec:homology-proofs}.
\end{remark}

The single-coordinate statement follows unconditionally from
Theorem~\ref{thm:single-cusp-coverage}.
\begin{thm}\label{thm:single-homology-intro}
Assume $p\nmid N$ and $\ell\nmid\varphi(N)$.
For all sufficiently large $n$, the symbols
\[
 \{0,u/p^n\},\qquad u\in(\mathbb Z/p^n\mathbb Z)^\times,
\]
generate $H\otimes_{\mathbb Z}\mathbb Z_\ell$ over $\mathbb Z_\ell$.
\end{thm}

These results will be proved in Section~\ref{sec:homology-proofs}
as Theorems~\ref{thm:sun-joint-homology} and~\ref{thm:single-homology}, respectively.

\subsection{Methods}\label{sec:intro-methods}
Our approach has two parts: an arithmetic group argument for cusp
surjectivity, and applications of finite period quotients to
$L$-values, residual distributions, and homology.

\subsubsection[Cusp surjectivity via arithmetic groups]{\texorpdfstring{Cusp surjectivity via arithmetic groups}{Cusp surjectivity via arithmetic groups}}
To prove single-coordinate coverage (Theorem~\ref{thm:single-cusp-coverage}),
we study how rational translations change cusp labels. Each translation defines
a homomorphism to $\Delta$
(see the definition of $\ell_t$ preceding
Proposition~\ref{prop:single-separation}). Our first result compares two such homomorphisms:
their difference is surjective when the translation parameters
are sufficiently far apart in the $p$-adic metric
(Proposition~\ref{prop:single-separation}). If surjectivity failed, a nontrivial
character of $\Delta$ would annihilate the image. We analyze this
character using a completion over $\mathrm{SL}_2(\mathbb Q_p)$.
This analysis produces a local central extension, which we then
extend to the finite adeles. The splitting theorem of
Prasad--Rapinchuk, together with Serre's congruence subgroup
theorem, rules out the character
(see steps~(2) and~(3) of the proof of
Proposition~\ref{prop:single-separation}, respectively).

Using this surjectivity result, we represent every element of
$\Delta$ as a difference between the labels of a cusp and its translate
by a fixed auxiliary fraction (Proposition~\ref{prop:single-aux}).
Applying \eqref{eq:single-fold} twice realizes these differences as cusp
labels with denominator $p^n$ and numerators in the prescribed congruence
class, up to a common shift. This proves the surjectivity asserted in
Theorem~\ref{thm:cusp-single-restated}.

\subsubsection[Period quotients and cyclotomic L-values]{\texorpdfstring{Period quotients and cyclotomic $L$-values}{Period quotients and cyclotomic L-values}}
To pass from cusps to modular symbols, we use the period identity
\[
 F[\gamma x,\infty]-F[x,\infty]=c_F(\gamma)
 \qquad(\gamma\in\Gamma_1(N)).
\]
Put $K_{F,k}=\ker(c_F\bmod\varpi^k)$. The identity shows that
$K_{F,k}$ contains every cusp stabilizer. The subgroup $K_{F,k}$
is normal in $\Gamma_1(N)$ with finite abelian quotient and has
congruence closure $\Gamma_1(N)$ by Lemma~\ref{lem:no-congruence-character},
so our cusp conjectures apply.

We now use cusp coverage from Conjecture~\ref{conj:joint-cusp-coverage},
with the single-coordinate case supplied by
Theorem~\ref{thm:single-cusp-coverage}, to study the $\ell$-divisibility
of algebraic central $L$-values in the cyclotomic $\mathbb Z_p$-extension.
The argument takes different forms depending on whether $\ell\ne p$ or $\ell=p$.

For $\ell\ne p$, we use Galois averaging to show that the algebraic
central value is not divisible beyond the boundary congruence depth. For a
cyclotomic character $\chi$ of sufficiently large conductor $p^n$,
we combine the modular-symbol formula in Section~\ref{sec:cyclotomic-modular-symbols}
with the depletion identity \eqref{eq:nv-depletion-period} to write
\[
 L^{\mathrm{alg}}(1,f\otimes\chi^{-1})
 =\frac{\tau(\chi)L(1,f\otimes\chi^{-1})}{2\Omega_f^+}
 =\sum_{a\in(\mathbb Z/p^n\mathbb Z)^\times/\{\pm1\}}
 \chi(a)F^{[p]}[a/p^n,\infty].
\]
Put $h=e\,m_\ell(F;p)+1$, where $e$ is the ramification index
of $\operatorname{Frac}(A)/\mathbb Q_\ell$. Boundary congruences give
divisibility by $\varpi^{h-1}$ (see \eqref{eq:nv-lower-bound}).
To rule out divisibility by
$\varpi^h$, write $K$ for the coefficient field after unramified
enlargement and $K(\chi)$ for the field obtained by adjoining the
values of $\chi$. For a $p$-adic unit $u$, the normalized trace is
given by \eqref{eq:nv-twisted-trace}:
\[
\begin{aligned}
T(u)
&=\frac{1}{[K(\chi):K]}\operatorname{Tr}_{K(\chi)/K}
  \bigl(\chi(u)^{-1}L^{\mathrm{alg}}(1,f\otimes\chi^{-1})\bigr)\\
&=\sum_{i=1}^{r}\sum_{b\bmod p^k}
  \zeta^{b(\alpha_i u)^{-1}} H_b[\alpha_i u/p^n,\infty],
\end{aligned}
\]
where $\alpha_1=1,\ldots,\alpha_r$ represent
$(\mathbb Z_p^\times)_{\mathrm{tors}}/\{\pm1\}$,
$p^k=\#\mu_{p^\infty}(K)$, $\zeta=\chi(1+p^{n-k})$, and
$H_b=F^{[p]}|\begin{psmallmatrix}1&b/p^k\\0&1\end{psmallmatrix}$.

Using $U_pF^{[p]}=0$ and Fourier inversion, we find a primitive
$p^k$-th root $\xi$ and $\gamma_0\in\Gamma_1(Np^{2k+2})$ such that
\[
 \sum_{b\bmod p^k}\xi^b H_b[\gamma_0\infty,\infty]
 \not\equiv 0\pmod{\varpi^h}
 \qquad\text{(see \eqref{eq:nv-fourier-witness}).}
\]
By Conjecture~\ref{conj:cusp-surjectivity-restated}, we can then choose units
$u_1,v$ with $u_1\equiv v\pmod{p^s}$ such that
\[
 T(u_1)-T(v)
 \equiv \sum_{b\bmod p^k}\xi^b H_b[\gamma_0\infty,\infty]
 \not\equiv 0\pmod{\varpi^h}
 \qquad\text{(see \eqref{eq:nv-trace-difference}).}
\]
Thus the algebraic central value is not divisible by $\varpi^h$.
 
For $\ell=p$, the extension degree $[K(\chi):K]$ need not be a $p$-adic unit, so we
work instead with the coefficients of the Mazur--Tate polynomial
$\Theta_{F,m}$ attached to $F$ at the $m$-th cyclotomic layer
(defined in \eqref{eq:mazur-tate-polynomial}). If $\chi$ has order
$p^m$ and conductor $p^{n_m}$, the modular-symbol formula gives
\[
 L^{\mathrm{alg}}(1,f\otimes\chi^{-1})
 =\frac{\tau(\chi)L(1,f\otimes\chi^{-1})}{2\Omega_f^+}
 =\Theta_{F,m}\bigl(\chi(g_m)\bigr)
 \qquad\text{(see \eqref{eq:p-polynomial-interpolation}),}
\]
where $g_m$ is the chosen generator of the Galois group of the
$m$-th cyclotomic layer. Put $d=m_p(F;p)$. By the boundary congruences,
$\operatorname{ord}_p L^{\mathrm{alg}}(1,f\otimes\chi^{-1})\ge d$
for sufficiently large $m$ (see \eqref{eq:p-value-lower-bound}).

To bound the minimum coefficient valuation from above, we compare
two coefficients of ${\Theta_{H,m}}$, taking $H=F_{\mathrm{ord}}$
in the ordinary case and $H=F$ otherwise. The depth of $H$ is still
$d$ by Lemma~\ref{lem:congruence-depth-at-p}. If a unit $u$ represents
$g_m^j$, the coefficient of $X^j$ in ${\Theta_{H,m}}$ is
\[
 S_{H,n_m}(u)=\sum_{i=1}^r H[\alpha_i u/p^{n_m},\infty],
\]
with the same torsion representatives $\alpha_i$ as above.
Choose $\gamma_0\in\Gamma_1(N_H)$ with
$\operatorname{ord}_p H[\gamma_0\infty,\infty]=d$, where
$\Gamma_1(N_H)$ is the invariance group used for $H$.
For a fixed sufficiently large $s$ and all sufficiently large $m$,
Conjecture~\ref{conj:cusp-surjectivity-restated} gives a unit
$u_1\equiv1\pmod{p^s}$ whose cusp labels agree with those for $1$
except in the first direction, where we prescribe the label of
$\gamma_0(1/p^{n_m})$. Thus
\[
 S_{H,n_m}(u_1)-S_{H,n_m}(1)
 \equiv H[\gamma_0\infty,\infty]
 \not\equiv0\pmod{\varpi^{ed+1}}
 \qquad\text{(see \eqref{eq:p-tame-average-difference}).}
\]
Hence at least one of these coefficients has valuation at most $d$.

Unlike the trace difference for $\ell\ne p$, the above coefficient
difference does not directly bound the valuation of a central value
from above. To determine the valuation for each sufficiently ramified
twist when $p^2\nmid N$, we use the Hecke relations to show that the
minimum coefficient valuation is exactly $d$. In the ordinary case, the polynomials attached to $F_{\mathrm{ord}}$
are compatible after rescaling by units, and the Weierstrass preparation theorem
implies \eqref{eq:ordinary-valuation}. In the good supersingular case, the
Mazur--Tate polynomials satisfy a three-term recurrence derived from the
same Hecke relations. Evaluating this recurrence at
$X=\chi(g_m)$ and comparing valuations yields
\eqref{eq:nonordinary-valuation}.

When $p^2\mid N$, the relation $U_pF=0$ gives a factorization
\(
 \Theta_{F,m}(X)=(X^{p^{m-1}}-1)Q_m(X)
\).
Using the coefficient bound and embeddings of the coefficient field,
we obtain an upper bound independent of $m$ for the valuation of
$Q_m$ at some primitive $p^m$-th root of unity, for all sufficiently
large $m$. Thus each sufficiently large layer contains a character whose
algebraic central $L$-value has valuation at most $d+C_{F,p}$.
Together with the lower bound above, this proves
\eqref{eq:uniform-layer-valuation}.

\subsubsection[Residual distributions]{\texorpdfstring{Residual distributions}{Residual distributions}}
The argument in Section~\ref{sec:mr-proofs} identifies
modular-symbol values modulo $\varpi^k$ with labels in a finite cusp cover.
Put $K_{F,k}=\ker(c_F\bmod\varpi^k)$ and $x_n=u_0/p^n$.
For large $n$, all cusps $u/p^n$ with $u\in U_n$ lie
in the $G$-orbit of $x_n$.
In the cusp cover associated with $K_{F,k}\subseteq G$,
the fibre above ${}_G[x_n]$ is labelled by $D_{F,k}$.
The identity
\[
 \overline F[\gamma x_n,\infty]
 =\overline F[x_n,\infty]+(c_F(\gamma)\bmod\varpi^k)
 \qquad(\gamma\in G)
\]
identifies this fibre bijectively with $\mathcal A_n$.
Under the single-coordinate equidistribution conjecture,
each value in $\mathcal A_n$ occurs with frequency $|D_{F,k}|^{-1}+o(1)$
among $u\in U_n$.
Our coverage theorem ensures unconditionally that every value
in $\mathcal A_n$ occurs in each sufficiently large layer.

We apply the same construction to the vector of period maps of finitely
many symbols to obtain the joint equidistribution and coverage statements
of Theorems~\ref{thm:mr-prime-power} and~\ref{thm:mr-residual-coverage}.

\subsubsection[Homology generation]{\texorpdfstring{Homology generation}{Homology generation}}
For homology generation, we reduce the integral homology period map
modulo $\ell$. Under the stated prime restrictions,
the associated cover has congruence closure $\Gamma_0(N)$.
Joint cusp surjectivity supplies every tuple of reduced homology
classes, and Nakayama's lemma implies the joint generation asserted in
Theorem~\ref{thm:sun-joint-homology}. For a single coordinate,
Theorem~\ref{thm:single-cusp-coverage} establishes cusp surjectivity
unconditionally, yielding Theorem~\ref{thm:single-homology}.
The details will be given in Section~\ref{sec:homology-proofs}.

\subsection[Organization]{\texorpdfstring{Organization}{Organization}}\label{sec:intro-organization}
Section~\ref{sec:cusp-equidistribution}
formulates the cusp conjectures and proves single-coordinate surjectivity.
Section~\ref{sec:cyclotomic-valuations-main} develops the boundary-depth
and period comparisons, proves the valuation formulas for $\ell\ne p$
and $\ell=p$, and derives the $\mu$-invariant consequences.
Section~\ref{sec:residual-distributions-homology} treats residual
distributions, the application to the Mazur--Rubin conjecture, and homology generation.

\subsection*{Notation}
For a group $H$ and a left $H$-set $X$, we write $H\backslash X$ for its orbit space.
We denote the orbit of $x\in X$ by ${}_H[x]$.

For a prime $p$, let $\BQ_\infty/\BQ$ be the cyclotomic
$\BZ_p$-extension.
In this paper, a cyclotomic character means a finite-order
 character of $\Gal(\BQ_\infty/\BQ)$, viewed also
as a primitive Dirichlet character via Artin reciprocity.

\section{Equidistribution on modular cusp covers}\label{sec:cusp-equidistribution}
In this section we study the distribution of the images of reduced
fractions $a/p^n$ in the cusp fibres of finite noncongruence covers
of modular curves. We formulate conjectures on joint equidistribution
and joint surjectivity (\S\ref{sec:cusp-conjectures}). Our main result
(Theorem~\ref{thm:cusp-single-restated}) establishes surjectivity in
the single-coordinate case: for every sufficiently large $n$, each
cusp in the target fibre is represented by a fraction with numerator in the prescribed
unit class. We prove this by representing labels as differences of
cusp labels (\S\ref{sec:single-aux-cusp}) and using inversion to obtain
the required denominator (\S\ref{sec:single-transfer}).
\subsection{The equidistribution and surjectivity conjectures}\label{sec:cusp-conjectures}
For a subgroup $G$ of $\mathrm{SL}_2(\mathbb Z)$ and $x\in\mathbb P^1(\mathbb Q)$,
write ${}_{{G}}[x]$ for the $G$-orbit of $x$. For $M\ge1$, write
$\Gamma(M)=\{g\in\mathrm{SL}_2(\mathbb Z)\mid g\equiv I\pmod M\}$,
where $I$ is the identity matrix.
Let $\Gamma$ be a finite-index subgroup of $\mathrm{SL}_2(\mathbb Z)$
and let $\overline{\Gamma}$ be the smallest congruence subgroup containing
$\Gamma$. Assume that $\overline{\Gamma}$ contains translation by $1$, that $\Gamma$
is normal in $\overline{\Gamma}$ with abelian quotient $\Delta=\Gamma\backslash\overline{\Gamma}$, and that
the stabilizer in $\overline{\Gamma}$ of every point of $\mathbb P^1(\mathbb Q)$
is contained in $\Gamma$.
In particular, translation by $1$ belongs to $\Gamma$, since it fixes
$\infty$. Let
\[
c:\Gamma\backslash\mathbb P^1(\mathbb Q)\longrightarrow \overline{\Gamma}\backslash\mathbb P^1(\mathbb Q),\qquad {}_{{\Gamma}}[x]\longmapsto{}_{{\overline{\Gamma}}}[x].
\]
For $g\in\overline{\Gamma}$, write ${}_{{\Gamma}}[g]\in\Delta$ for the class of $g$.
For $x\in\mathbb P^1(\mathbb Q)$, right multiplication gives the action
\[
\begin{aligned}
 c^{-1}({}_{{\overline{\Gamma}}}[x])\times\Delta
 &\longrightarrow c^{-1}({}_{{\overline{\Gamma}}}[x]),\\
 ({}_{{\Gamma}}[hx],{}_{{\Gamma}}[g])&\longmapsto{}_{{\Gamma}}[hgx]
 \qquad(g,h\in\overline{\Gamma}).
\end{aligned}
\]
The action is well defined because $\Gamma$ is normal and contains
the stabilizer of $x$. Since $\Delta$ is abelian, ${}_{{\Gamma}}[hgx]={}_{{\Gamma}}[ghx]$,
so ${}_{{\Gamma}}[y]\cdot{}_{{\Gamma}}[g]={}_{{\Gamma}}[gy]$ for every cusp $y$.
It is transitive because the points of $c^{-1}({}_{{\overline{\Gamma}}}[x])$
are the $\Gamma$-orbits in ${}_{{\overline{\Gamma}}}[x]$. If ${}_{{\Gamma}}[gx]={}_{{\Gamma}}[x]$,
then $\gamma^{-1}g$ fixes $x$ for some $\gamma\in\Gamma$, so $g\in\Gamma$.
Thus the action is simply transitive.
Fix a prime $p$, an integer $r\ge1$, and units
$\alpha_1,\ldots,\alpha_r\in\mathbb Z_p^\times$.
Choose $M$ with $\Gamma(M)\subseteq \overline{\Gamma}$, an integer
$s\ge\max\{1,\operatorname{ord}_p(M)\}$, and a unit $u_0\in\mathbb Z_p^\times$,
where $\operatorname{ord}_p(p)=1$. For $n\ge s$, put
\[
U_n=\left\{u\in(\mathbb Z/p^n\mathbb Z)^\times\ \middle|\ 
u\equiv u_0\pmod{p^s}\right\},\qquad
x_{i,n}=\frac{\alpha_i u_0}{p^n}.
\]
In a fraction with denominator $p^n$, the numerator means an integer
representative modulo $p^n$. Changing the representative translates
the fraction by an integer and leaves its $\Gamma$-orbit unchanged.
Let $c^r$ be the coordinatewise projection induced by $c$, and
define $f_n$ on $U_n$ by
\[
f_n(u)=\left({}_{{\Gamma}}\left[\frac{\alpha_i u}{p^n}\right]\right)_{i=1}^r.
\]
Consider the commutative diagram
\[
\begin{tikzcd}[column sep=large,row sep=large]
U_n \arrow[rr,"f_n"] \arrow[drr,"c^r\circ f_n"']
  & & (\Gamma\backslash\mathbb P^1(\mathbb Q))^r \arrow[d,"c^r"]\\
  & & (\overline{\Gamma}\backslash\mathbb P^1(\mathbb Q))^r
\end{tikzcd}
\]
The map $c^r\circ f_n$ is constant with value
$({}_{{\overline{\Gamma}}}[x_{i,n}])_{i=1}^r$. Indeed,
$\Gamma_1(M)\subseteq\overline{\Gamma}$, since $\overline{\Gamma}$ contains
$\Gamma(M)$ and translation by $1$.
For each $i$, the reduced fractions $\alpha_i u/p^n$ and $x_{i,n}$
have the same denominator, and their numerators agree modulo
$\gcd(p^n,M)=p^{\operatorname{ord}_p(M)}$ whenever $u\in U_n$.
By \cite[Lemma~3.2]{Cremona1992}, they are $\Gamma_1(M)$-equivalent,
and hence $\overline{\Gamma}$-equivalent.

Write
\[
\mathcal C_n=\prod_{i=1}^r c^{-1}({}_{{\overline{\Gamma}}}[x_{i,n}])
\]
and let
$\iota_n:\mathcal C_n\to\Delta^r$ be the bijection
$({}_{{\Gamma}}[g_i x_{i,n}])_{i=1}^r\mapsto({}_{{\Gamma}}[g_i])_{i=1}^r$,
where each $g_i$ belongs to $\overline{\Gamma}$.
Let $m_n$ and $m_\Delta$ be the normalized counting measures on $U_n$
and $\Delta$, respectively.
\begin{conj}\label{conj:cusp-equidistribution-restated}
For the cusp cover $c$ and the fixed unit class $u_0\bmod p^s$, let
$f_n,\iota_n,m_n$ and $m_\Delta$ be as above. Assume that
$\alpha_i/\alpha_j\notin\mathbb Q$ for all $i\ne j$. Then
\[
\lim_{n\to\infty}\iota_{n,*}f_{n,*}m_n=m_\Delta^{\otimes r}.
\]
\end{conj}

\begin{conj}\label{conj:cusp-surjectivity-restated}
Let $f_n$ and the target fibre $\mathcal C_n$ be as above.
Assume that $\alpha_i/\alpha_j\notin\mathbb Q$ for all $i\ne j$.
Then for $n$ sufficiently large,
\[
f_n(U_n)=\mathcal C_n .
\]
\end{conj}

Equidistribution implies surjectivity since every point of $\Delta^r$
has positive mass under $m_\Delta^{\otimes r}$.

\subsection{Surjectivity for \texorpdfstring{$r=1$}{r=1}}

For $r=1$, replacing $u$ and $u_0$ by $\alpha_1u$ and
$\alpha_1u_0$ allows us to take $\alpha_1=1$. Choose an integer
$a_0$ representing the resulting $u_0$ modulo $p^s$. Thus
\[
U_n=\left\{u\in(\mathbb Z/p^n\mathbb Z)^\times\ \middle|\ 
u\equiv a_0\pmod{p^s}\right\},\qquad
\mathcal C_n=c^{-1}({}_{{\overline{\Gamma}}}[a_0/p^n]).
\]
Define $f_n:U_n\to\mathcal C_n$ by $f_n(u)={}_{{\Gamma}}[u/p^n]$.
In the following commutative diagram, the arrows marked $c$ are the natural projection and its restriction
to $\mathcal C_n$. The hooked arrows are the inclusions of $\mathcal C_n$ and its
image under $c$, respectively.
\[
\begin{tikzcd}[column sep=large]
U_n \arrow[r,"f_n"] & \mathcal C_n \arrow[r,hook] \arrow[d,"c"']
 & \Gamma\backslash\mathbb P^1(\mathbb Q) \arrow[d,"c"]\\
 & \{{}_{{\overline{\Gamma}}}[a_0/p^n]\} \arrow[r,hook]
 & \overline{\Gamma}\backslash\mathbb P^1(\mathbb Q).
\end{tikzcd}
\]

The following theorem is the main result of this section.

\begin{thm}\label{thm:cusp-single-restated}
Let $f_n:U_n\to\mathcal C_n$ be the map above. Then for $n$
sufficiently large, $f_n$ is surjective.
\end{thm}

First, in Section~\ref{sec:single-matrix}, we represent every element of $\Delta$ as a difference of cusp labels with a common auxiliary cusp (Proposition~\ref{prop:single-aux}). Then, in Section~\ref{sec:single-transfer}, inversion (Lemma~\ref{lem:single-inversion}) realizes each difference, up to a common shift, as the label of a fraction with denominator $p^n$ and numerator congruent to $a_0$ modulo $p^s$.

\subsubsection{Preliminaries}\label{sec:single-common-matrix}

In this subsection we express every label as a
difference of label changes, allowing more flexibility in the
arguments that follow. The main result is
Proposition~\ref{prop:single-separation}.

Choose a base point in each fibre of $c$, taking ${}_{{\Gamma}}[\infty]$
in the fibre over ${}_{{\overline{\Gamma}}}[\infty]$.
Let $L:\mathbb P^1(\mathbb Q)\to\Delta$ be the cusp label function:
$L(x)$ is the unique element carrying the chosen base point of
$c^{-1}({}_{{\overline{\Gamma}}}[x])$ to ${}_{{\Gamma}}[x]$. We write $\Delta$
additively and put $L_-(x)=L(-x)$.

Write $M=mp^b$ with $p\nmid m$, increasing $b$ to $1$ if necessary
so that $1\le b\le s$.

Let
\[
\pi:\overline{\Gamma}\to\Delta
\]
be the quotient map. Put $J=\operatorname{diag}(-1,1)$ and
$\pi_-(g)=\pi(JgJ^{-1})$ for $g\in J\overline{\Gamma}J^{-1}$.

By the choice of base point above ${}_{{\overline{\Gamma}}}[\infty]$, we have
$L(\infty)=0$. Under the action of $\Delta$ on the fibres of $c$,
\[
L(gx)=L(x)+\pi(g)
\]
for $g\in\overline{\Gamma}$ and $x\in\mathbb P^1(\mathbb Q)$.
Conjugating by $J$ gives

\[
L_-(gx)=L_-(x)+\pi_-(g)
\]
for $g\in J\overline{\Gamma}J^{-1}$ and $x\in\mathbb P^1(\mathbb Q)$.
Translation by $1$ lies in $\Gamma$, so the label functions $L$ and $L_-$
are $1$-periodic.

The map $\pi_-$ is surjective on every congruence subgroup
$C\subseteq J\overline{\Gamma}J^{-1}$. Indeed, $JCJ^{-1}$ is a congruence
subgroup of $\overline{\Gamma}$, so $\Gamma(JCJ^{-1})=\overline{\Gamma}$
by minimality of the congruence closure. Hence
$\pi_-(C)=\pi(JCJ^{-1})=\Delta$.

Put $H_0=\ker(\pi_-|_{\Gamma(M)})$. We have an isomorphism
\[
H_0\backslash\Gamma(M) \xrightarrow{\sim} \Delta,\qquad {}_{H_0}[x]\longmapsto\pi_-(x).
\]
Thus for $g\in\Gamma(M)$, the value $\pi_-(g)$ is determined by
${}_{H_0}[g]$. In the permutation action below, $g$ sends the identity
coset to ${}_{H_0}[g^{-1}]$, from which the same value is recovered by
taking the negative of its image in $\Delta$.

For every $v\in\Delta$, there are matrices $g_j\in\Gamma(Mp^j)$ such
that $g_j\to I$ in $\mathrm{SL}_2(\mathbb Q_p)$ but $\pi_-(g_j)=v$
for all $j\ge0$. The matrix limit therefore does not determine $v$.
To keep track of $v$ as $g$ approaches $I$ in the $p$-adic topology, we take limits of the matrices together with
their actions on cosets. Lemma~\ref{prop:single-completion} shows that
the extended quotient map is surjective on the kernel of the matrix
projection.

Put $R=\mathbb Z[1/p]$ and define
\[
\Lambda=\left\{g\in\mathrm{SL}_2(R)\ \middle|\ g\equiv I\pmod m\right\},
\]
which is dense in $\mathrm{SL}_2(\mathbb Q_p)$.
Let $\rho$ be the left action of $\Lambda$ on $H_0\backslash\Lambda$ given by
\[
\rho:\Lambda\longrightarrow\operatorname{Sym}(H_0\backslash\Lambda),
\qquad \rho(g)({}_{H_0}[x])={}_{H_0}[xg^{-1}].
\]

This action satisfies $\rho(g_1g_2)=\rho(g_1)\rho(g_2)$.
Under inversion, it corresponds to left multiplication on the
space of left cosets.

We can now take $p$-adic limits of the matrices while keeping track
of the images of the cosets. On $\operatorname{Sym}(H_0\backslash\Lambda)$
we use the topology of pointwise convergence: the pointwise
stabilizers of finite sets of cosets form a neighborhood basis at the
identity. Define
\[
i:\Lambda\longrightarrow
\mathrm{SL}_2(\mathbb Q_p)\times\operatorname{Sym}(H_0\backslash\Lambda),
\qquad g\longmapsto(g,\rho(g)).
\]
In the product topology, set
\[
E=\overline{i(\Lambda)}
\subseteq\mathrm{SL}_2(\mathbb Q_p)\times\operatorname{Sym}(H_0\backslash\Lambda).
\]
Write $q$ for the projection onto the matrix coordinate:
\[
q:E\longrightarrow\mathrm{SL}_2(\mathbb Q_p),
\qquad (g,\sigma)\longmapsto g.
\]
To extend $\pi_-$ at each congruence level, for every integer $j\ge b$ put
\[
K_j=\{g\in\mathrm{SL}_2(\mathbb Z_p)\mid g\equiv I\pmod{p^j}\}.
\]
Since $\Lambda\cap K_j=\Gamma(mp^j)$ and $K_j$ is open and closed,
\[
q^{-1}(K_j)=\overline{i(\Gamma(mp^j))}.
\]
For $(g,\sigma)\in q^{-1}(K_j)$, the permutations that agree with
$\sigma$ on the identity coset ${}_{H_0}[1]$ form an open neighborhood of $\sigma$.
The closure identity therefore gives $x\in\Gamma(mp^j)$ with
\[
\sigma({}_{H_0}[1])=\rho(x)({}_{H_0}[1])={}_{H_0}[x^{-1}].
\]
Define the extension of $\pi_-|_{\Gamma(mp^j)}$ by
\[
q^{-1}(K_j)\longrightarrow\Delta,\qquad
(g,\sigma)\longmapsto\pi_-(x).
\]
The value $\pi_-(x)$ depends only on the coset ${}_{H_0}[x^{-1}]=\sigma({}_{H_0}[1])$,
so the extensions agree on their common domains. Each extension is
surjective because $\pi_-(\Gamma(mp^j))=\Delta$. Write $\bar\pi$ for
the extension on $q^{-1}(K_b)$, where $mp^b=M$.

To see which quotient values remain when the matrix coordinate is
exactly $I$, we restrict $\bar\pi$ to the intersection of these subgroups:
\[
\Theta=\bigcap_{j\ge b}q^{-1}(K_j)=\ker q=\{(I,\sigma)\in E\}.
\]

\begin{lem}\label{prop:single-completion}
The kernel $\Theta$ is compact and abelian, and the restriction
$\bar\pi|_\Theta:\Theta\to\Delta$ is surjective.
\end{lem}

\begin{proof}
We begin with a preliminary result. Compactness of $q^{-1}(K_b)$
will allow us to pass from a preimage of $v\in\Delta$ in each
$q^{-1}(K_j)$, for $j\ge b$, to a preimage of $v$ in $\Theta$.

The group $q^{-1}(K_b)$ is compact. To control the permutation
coordinate, first consider the $\Gamma(M)$-equivariant map
\[
H_0\backslash\Lambda\longrightarrow K_b\backslash\mathrm{SL}_2(\mathbb Q_p),
\qquad {}_{H_0}[y]\longmapsto {}_{K_b}[y].
\]
Both left actions are given by right multiplication by the inverse. The fibre over ${}_{K_b}[y]$ is
$H_0\backslash\Gamma(M)y$, since $\Lambda\cap K_b=\Gamma(M)$, and has
$|\Delta|$ elements. The $\Gamma(M)$-orbit of ${}_{H_0}[y]$ maps into the
$K_b$-orbit of ${}_{K_b}[y]$, which is finite because $K_b$ is compact and
$K_b\backslash\mathrm{SL}_2(\mathbb Q_p)$ is discrete. Thus every
$\Gamma(M)$-orbit on $H_0\backslash\Lambda$ is finite. Define the orbit-preserving
subgroup
\[
\mathcal P=\bigl\{\sigma\in\operatorname{Sym}(H_0\backslash\Lambda)\mid
\sigma(\mathcal O)=\mathcal O
\text{ for every $\Gamma(M)$-orbit $\mathcal O$ in $H_0\backslash\Lambda$}\bigr\}.
\]
In the topology induced by pointwise convergence on
$\operatorname{Sym}(H_0\backslash\Lambda)$, $\mathcal P$ is the product of the finite
discrete groups $\operatorname{Sym}(\mathcal O)$, so $\mathcal P$ is compact.
Since $\Gamma(M)\subseteq K_b$ and $\rho(\Gamma(M))\subseteq\mathcal P$,
the image $i(\Gamma(M))$ lies in $K_b\times\mathcal P$.
The compact product $K_b\times\mathcal P$ is closed in the Hausdorff group
$\mathrm{SL}_2(\mathbb Q_p)\times\operatorname{Sym}(H_0\backslash\Lambda)$.
Hence $q^{-1}(K_b)=\overline{i(\Gamma(M))}$ is a closed subset of
$K_b\times\mathcal P$ and is compact.

Compactness of $q^{-1}(K_b)$ also implies that $q$ is surjective.
Indeed, $q(q^{-1}(K_b))$ is compact in the Hausdorff group $K_b$ and
contains the dense subset $\Lambda\cap K_b$, so the image $q(E)$ contains
the open subgroup $K_b$ and is therefore closed. Since the subgroup
$\Lambda\subseteq q(E)$ is dense, $q(E)=\mathrm{SL}_2(\mathbb Q_p)$.

We now show that $\bar\pi:q^{-1}(K_b)\to\Delta$ is a continuous
homomorphism. Continuity makes each fibre $\bar\pi^{-1}(v)$ for
$v\in\Delta$ closed, as needed to prove surjectivity of $\bar\pi|_\Theta$.
For $g\in\Gamma(M)$, the restriction of
$\rho(g)$ to $H_0\backslash\Gamma(M)\simeq\Delta$ is translation by $-\pi_-(g)$.
For any $(g,\sigma)\in q^{-1}(K_b)$, density of $i(\Gamma(M))$
and finiteness of $H_0\backslash\Gamma(M)$ give $x\in\Gamma(M)$ satisfying
$\rho(x)|_{H_0\backslash\Gamma(M)}=\sigma|_{H_0\backslash\Gamma(M)}$. Therefore
$\sigma$ acts on $H_0\backslash\Gamma(M)\simeq\Delta$ by translation by
$-\bar\pi(g,\sigma)=-\pi_-(x)$. Composition adds the translation
parameters, so $\bar\pi$ is a homomorphism. Evaluation at ${}_{H_0}[1]$ is continuous for the pointwise
convergence topology on $\operatorname{Sym}(H_0\backslash\Lambda)$.

Since $\Theta$ is closed in the compact group $q^{-1}(K_b)$,
$\Theta$ is compact. To prove commutativity of $\Theta$, fix
$y\in\Lambda$ and $(I,\sigma)\in\Theta$. Openness of $y^{-1}K_by$
and finiteness of $H_0\backslash\Gamma(M)y$ allow us to choose
$x\in\Lambda\cap y^{-1}K_by$ with
\[
 \rho(x)|_{H_0\backslash\Gamma(M)y}
 =\sigma|_{H_0\backslash\Gamma(M)y}.
\]
This follows from the definition of $E$. Put $h=yxy^{-1}$, so
$h\in\Lambda\cap K_b=\Gamma(M)$. For $g\in\Gamma(M)$, we have
\[
 \rho(x)({}_{H_0}[gy])
 ={}_{H_0}[gyx^{-1}]
 ={}_{H_0}[gh^{-1}y].
\]
Under ${}_{H_0}[gy]\mapsto\pi_-(g)$, the restriction of $\sigma$
to $H_0\backslash\Gamma(M)y$ is therefore translation by $-\pi_-(h)$.
Since $\Delta$ is abelian, the permutations arising from $\Theta$
commute on every fibre $H_0\backslash\Gamma(M)y$ of
$H_0\backslash\Lambda\to\Gamma(M)\backslash\Lambda$, and hence commute
on $H_0\backslash\Lambda$.

To see that $\bar\pi|_\Theta$ is surjective, fix $v\in\Delta$.
The sets $q^{-1}(K_j)\cap\bar\pi^{-1}(v)$ for $j\ge b$ are nonempty
since $\pi_-(\Gamma(mp^j))=\Delta$. Compactness of $q^{-1}(K_b)$
gives a nonempty intersection of the nested closed sets:
\[
\varnothing\ne\bigcap_{j\ge b}\bigl(q^{-1}(K_j)\cap\bar\pi^{-1}(v)\bigr)
=\Theta\cap\bar\pi^{-1}(v).
\]
Thus $v\in\bar\pi(\Theta)$.
\end{proof}

For $t\in R$, define the translation matrix
\[
U(t)=\begin{pmatrix}1&t\\0&1\end{pmatrix}.
\]
Then $U(t)\in\Lambda$ for $t\in mR$.
For an integer $H\ge s$, put $P_H=\Gamma(Mp^{2H})$.
For $t\in m\mathbb Z[1/p]\cap p^{-H}\mathbb Z_p$, define
\[
\ell_t:P_H\to\Delta,\qquad \ell_t(g)=\pi_-(U(t)gU(-t)).
\]
Each $\ell_t$ is surjective because $U(t)P_HU(-t)$ is a congruence
subgroup of $J\overline{\Gamma}J^{-1}$.

For a fixed translation parameter $t$, the map $\ell_t$ records how
the label changes when $g$ acts before translation. We seek a lower bound on the distance between $t$ and $t'$ in $\mathbb Q_p$ that ensures
$\ell_t(g)-\ell_{t'}(g)$ takes every value in $\Delta$ as $g$ varies
over $P_H$, with the bound independent of $H$.

\begin{prop}\label{prop:single-separation}
There is $A_0\ge0$, independent of $H$, such that for
$t,t'\in m\mathbb Z[1/p]\cap p^{-H}\mathbb Z_p$,
\begin{equation}\label{eq:single-translation-separation}
\operatorname{ord}_p(t-t')<-A_0
\quad\Longrightarrow\quad(\ell_t-\ell_{t'})(P_H)=\Delta.
\end{equation}
\end{prop}

\begin{proof}
If surjectivity failed, there would be a nontrivial character of $\Delta$
whose compositions with $\ell_t$ and $\ell_{t'}$ agree. We compare these
characters on $\Theta$, where equality becomes a condition on $t-t'$.

Write $G_p=\mathrm{SL}_2(\mathbb Q_p)$. Since $\Theta$ is abelian,
conjugation on $\Theta$ by a lift in $E$ of $a\in G_p$ is independent
of the choice of lift. Denote the resulting automorphism by $\operatorname{Ad}(a)$.
Fix a nontrivial character $\psi:\Delta\to\mathbb C^\times$ and put
$\chi=\psi\circ\bar\pi|_\Theta$, a nontrivial character by
Lemma~\ref{prop:single-completion}. For $t$ as in the proposition,
conjugation by $U(t)$ maps $K_{b+2H}$ into $K_b$, since the entries
of $U(t)$ and $U(-t)$ lie in $p^{-H}\mathbb Z_p$. Consequently
$\ell_t$ extends to $q^{-1}(K_{b+2H})=\overline{i(P_H)}$ by
\[
e\longmapsto \bar\pi\bigl(i(U(t))e\,i(U(-t))\bigr).
\]
Define the stabilizer of $\chi$ in $G_p$ by
\[
\operatorname{Stab}_{G_p}(\chi)
=\{a\in G_p\mid\chi\circ\operatorname{Ad}(a)=\chi\}.
\]
If $\psi\circ\ell_t=\psi\circ\ell_{t'}$, the extended characters agree
on $\Theta$ by continuity and density. Composing with
$\operatorname{Ad}(U(-t'))$ shows that
$U(t-t')\in\operatorname{Stab}_{G_p}(\chi)$.

We claim that if $U(a)\in\operatorname{Stab}_{G_p}(\chi)$ and
$\operatorname{ord}_p(a)<-b$, then $\operatorname{Stab}_{G_p}(\chi)=G_p$.
We have $K_b\subseteq\operatorname{Stab}_{G_p}(\chi)$ because $\psi\circ\bar\pi$
is a character on $q^{-1}(K_b)$. Suppose $U(a)\in\operatorname{Stab}_{G_p}(\chi)$
and $\operatorname{ord}_p(a)<-b$. Write
$V(x)=\left(\begin{smallmatrix}1&0\\x&1\end{smallmatrix}\right)$.
For $c=a,pa$, the matrices $U(c)$ and $V(-1/c)$ belong to
$\operatorname{Stab}_{G_p}(\chi)$: $U(pa)=U(a)^p$ and $-1/c\in p^b\mathbb Z_p$. Thus
\[
\bigl(U(a)V(-1/a)U(a)\bigr)
\bigl(U(pa)V(-1/(pa))U(pa)\bigr)^{-1}
=\operatorname{diag}(p^{-1},p)
\]
belongs to $\operatorname{Stab}_{G_p}(\chi)$. Conjugating the upper and lower unipotent
subgroups of $K_b$ by powers of $\operatorname{diag}(p^{-1},p)$
gives $U(\mathbb Q_p)$ and $V(\mathbb Q_p)$. The two root subgroups
generate $G_p$, so $\operatorname{Stab}_{G_p}(\chi)=G_p$.
Taking $a=t-t'$, we have $U(a)\in\operatorname{Stab}_{G_p}(\chi)$ by the
preceding argument. Thus $\operatorname{ord}_p(t-t')<-b$ implies
$\operatorname{Stab}_{G_p}(\chi)=G_p$.

To derive a contradiction from $\operatorname{Stab}_{G_p}(\chi)=G_p$,
consider the central extension $E_p=\ker(\chi)\backslash E$ of $G_p$ by the nontrivial finite
cyclic group $A=\chi(\Theta)\subset\mathbb C^\times$. The kernel inclusion
$A\hookrightarrow E_p$ identifies $A$ with $\ker(\chi)\backslash\Theta$, and the
quotient map $E_p\to G_p$ is induced by $q$. The map $i$ induces the
group-theoretic section over $\Lambda\hookrightarrow G_p$,
\[
s:\Lambda\longrightarrow E_p,\qquad
\lambda\longmapsto {}_{\ker\chi}[i(\lambda)].
\]
The extension and the section fit into the commutative diagram
\[
\begin{tikzcd}
1 \arrow[r] & A \arrow[r,hook] & E_p \arrow[r,two heads] &
G_p \arrow[r] & 1\\
& & & \Lambda \arrow[u,hook] \arrow[ul,"s"]
\end{tikzcd}
\]
We first use $s$ to construct a continuous character
$\eta:E_p\to\mathbb C^\times$ whose restriction
to $A$ is the inclusion.

Let $D$ be the pullback of the projection $E_p\to G_p$ along the
inclusion $\mathrm{SL}_2(\mathbb Q)\hookrightarrow G_p$. In the following commutative diagram, the horizontal
arrows are the kernel inclusions and quotient projections in the two
central extensions. The vertical arrows are the identity on $A$, the
projection $(g,e)\mapsto e$, and the inclusion of the rational group.
Both rows are exact:
\[
\begin{tikzcd}
1 \arrow[r] & A \arrow[r,hook] \arrow[d,equal] &
D \arrow[r,two heads] \arrow[d] &
\mathrm{SL}_2(\mathbb Q) \arrow[r] \arrow[d,hook] & 1\\
1 \arrow[r] & A \arrow[r,hook] &
E_p \arrow[r,two heads] & G_p \arrow[r] & 1.
\end{tikzcd}
\]
Via the projection $D\to E_p$, identify $D$ with the inverse image of
$\mathrm{SL}_2(\mathbb Q)$ in $E_p$ and put
\[
\widetilde\Lambda=s(\Lambda)\subset D.
\]
To construct $\eta$, we apply the theorem of Prasad--Rapinchuk
\cite[Theorem~3.1]{PRCover}: a topological central extension of the
finite adelic group of $\mathrm{SL}_2$ over $\mathbb Q$ by the unit circle
splits continuously if the extension admits a group-theoretic section
over the diagonal $\mathrm{SL}_2(\mathbb Q)$. We therefore seek a central
extension of the finite adelic group by $A$ that restricts to $E_p$ over
$G_p$ and splits over the diagonal $\mathrm{SL}_2(\mathbb Q)$.
Let $\mathbb A_f^p$ be the finite adeles of $\mathbb Q$ away from $p$ and put
$G^p=\mathrm{SL}_2(\mathbb A_f^p)$, so the finite adelic group is
$G_p\times G^p$. It suffices to construct a topological central extension
$1\to A\to E^p\to G^p\to1$ and a homomorphism $D\to E^p$
lifting the rational inclusion $\mathrm{SL}_2(\mathbb Q)\hookrightarrow G^p$
and inducing the identity on $A$. Given $E^p$ and the lift $D\to E^p$, the product homomorphism
$D\to E_p\times E^p$ maps the kernel $A$ of $D\to\mathrm{SL}_2(\mathbb Q)$
onto $\operatorname{diag}(A)$. The induced map from
$\mathrm{SL}_2(\mathbb Q)=A\backslash D$ to $\operatorname{diag}(A)\backslash(E_p\times E^p)$
is a section over the diagonal rational subgroup. Pushing out along the
inclusion of $A$ into the unit circle and applying the splitting theorem
then gives the character $\eta$ on $E_p$.

To construct $E^p$, give $\widetilde\Lambda\backslash D$ the discrete topology and
$\operatorname{Sym}(\widetilde\Lambda\backslash D)$ the topology of pointwise
convergence. Define $E^p$ as the closure of the image of
\[
D\longrightarrow G^p\times\operatorname{Sym}(\widetilde\Lambda\backslash D),
\qquad
d=(g,e)\longmapsto
\bigl(g,\ {}_{\widetilde\Lambda}[x]\mapsto{}_{\widetilde\Lambda}[xd^{-1}]\bigr),
\]
where $g\in\mathrm{SL}_2(\mathbb Q)$ is viewed in $G^p$ and $x\in D$.
We first identify $E^p$ as a central extension of $G^p$ by $A$.
We then construct $\eta$ and use it to prove that $\psi$ is trivial.

\noindent(1) The first projection $E^p\to G^p$ is surjective and has
central kernel equal to the image of $A$ under $D\to E^p$.
To compute the kernel, we first identify the preimage of a compact
open subgroup of $G^p$. Let $K^p$ be the
principal congruence subgroup of level $m$ in
$\prod_{\ell\ne p}\mathrm{SL}_2(\mathbb Z_\ell)$. By the integrality and
congruence conditions defining $K^p$, the intersection
$\mathrm{SL}_2(\mathbb Q)\cap K^p$ is $\Lambda$. The preimage of $K^p$
in $D$ is therefore $A\widetilde\Lambda$. Since $K^p$ is open and closed
and the image of $D$ is dense in $E^p$, the preimage in $E^p$ is the
closure of the image of $A\widetilde\Lambda$, namely
$A\overline{\widetilde\Lambda}$ by finiteness of $A$.

To identify the kernel of $E^p\to G^p$ with $A$, we show that the projection
$\overline{\widetilde\Lambda}\to K^p$ is injective. We realize
$\overline{\widetilde\Lambda}$ as the graph of an action of $K^p$ on
$\widetilde\Lambda\backslash D$. The orbits of $\widetilde\Lambda$ acting by
right multiplication by inverses on $\widetilde\Lambda\backslash D$ are finite.
Consider the equivariant map
\[
\widetilde\Lambda\backslash D\longrightarrow K^p\backslash G^p,
\qquad {}_{\widetilde\Lambda}[(g,e)]\longmapsto{}_{K^p}[g].
\]
For $d=(g,e)\in D$, the fibre over ${}_{K^p}[g]$ is
$\{{}_{\widetilde\Lambda}[da]\mid a\in A\}$, since the preimage of $K^p$
in $D$ is $A\widetilde\Lambda$. The $\widetilde\Lambda$-orbit of
${}_{\widetilde\Lambda}[d]$ maps into the $K^p$-orbit of ${}_{K^p}[g]$.
The $K^p$-orbit of ${}_{K^p}[g]$ is finite, as the image of the compact
group $K^p$ under the continuous map $k\mapsto{}_{K^p}[gk^{-1}]$ to the
discrete space $K^p\backslash G^p$. Since the fibres are finite, the
$\widetilde\Lambda$-orbit of ${}_{\widetilde\Lambda}[d]$ is finite. Recall that by Serre's congruence subgroup theorem
\cite[\S2.6, Corollary~3]{SerreCover}, every finite-index subgroup of
$\mathrm{SL}_2(R)$ contains a principal congruence subgroup of level
prime to $p$. On a finite $\widetilde\Lambda$-orbit $O$ in
$\widetilde\Lambda\backslash D$, the induced action of $\Lambda$ is
\[
\Lambda\times O\longrightarrow O,\qquad
(\lambda,{}_{\widetilde\Lambda}[d])\longmapsto{}_{\widetilde\Lambda}[ds(\lambda)^{-1}].
\]
The kernel of the action on $O$ has finite index in $\Lambda$ since
$O$ is finite. The subgroup $\Lambda$ itself has finite index in
$\mathrm{SL}_2(R)$ as the principal congruence subgroup of level $m$.
By Serre's theorem, the action on $O$ therefore factors through the
image of $\Lambda$ under reduction modulo some $n\ge 1$ prime to $p$.
Reduction modulo $n$ defines a continuous homomorphism
\[
K^p\longrightarrow\mathrm{SL}_2(\mathbb Z/n\mathbb Z)
\]
extending reduction modulo $n$ on $\Lambda$. By strong approximation,
$\Lambda$ is dense in $K^p$, so $\Lambda$ and $K^p$ have the same
image in the finite discrete group $\mathrm{SL}_2(\mathbb Z/n\mathbb Z)$.
Composing reduction on $K^p$ with the action of the common image on
$O$ gives a continuous action of $K^p$ on $O$. The product of the extended actions is
continuous into $\operatorname{Sym}(\widetilde\Lambda\backslash D)$ with the
pointwise convergence topology. Thus the graph of the product action
realizes $K^p$ as a compact subgroup of $E^p$: by density of $\Lambda$
in $K^p$, the graph equals $\overline{\widetilde\Lambda}$.
Since $A\cap\widetilde\Lambda=1$, no nonidentity element of $A$ fixes
${}_{\widetilde\Lambda}[1]$. The kernel is therefore  a copy of $A$,
central because $A$ commutes with the dense image of $D$.

We now prove surjectivity of the projection $E^p\to G^p$.
The projection maps $\overline{\widetilde\Lambda}$ onto $K^p$ by the
graph description above. Its image is therefore a closed subgroup of
$G^p$, since every subgroup containing the open subgroup $K^p$ is closed.
The image contains the diagonal image of $\mathrm{SL}_2(\mathbb Q)$,
which is dense in $G^p$ by strong approximation. Thus the projection is surjective.

\noindent(2) There is a continuous character $\eta:E_p\to\mathbb C^\times$
whose restriction to $A$ is the inclusion. To apply the theorem of
Prasad--Rapinchuk, we push out the central extension
\[
1\longrightarrow A\longrightarrow \operatorname{diag}(A)\backslash(E_p\times E^p)
\longrightarrow G_p\times G^p\longrightarrow 1
\]
along the inclusion $A\hookrightarrow\mathbb T$, where $\mathbb T$ is the unit
circle. The kernel embedding sends $a$ to ${}_{\operatorname{diag}(A)}[(a,1)]$,
so, with
\[
 Z_A=\bigl\{({}_{\operatorname{diag}(A)}[(a,1)],a^{-1})\mid a\in A\bigr\},
\]
the pushout is the group
\[
 C_{\mathbb T}
 =Z_A\backslash
 \Bigl(\bigl(\operatorname{diag}(A)\backslash(E_p\times E^p)\bigr)
       \times\mathbb T\Bigr).
\]
The pushout exact sequence is
\[
1\longrightarrow\mathbb T\xrightarrow{\ \iota_{\mathbb T}\ } C_{\mathbb T}
\xrightarrow{\ \pi_{\mathbb T}\ } G_p\times G^p\longrightarrow 1,
\qquad
\iota_{\mathbb T}(z)={}_{Z_A}[(1,z)],\quad \pi_{\mathbb T}({}_{Z_A}[(h,z)])=\overline h,
\]
where $\overline h$ is the image of $h$ under the projection
$\operatorname{diag}(A)\backslash(E_p\times E^p)\to G_p\times G^p$.
To apply Prasad--Rapinchuk \cite[Theorem~3.1]{PRCover}, we verify that the
pushout is a topological central extension by $\mathbb T$ and splits
over the diagonal $\mathrm{SL}_2(\mathbb Q)$.
We first verify that the pushout exact sequence is topological.
The image of $q^{-1}(K_b)$ in $E_p$ and the subgroup
$\overline{\widetilde\Lambda}$ in $E^p$ are compact and project onto
the open subgroups $K_b\subset G_p$ and $K^p\subset G^p$, respectively.
Each restricted projection induces a homeomorphism from the quotient by
the kernel onto the corresponding Hausdorff target, since the quotient
is compact. Thus each restricted projection is open. Intersecting
identity neighborhoods with the two compact subgroups shows that the
projections $E_p\to G_p$ and $E^p\to G^p$ are open.
The product projection then induces the open map $\pi_{\mathbb T}$
through the quotients defining $C_{\mathbb T}$. Moreover,
$\iota_{\mathbb T}$ is a topological embedding because $\mathbb T$ is
compact and $C_{\mathbb T}$ is Hausdorff.

To obtain the required section over the diagonal $\mathrm{SL}_2(\mathbb Q)$,
we descend the homomorphism
\[
D\longrightarrow C_{\mathbb T},\qquad
d\longmapsto {}_{Z_A}[({}_{\operatorname{diag}(A)}[(e,e')],1)],
\]
where $e$ and $e'$ are the images of $d$ in $E_p$ and $E^p$, respectively.
Every $a\in A$ maps to the class of $((a,a),1)$, which is trivial
modulo the diagonal copy of $A$. The homomorphism therefore descends to
$A\backslash D=\mathrm{SL}_2(\mathbb Q)$ and lifts the diagonal embedding.

The continuous splitting given by Prasad--Rapinchuk defines a
continuous homomorphism $r:C_{\mathbb T}\to\mathbb T$ by projection
onto the central factor. In particular, $r\circ\iota_{\mathbb T}$
is the identity. We obtain the desired character by composing $r$
with the natural map from $E_p$:
\[
\eta:E_p\longrightarrow\mathbb T,\qquad
e\longmapsto r({}_{Z_A}[({}_{\operatorname{diag}(A)}[(e,1)],1)]).
\]
For $a\in A$, the pushout relation gives
${}_{Z_A}[({}_{\operatorname{diag}(A)}[(a,1)],1)]=\iota_{\mathbb T}(a)$,
so $\eta(a)=a$.

\noindent(3) Assume that $\operatorname{Stab}_{G_p}(\chi)=G_p$. We prove
$\psi=1$ by showing that $\psi\circ\pi_-$ is trivial on a principal congruence
subgroup of $\Gamma(M)$ on which $\pi_-$ is surjective.
Since $\eta|_A$ is the inclusion, $\eta^{|A|}$ descends to the perfect
group $G_p$, so $\eta^{|A|}=1$. Thus $\ker(\eta\circ s)$ has finite
index in $\mathrm{SL}_2(R)$ and, by Serre's theorem, contains a principal
congruence subgroup of level $n_0$ with $m\mid n_0$ and $p\nmid n_0$.
On $q^{-1}(K_b)$, both $\psi\circ\bar\pi$ and the pullback of $\eta$
restrict to $\chi$ on $\Theta$. The quotient of the two characters therefore descends to a
continuous finite-image character of $K_b$, trivial on $K_j$ for
some $j\ge b$. Consequently $\eta\circ s$ and
$(\psi\circ\pi_-)/(\eta\circ s)$ are trivial on $\Gamma(n_0p^j)$.
Since $\pi_-(\Gamma(n_0p^j))=\Delta$, we obtain $\psi=1$.

If $(\ell_t-\ell_{t'})(P_H)$ were a proper subgroup of $\Delta$, a
nontrivial character $\psi$ of $\Delta$ trivial on the image would
give $U(t-t')\in\operatorname{Stab}_{G_p}(\chi)$. When
$\operatorname{ord}_p(t-t')<-b$, the stabilizer would then be all
of $G_p$, forcing $\psi=1$ by (3). Thus
$\ell_t-\ell_{t'}$ is surjective and $A_0=b$ suffices.
\end{proof}

The next three lemmas are used in the proof of
Theorem~\ref{thm:cusp-single-restated}.
Lemma~\ref{lem:single-inversion} supplies the inversion formulas that
convert a difference of cusp labels into the label of a fraction with exact denominator
$p^n$. Lemma~\ref{lem:cyclotomic-linear} constructs polynomial divisors
with prescribed congruences for choosing the inversion parameters.
Lemma~\ref{prop:single-height} allows us to vary the exponent in the
inversion formulas without changing either cusp label in the difference.

\begin{lem}\label{lem:single-inversion}
For a positive multiple
$q$ of $M$, integers $\beta,d$ satisfying
$\beta d\equiv1\pmod q$ and $d\equiv1\pmod M$, and $z\in\mathbb Q^\times$,
we have
\begin{equation}\label{eq:single-fold}
\begin{aligned}
L\!\left(\frac{\beta}{q}+z\right)
 &=L_-\!\left(\frac{d}{q}+\frac{1}{q^2z}\right)
   -L_-\!\left(\frac{d}{q}\right)
 &&\text{(inversion for $L$)},\\
L_-\!\left(\frac{\beta}{q}+z\right)
 &=L\!\left(\frac{d}{q}+\frac{1}{q^2z}\right)
   -L\!\left(\frac{d}{q}\right)
 &&\text{(inversion for $L_-$)}.
\end{aligned}
\end{equation}
\end{lem}

\begin{proof}
Under the hypotheses of \eqref{eq:single-fold}, the matrix with rows
$(\beta,(\beta d-1)/q)$ and $(q,d)$ belongs to both $\overline{\Gamma}$
and $J\overline{\Gamma}J^{-1}$. Applying its inverse to the cusps
$\beta/q+z$ and $\infty$ gives the two inversion formulas.
\end{proof}

To meet the divisibility and congruence conditions on the inversion
parameters, we use polynomial divisors with a prescribed linear coefficient.

\begin{lem}\label{lem:cyclotomic-linear}
Let $a,b,c$ be positive integers. There exists a multiple $d$ of $b$
such that, for every integer $j$ with $|j|\le c$, the polynomial
$(y^d-1)/(y^b-1)$ has a monic divisor $P_j(y)\in\mathbb Z[y]$ satisfying
\[
P_j(y)\equiv1+jy\pmod{y^2},
\qquad P_j(x)\equiv1\pmod a
\quad\text{for every integer $x$ prime to $a$}.
\]
\end{lem}

\begin{proof}
To prescribe the linear coefficient, we construct $c$ distinct factors, each of the linear coefficients $1$ and $-1$, and all taking the value $1$ modulo $a$ at units modulo $a$.
Write $\Phi_e$ for the $e$th cyclotomic polynomial and $\varphi$ for
Euler's totient function. By Dirichlet's theorem \cite[Chapter~4]{Davenport2000}, choose $2c$ distinct
primes $\lambda_1,\mu_1,\ldots,\lambda_c,\mu_c$ greater than $b$ and
congruent to $1$ modulo $a\varphi(a)$.
The factors $\Phi_{\lambda_i}(y)$ have linear coefficient $1$.
For $x$ prime to $a$, the sum of the first $\lambda_i-1$ powers of $x$
starting at $x^0$ is zero modulo $a$: it consists of a multiple of $a$
blocks of length $\varphi(a)$, each with the same sum modulo $a$.
Thus $\Phi_{\lambda_i}(x)\equiv1\pmod a$. The identity
\[
\Phi_{\lambda_i\mu_i}(y)\Phi_{\lambda_i}(y)
=\Phi_{\lambda_i}(y^{\mu_i})
\]
shows that $\Phi_{\lambda_i\mu_i}(y)\equiv1-y\pmod{y^2}$ and
$\Phi_{\lambda_i\mu_i}(x)\equiv1\pmod a$ for $x$ prime to $a$.
Take $d$ to be a common multiple of $b$ and all $\lambda_i\mu_i$.
None of the indices $\lambda_i$ or $\lambda_i\mu_i$ divides $b$.
The product of $|j|$ distinct factors of the required sign is $P_j$,
with $P_0=1$.
\end{proof}

To vary the exponent in the inversion formulas while preserving both cusp
labels in the difference from Proposition~\ref{prop:single-aux}, we use
the following criterion for equality of cusp labels.

\begin{lem}\label{prop:single-height}
Let $a/b$ be a reduced fraction with $b>0$ and let $x,y\in\mathbb Q$
be different from $a/b$. If
\[
\frac{1}{b^2(x-a/b)}-\frac{1}{b^2(y-a/b)}\in M\mathbb Z,
\]
then $L_-(x)=L_-(y)$.
\end{lem}

\begin{proof}
Choose $g=\left(\begin{smallmatrix}a&r\\ b&s\end{smallmatrix}\right)
\in\mathrm{SL}_2(\mathbb Z)$ to send $\infty$ to $a/b$. Then
\[
g^{-1}y-g^{-1}x
=\frac{1}{b^2(x-a/b)}-\frac{1}{b^2(y-a/b)}.
\]
If the right-hand side is $k\in M\mathbb Z$, then
$g\left(\begin{smallmatrix}1&k\\0&1\end{smallmatrix}\right)g^{-1}$
belongs to $\Gamma(M)$, fixes $a/b$, and sends $x$ to $y$.
The cusp stabilizer at $a/b$ has zero image under $\pi_-$, so
$L_-(x)=L_-(y)$.
\end{proof}

\subsubsection{Representation of the Label Group by Differences along Prime-Power Translations}\label{sec:single-matrix}\label{sec:single-aux-cusp}

The preceding subsection showed that if two translation parameters $t$
and $t'$ are sufficiently far apart in $\mathbb Q_p$, then
$\ell_t(g)-\ell_{t'}(g)$ takes every value in $\Delta$ as $g$ varies.
We use this pairwise surjectivity to find one matrix that works for all
labels as the translation varies. The main result,
Proposition~\ref{prop:single-aux}, states that for every sufficiently large
$H$, there is a single auxiliary cusp $u/B$ such that every element of
$\Delta$ occurs as $L_-(x/p^H)-L_-(u/B+x/p^H)$ for some integer $x$.
We also prescribe congruence conditions on $B$ and on the numerators of
$u/B+x/p^H$ for use in the next subsection, where we transfer the labels
to fractions of exact denominator $p^n$.

In the following, we consider the problem of moving a given cusp $y_0$
by a single matrix $g\in P_H$ so that the differences
$L_-(t)-L_-(t+gy_0)$ exhaust $\Delta$ as $t=x/p^H$ varies with $x$
in a prescribed residue class modulo $p^b$ and divisible by $m$.
Fix a cusp $y_0\in\mathbb Q$
and write the translation parameters as $t_i=x_i/p^H$. For $g\in P_H$,
the matrix $U(t_i)gU(-t_i)\in\Gamma(M)$ sends $t_i+y_0$ to $t_i+gy_0$.
The transformation law for $L_-$ therefore gives
\[
L_-(t_i)-L_-(t_i+gy_0)
=L_-(t_i)-L_-(t_i+y_0)-\ell_{t_i}(g).
\]
The first two terms on the right are independent of $g$. Thus
Proposition~\ref{prop:single-separation} gives surjectivity of the
difference between the left-hand sides for indices $i$ and $j$ as $g$ varies,
provided $t_i$ and $t_j$ are sufficiently far apart in $\mathbb Q_p$.
Proposition~\ref{prop:single-moment} uses this pairwise surjectivity
to find a single $g$ for which the cusp-label expressions exhaust
$\Delta$ as $i$ varies.

Put $D=|\Delta|$ and suppose $D>1$.

\begin{prop}\label{prop:single-moment}
For $H$ sufficiently large, for every $y_0\in\mathbb Q$ and every
$a\in\mathbb Z/p^b\mathbb Z$, there exist integers $x_1,\ldots,x_{D^2}$
divisible by $m$ and congruent to $a$ modulo $p^b$, and a matrix
$g\in P_H$, such that, with $t_i=x_i/p^H$,
\[
\bigl\{L_-(t_i)-L_-(t_i+gy_0)\mid 1\le i\le D^2\bigr\}=\Delta.
\]
\end{prop}

\begin{proof}
We choose $D^2$ numerators satisfying the prescribed congruences,
with the corresponding translations far enough apart for
Proposition~\ref{prop:single-separation} to apply to every pair. Choose an integer $x_1$ divisible by $m$ and congruent
to $a$ modulo $p^b$, and set
\[
x_i=x_1+(i-1)mp^b,\qquad t_i=x_i/p^H\qquad(1\le i\le D^2).
\]
All $x_i$ satisfy the required congruences. For $i\ne j$,
$\operatorname{ord}_p(t_i-t_j)=b+\operatorname{ord}_p(i-j)-H$.
For $H$ sufficiently large in terms of $p,b,D,A_0$, every such valuation
is less than $-A_0$.

To find a single $g$ for which all labels in $\Delta$ occur, we compute the expected
number of ordered pairs of translations with equal labels. Write
\[
c_i(g)=L_-(t_i)-L_-(t_i+gy_0)
      =L_-(t_i)-L_-(t_i+y_0)-\ell_{t_i}(g).
\]
Choose a tuple uniformly from the finite set
$\{(\ell_{t_i}(g))_{i=1}^{D^2}\mid g\in P_H\}$ and take any $g\in P_H$
that gives the chosen tuple. For $i\ne j$,
$c_i(g)-c_j(g)$ is a constant minus a surjective homomorphism to
$\Delta$ by Proposition~\ref{prop:single-separation}.
Every fibre of the homomorphism has the same size, so
$\Pr(c_i(g)=c_j(g))=1/D$. The expected number of ordered pairs
$(i,j)$ with $c_i(g)=c_j(g)$, including $i=j$, is therefore
\[
D^2+\frac{D^2(D^2-1)}{D}=D^3+D^2-D.
\]
Suppose $S_g=\{c_i(g)\mid 1\le i\le D^2\}\subsetneq\Delta$.
For $v\in S_g$, put $n_v(g)=\#\{i\mid 1\le i\le D^2,\ c_i(g)=v\}$.
Since $|S_g|\le D-1$ and $\sum_{v\in S_g}n_v(g)=D^2$, Cauchy--Schwarz gives
\[
\#\{(i,j)\in\{1,\ldots,D^2\}^2\mid c_i(g)=c_j(g)\}
=\sum_{v\in S_g}n_v(g)^2
\ge \frac{\bigl(\sum_{v\in S_g}n_v(g)\bigr)^2}{|S_g|}
\ge \frac{D^4}{D-1}.
\]
Since $D^3+D^2-D<D^4/(D-1)$, not every $g$ can miss a value.
Any $g\in P_H$ for which all values occur is a matrix
with the required property.
\end{proof}

\begin{prop}\label{prop:single-aux}
For every sufficiently large $H\ge s$, there is a single auxiliary cusp
represented by a reduced fraction $u/B$ with $B>1$ prime to $p$, such
that for each $v\in\Delta$ there is an integer $x_v$ with
\begin{equation}\label{eq:single-witness}
L_-(x_v/p^H)-L_-\!\left(u/B+x_v/p^H\right)=v.
\end{equation}
Moreover, given $\beta_0\in(\mathbb Z/p^H\mathbb Z)^\times$ and $\delta\in(\mathbb Z/M\mathbb Z)^\times$, we can further choose $u/B$ and all the $x_v$ so that $m\mid B$ and $B\bmod p^H=\beta_0$, and so that, for every $v\in\Delta$, $d_v=Bx_v+up^H>0$, $d_v\bmod M=\delta$, and $u/B+x_v/p^H=d_v/(Bp^H)$ is a reduced fraction.
\end{prop}

\begin{proof}[Proof of Proposition~\ref{prop:single-aux}]
We may assume $\Delta\ne0$. For $\Delta=0$, the label-difference
condition is automatic and the congruence choices below suffice.
Fix $H\ge s$ sufficiently large. We seek one fraction $u/B$ and, for each
$v\in\Delta$, an integer $x_v$. The main goal is to realize each $v\in\Delta$
as a label difference with the same auxiliary cusp $u/B$:
\[
\textup{(i)}\quad L_-(x_v/p^H)-L_-(u/B+x_v/p^H)=v
                      \qquad (v\in\Delta).
\]
Writing $u/B+x_v/p^H=d_v/(Bp^H)$, we also require the following
conditions:
\[
\begin{aligned}
\textup{(ii)}\quad & m\mid B,\qquad B\bmod p^H=\beta_0,\\
\textup{(iii)}\quad & d_v\bmod M=\delta && (v\in\Delta),\\
\textup{(iv)}\quad & B>1,\quad \gcd(u,B)=1,\quad
                      d_v>0,\quad \gcd(d_v,Bp^H)=1 && (v\in\Delta).
\end{aligned}
\]

We first prove \textup{(i)} using Proposition~\ref{prop:single-moment}.
For any reduced fraction $y_0=u_*/B_*$ with $p\nmid B_*$ and any class
$a$ modulo $p^b$, the proposition gives a single $g\in\Gamma(Mp^{2H})$
and integers $x_i$ divisible by $m$ and congruent to $a$ modulo $p^b$.
Write $\binom{u}{B}=g\binom{u_*}{B_*}$. Since
$(u,B)\equiv(u_*,B_*)\pmod{Mp^{2H}}$, we have $p\nmid B$ and $gy_0=u/B$.
The differences
\[
L_-(x_i/p^H)-L_-(u/B+x_i/p^H)
\]
exhaust $\Delta$, so for each $v\in\Delta$ we take $x_v=x_i$ with
label difference $v$.

We now choose $u_*/B_*$ and $a$ so that \textup{(ii)} and
\textup{(iii)} follow for the $g$ and $x_i$ supplied by
Proposition~\ref{prop:single-moment}. Choose $B_*>1$ divisible by $m$
with $B_*\bmod p^H=\beta_0$, using $p\nmid m$. For a choice $x_v=x_i$,
the congruences for $(u,B)$ and $x_i$, together with $H\ge b$, give
\[
d_v\equiv u_*p^H\pmod m,\qquad d_v\equiv B_*a\pmod{p^b}.
\]
Hence \textup{(iii)} requires $u_*p^H\equiv\delta\pmod m$ and
$B_*a\equiv\delta\pmod{p^b}$. By the Chinese remainder theorem choose
$u_*$ prime to $B_*$ with $u_*p^H\equiv\delta\pmod m$, and take
$a=\delta B_*^{-1}\bmod p^b$. For the resulting $g$ and $x_i$,
we have \textup{(i)}--\textup{(iii)}, and $\gcd(u,B)=1$.

We arrange $B>1$ in \textup{(iv)} while preserving \textup{(i)}--\textup{(iii)}.
If $B\le1$, first add a suitable integer multiple of $Mp^{2H}$ to $u/B$
if needed to make $u\ne0$. Periodicity preserves $L_-(x_i/p^H+u/B)$.
To make the denominator greater than $1$ without changing its class
modulo $Mp^{2H}$, choose $k\in\mathbb Z$ with $B+kMp^{2H}u>1$,
which is possible since $u\ne0$, and set
\[
h=\begin{pmatrix}1&0\\ kMp^{2H}&1\end{pmatrix}\in\Gamma(Mp^{2H}).
\]
Then $h(u/B)=u/(B+kMp^{2H}u)$.
For $t_i=x_i/p^H$, the conjugate $U(t_i)hU(-t_i)\in\Gamma(M)$
fixes $t_i$ and therefore has $\pi_-$-value zero. The label transformation
law gives $L_-(t_i+h(u/B))=L_-(t_i+u/B)$. Both adjustments preserve
$(u,B)\bmod Mp^{2H}$. Keep the notation $u/B$ for the adjusted fraction.

We complete the verification of \textup{(iv)} by making $d_v$ positive and checking that
$d_v/(Bp^H)$ is reduced. For each $v$, take $x_v=x_i$ giving
\textup{(i)}. Since $d_v\bmod M=\delta$, we have $p\nmid d_v$.
Also $\gcd(d_v,B)=\gcd(up^H,B)=1$, since $\gcd(u,B)=1$ and $p\nmid B$.
Adding a sufficiently large positive multiple of $Mp^H$ to $x_v$
makes $d_v>0$ and preserves \textup{(i)} and \textup{(iii)}.
\end{proof}

\subsubsection{Proof of Single-Coordinate Surjectivity}\label{sec:single-transfer}

We prove Theorem~\ref{thm:cusp-single-restated}: the map $f_n$ is
surjective for all sufficiently large $n$. The proof uses two ingredients.
First, Proposition~\ref{prop:single-aux} represents every element of
$\Delta$ as a difference of cusp labels using the same auxiliary cusp.
Second, the inversion formulas in Lemma~\ref{lem:single-inversion}
allow us to realize each difference, up to a common additive constant,
as the label of a reduced fraction with denominator $p^n$ and numerator
congruent to $a_0$ modulo $p^s$.

\begin{proof}
We may assume that $\Delta$
is nontrivial. To prove surjectivity, it suffices to find, for each sufficiently large $n$,
an element $K_n\in\Delta$ independent of $v$ and, for every $v\in\Delta$, an integer
$a_{v,n}$ such that
\[
a_{v,n}\equiv a_0\pmod{p^s},
\qquad L(a_{v,n}/p^n)=v+K_n,
\]
where $L$ is the cusp label function. The congruence puts
$a_{v,n}\bmod p^n$ in $U_n$, and the labels $v+K_n$ exhaust $\Delta$. 

Recall that $L_-(x)=L(-x)$ for $x\in\mathbb Q$. Fix a residue class
$a$ attained by powers of $p$ modulo $m$, and consider $n$ with
$p^n\equiv a\pmod m$. Choose $H\ge s$ sufficiently large with
$p^H\equiv a\pmod m$.

By Proposition~\ref{prop:single-aux}, there exists a reduced fraction
$u/B$ with $m\mid B$ and $B\equiv-a_0^{-1}\pmod{p^H}$ such that,
for each $v\in\Delta$, there exists an integer $x_v$ with
\begin{equation}\label{eq:single-main-witness}
L_-\left(\frac{x_v}{p^H}\right)-L_-\left(\frac{u}{B}+\frac{x_v}{p^H}\right)=v.
\end{equation}
By Proposition~\ref{prop:single-aux}, writing $u/B+x_v/p^H$ over
the common denominator $Bp^H$ gives the reduced fraction
\[
\frac{u}{B}+\frac{x_v}{p^H}=\frac{d_v}{Bp^H},
\qquad d_v>0,\qquad d_v\equiv1\pmod M.
\]

We will express $L(a_{v,n}/p^n)$ as the difference in
\eqref{eq:single-main-witness} plus a term independent of $v$.

We now study the variation of $L_-$ near $d_v/(Bp^h)$ for $h\ge H$.
Recall the inversion formula for $L$ in \eqref{eq:single-fold}:
\[
L\!\left(\frac{\beta}{q}+z\right)
=L_-\!\left(\frac{d}{q}+\frac{1}{q^2z}\right)
 -L_-\!\left(\frac{d}{q}\right),
\]
where $q$ is a positive multiple of $M$, $\beta,d\in\mathbb Z$
satisfy $\beta d\equiv1\pmod q$ and $d\equiv1\pmod M$, and
$z\in\mathbb Q^\times$.
Since $M=mp^b$, $m\mid B$, and $h\ge H\ge s\ge b$, both
$Bp^h$ and $Bp^{h+w}$ are multiples of $M$ for $w\ge0$.
For $d=d_v$ and $q=Bp^h$, the fraction $d/q$ at $h=H$ is
$u/B+x_v/p^H$, the argument of the second $L_-$ value in
\eqref{eq:single-main-witness}. Leaving $z$ arbitrary, the inversion formula reads
\begin{equation}\label{eq:single-plan-inversion-F}
L\!\left(\frac{\beta}{Bp^h}+z\right)
=L_-\!\left(\frac{d_v}{Bp^h}+\frac{1}{B^2p^{2h}z}\right)
 -L_-\!\left(\frac{d_v}{Bp^h}\right).
\end{equation}
Recall the inversion formula for $L_-$ in \eqref{eq:single-fold},
with the same hypotheses on $q,\beta,d,z$:
\[
L_-\!\left(\frac{\beta}{q}+z\right)
=L\!\left(\frac{d}{q}+\frac{1}{q^2z}\right)-L\!\left(\frac{d}{q}\right).
\]
To apply the inversion formula for $L_-$ in \eqref{eq:single-fold}, suppose that the parameters $q',d',\beta',z'$
satisfy
\[
\frac{\beta'}{q'}+z'
=\frac{d_v}{Bp^h}+\frac{1}{B^2p^{2h}z}.
\]
If the hypotheses of the inversion formula for $L_-$ are met, then
\begin{equation}\label{eq:single-plan-inversion-reflected}
L_-\!\left(\frac{d_v}{Bp^h}+\frac{1}{B^2p^{2h}z}\right)
=L\!\left(\frac{d'}{q'}+\frac{1}{(q')^2z'}\right)-L\!\left(\frac{d'}{q'}\right).
\end{equation}
Substituting \eqref{eq:single-plan-inversion-reflected} into
\eqref{eq:single-plan-inversion-F} gives
\begin{equation}\label{eq:single-plan-combined}
L\!\left(\frac{\beta}{Bp^h}+z\right)
=\left[L\!\left(\frac{d'}{q'}+\frac{1}{(q')^2z'}\right)
-L_-\!\left(\frac{d_v}{Bp^h}\right)\right]
-L\!\left(\frac{d'}{q'}\right).
\end{equation}
Fix a sufficiently large $n$ with $p^n\equiv a\pmod m$. We seek
parameters satisfying the hypotheses of both inversions such that,
for every $v\in\Delta$,
\begin{enumerate}
\item The argument of $L$ on the left of \eqref{eq:single-plan-combined}
is
\[
\frac{\beta}{Bp^h}+z=\alpha_{v,n}:=\frac{a_{v,n}}{p^n},
\qquad a_{v,n}\in\mathbb Z,\qquad a_{v,n}\equiv a_0\pmod{p^s}.
\]
\item The bracketed difference in \eqref{eq:single-plan-combined}
equals the difference in \eqref{eq:single-main-witness}:
\begin{equation}\label{eq:single-plan-target-difference}
L\!\left(\frac{d'}{q'}+\frac{1}{(q')^2z'}\right)
-L_-\!\left(\frac{d_v}{Bp^h}\right)
=L_-\!\left(\frac{x_v}{p^H}\right)
-L_-\!\left(\frac{u}{B}+\frac{x_v}{p^H}\right)=v.
\end{equation}
\end{enumerate}
Note that $-L(d'/q')$ does not depend on $v$ if $d'/q'$ is chosen
independently of $v$.

To obtain the denominator $p^n$ in (1), write
\[
z=\frac{R_v}{Bp^n},\qquad a_{v,n}=\frac{\beta p^{n-h}+R_v}{B},
\]
where $R_v>0$ is an integer and $\beta d_v\equiv1\pmod{Bp^h}$.
Take $d'$ and $q'$ common to all $v$.
To apply the inversion formula for $L_-$ to
\eqref{eq:single-plan-inversion-F}, we need an integer $\beta'$.
Take $q'=Bp^{h+w}$ and $z'=1/(q'R_v)$, with $H\le h\le w$ and $2h\le n$,
so that $\beta'$ is integral exactly when $R_v\mid p^{n+w-h}-1$:
\[
\frac{\beta'}{q'}+z'=\frac{d_v}{Bp^h}+\frac{p^{n-2h}}{BR_v}
\quad\Longleftrightarrow\quad
\beta'=d_vp^w+\frac{p^{n+w-h}-1}{R_v}.
\]

The above choices must meet three requirements.
\begin{enumerate}
\item[(i)] To make $a_{v,n}$ integral and congruent to $a_0$ modulo $p^s$, require
\begin{equation}\label{eq:single-condition-i}
\begin{aligned}
p^h&\equiv p^H\pmod B, & R_v&\equiv-d'\pmod B,\\
d'&\equiv u^{-1}p^{n-2H}\pmod B, & d'&\equiv-Ba_0\pmod{p^H}.
\end{aligned}
\end{equation}
\item[(ii)] For the inversion formula for $L_-$ in \eqref{eq:single-fold}, impose
\begin{equation}\label{eq:single-condition-ii}
BR_v\mid p^{n+w-h}-1,\qquad
R_v\equiv-d'-d_v(d')^2p^w\pmod{p^{h+w}}.
\end{equation}
For \eqref{eq:single-plan-inversion-reflected}, the divisibility
makes $\beta'$ integral and gives $\beta'\equiv d_vp^w\pmod B$.
Thus $d'\beta'\equiv p^{n+w-h}\equiv1\pmod B$ by \eqref{eq:single-condition-i}.
Modulo $q'/B=p^{h+w}$, the congruence for $R_v$ and $w\ge h$ give
\[
R_v^{-1}\equiv-(d')^{-1}+d_vp^w,\qquad
\beta'\equiv d_vp^w-R_v^{-1}\equiv(d')^{-1}.
\]
Hence $d'\beta'\equiv1\pmod{q'}$. Also $d'\equiv1\pmod M$:
the two congruences for $d'$ in \eqref{eq:single-condition-i} give $d'\equiv1$ modulo $p^H$ and
modulo $m$, using $up^H\equiv1\pmod m$ and $p^n\equiv p^H\pmod m$.

To evaluate the first label in \eqref{eq:single-plan-target-difference},
the congruences for $R_v$ modulo $B$ and $p^{h+w}$ give
\[
\frac{d'+R_v}{q'}\equiv
-\frac{(d')^2(d_v-up^h)}{Bp^h}\pmod{\mathbb Z}.
\]
Indeed, after multiplication by $q'$ the two sides agree modulo both
$B$ and $p^{h+w}$. Since $L$ is $1$-periodic and $L_-(x)=L(-x)$, we get
\[
L\!\left(\frac{d'}{q'}+\frac{1}{(q')^2z'}\right)
=L\!\left(\frac{d'+R_v}{q'}\right)
=L_-\!\left(\frac{(d')^2(d_v-up^h)}{Bp^h}\right).
\]
\item[(iii)] To recover the difference $v$ in
\eqref{eq:single-main-witness}, choose $h$ so that
\begin{equation}\label{eq:single-condition-iii}
\begin{aligned}
L_-\!\left(\frac{(d')^2(d_v-up^h)}{Bp^h}\right)
 &=L_-\!\left(\frac{x_v}{p^H}\right),\\
L_-\!\left(\frac{d_v}{Bp^h}\right)
 &=L_-\!\left(\frac{u}{B}+\frac{x_v}{p^H}\right).
\end{aligned}
\end{equation}
\end{enumerate}

We now choose a single set of parameters satisfying
\eqref{eq:single-condition-i}--\eqref{eq:single-condition-iii}.
For each residue class of $p^n$ modulo $B$, fix $d'<0$ satisfying its
two congruences in \eqref{eq:single-condition-i} by the Chinese remainder
theorem, since $\gcd(B,p)=1$, and put $T=-d'$.
Let $r$ be the multiplicative order of $p$ modulo
$mB^2T^2\prod_{v\in\Delta}d_v$. Apply Lemma~\ref{lem:cyclotomic-linear}
with $a=B$, $b=r$ and $c=T\max_{v\in\Delta}d_v$, and write $W$ for
the resulting exponent. Since $r\mid W$, the congruences
$h\equiv H\pmod r$ and $h\equiv n\pmod{W-1}$ are compatible.
Take the least solution $h\ge H$ and set $w=(n-h)/(W-1)$.
As $h$ is bounded, $w\ge h$ and $n\ge2h$ for $n$ sufficiently large.
Put $X=p^w$ and $R_v=T P_{-Td_v}(X)>0$.

\emph{Verification of \eqref{eq:single-condition-i}.}
The modulus defining $r$ is a multiple of $B$, so
$h\equiv H\pmod r$ gives $p^h\equiv p^H\pmod B$.
Lemma~\ref{lem:cyclotomic-linear} gives $P_{-Td_v}(X)\equiv1\pmod B$,
hence $R_v\equiv T=-d'\pmod B$. The two congruences for $d'$ hold by choice.

\emph{Verification of \eqref{eq:single-condition-ii}.}
Let $E_0$ be the multiplicative order of $p$ modulo $BT$.
As $E_0\mid r$, we have $BT\mid X^r-1$. Since $P_{-Td_v}(y)$
divides $(y^W-1)/(y^r-1)$, it follows that
$BR_v\mid X^W-1=p^{n+w-h}-1$.
The linear coefficient of $P_{-Td_v}$ gives
$R_v\equiv T-d_vT^2X\pmod{p^{h+w}}$, since $p^{h+w}\mid X^2$.

\emph{Verification of \eqref{eq:single-condition-iii}.}
The congruence $h\equiv H\pmod r$ and $h\ge H\ge b$ give
$MBT^2\prod_{v\in\Delta}d_v\mid p^h-p^H$.
For the first equality, apply Lemma~\ref{prop:single-height} at $-T^2u/B$:
substitute $x=T^2(d_v-up^h)/(Bp^h)$ into the expression
$1/[B^2(x+T^2u/B)]$ in the lemma. Subtracting the value obtained
with $h=H$ gives
\[
\frac{p^h}{BT^2d_v}-\frac{p^H}{BT^2d_v}
=\frac{p^h-p^H}{BT^2d_v}\in M\mathbb Z.
\]
At $h=H$, the argument of $L_-$ is
$T^2x_v/p^H\equiv x_v/p^H\pmod{\mathbb Z}$, since $T^2\equiv1\pmod{p^H}$.

For the second equality, apply Lemma~\ref{prop:single-height} at $0$:
for the cusp $0=0/1$, the expression in the lemma is $1/x$. At
$x=d_v/(Bp^h)$, subtracting the value obtained with $h=H$ gives
\[
\frac{1}{d_v/(Bp^h)}-\frac{1}{d_v/(Bp^H)}
=\frac{B(p^h-p^H)}{d_v}\in M\mathbb Z.
\]
At $h=H$, the argument of $L_-$ is
$d_v/(Bp^H)=u/B+x_v/p^H$.

The congruences
in \eqref{eq:single-condition-i} and \eqref{eq:single-condition-ii} give
\[
\beta p^{n-h}+R_v\equiv0\pmod B,\qquad
\beta p^{n-h}+R_v\equiv Ba_0\pmod{p^s}.
\]
For the first congruence use $\beta\equiv (up^H)^{-1}\pmod B$
and $p^h\equiv p^H\pmod B$. For the second use $n-h\ge h\ge H\ge s$.
Thus $a_{v,n}$ satisfies (1).

By \eqref{eq:single-condition-ii}, \eqref{eq:single-condition-iii},
and \eqref{eq:single-plan-combined}, the cusp $a_{v,n}/p^n$ has label
$v-L(d'/q')$. For fixed $n$, $L(d'/q')$ is independent of $v$, so these
labels exhaust $\Delta$ as $v$ varies. For each residue of $p^n$ modulo $m$, the corresponding $B$ is fixed,
and $p^n$ has only finitely many residues modulo $B$.
Taking the maximum of the lower bounds on $n$ over these choices proves
surjectivity for all sufficiently large $n$.
\end{proof}

\section{\texorpdfstring{$\ell$}{ell}-adic valuations of cyclotomic \texorpdfstring{$L$}{L}-values in the \texorpdfstring{$\mathbb Z_p$}{Zp}-extension}\label{sec:cyclotomic-valuations-main}
In this section we study the $\ell$-adic valuations of algebraic
central $L$-values in the cyclotomic $\mathbb Z_p$-twist family of a
fixed newform. The main invariant is the boundary congruence depth
$m_\ell(F;p)$, introduced in Section~\ref{sec:cyclotomic-modular-symbols}.
We give fixed-level descriptions of this depth
(Lemmas~\ref{lem:congruence-depth} and~\ref{lem:congruence-depth-at-p})
and, for a newform attached to an elliptic curve, relate $m_p(F;p)$
to a ratio of periods (Proposition~\ref{prop:boundary-depth-neron-period}).
For fixed $f$ and $p$, the depth vanishes for all but finitely many
$\ell$ (Remark~\ref{rem:depth-almost-all-primes}).

Boundary congruences give a lower bound for the valuations at
sufficiently large conductor. Assuming the joint cusp surjectivity
conjecture of Section~\ref{sec:cusp-equidistribution}, we show that,
for $\ell\ne p$, this bound is attained for every sufficiently ramified
twist (Theorem~\ref{thm:main-valuation-away-p}). The proof uses Galois
averaging to isolate a single cusp contribution. For $\ell=p$, we use cusp surjectivity and the Hecke relations for
Mazur--Tate polynomials. Under the same conjectural hypothesis,
the minimum valuation in each sufficiently large layer differs from
$m_p(F;p)$ by a bounded amount, including when $p^2\mid N$
(Theorem~\ref{thm:main-cyclotomic-p}). When $p^2\nmid N$, we obtain
pointwise formulas in the ordinary and good supersingular cases
(Theorem~\ref{thm:main-valuation-pointwise}). We also identify the
ordinary $\mu$-invariant and, when $p\nmid N$ and $a_p(f)=0$, both signed
$\mu$-invariants with $m_p(F;p)$
(Theorem~\ref{thm:cyclotomic-mu-depth}). For elliptic curves,
the period comparison yields the analytic $\mu$-vanishing conjectures
of Greenberg and Pollack as formulated in
Conjecture~\ref{conj:main-elliptic-mu}
(Corollary~\ref{cor:main-elliptic-mu}).
For $p=2,3$, there is only one cusp coordinate, so
Theorem~\ref{thm:cusp-single-restated} makes all these applications
unconditional.

\subsection{Modular symbols and boundary congruence depth}\label{sec:cyclotomic-modular-symbols}
In this section, we introduce the modular symbols and period normalizations used below,
and define the boundary congruence depth $m_\ell(F;p)$. For a newform attached to an elliptic curve,
Proposition~\ref{prop:boundary-depth-neron-period} expresses $m_p(F;p)$
as the valuation of a ratio of periods.

Let $N$ be a positive integer and $A$ a commutative ring.
There is a left action of $\mathrm{GL}_2^+(\mathbb Q)$ on
$\mathbb P^1(\mathbb Q)$ by matrix multiplication on column representatives:
\[
g\binom{u}{v}=\binom{au+bv}{cu+dv},
\qquad g=\begin{pmatrix}a&b\\ c&d\end{pmatrix}.
\]
For $x\in\mathbb P^1(\mathbb Q)$, write $[x]$ for the divisor supported at $x$ with coefficient $1$.
Extend $[x]\mapsto[gx]$ $A$-linearly to the divisor module $A[\mathbb P^1(\mathbb Q)]$.

The $A$-module of $A$-valued modular symbols on $\Gamma_0(N)$ is
\[
\operatorname{Hom}_{\Gamma_0(N)}
   \bigl(A[\mathbb P^1(\mathbb Q)]^0,A\bigr),
\]
where $A[\mathbb P^1(\mathbb Q)]^0$ is the $A$-module of degree-zero divisors,
$\operatorname{Hom}_{\Gamma_0(N)}$ denotes $A$-linear equivariant maps, and
$\Gamma_0(N)$ acts trivially on the target $A$. For a symbol $H$ and $x,y\in\mathbb P^1(\mathbb Q)$,
put $H[x,y]=H([x]-[y])$.

For $g\in\mathrm{GL}_2^+(\mathbb Q)$, the pullback of $H$ by $g$ is
$(H|g)[x,y]=H[gx,gy]$. If
$\Gamma_0(N)g\Gamma_0(N)=\bigsqcup_j\Gamma_0(N)g_j$, the double-coset
operator sends $H$ to $\sum_j H|g_j$. For a prime $q$, the operators $T_q$ ($q\nmid N$) and $U_q$ ($q\mid N$)
are defined by the same double cosets as for modular forms.
The same pullback formula applies to $\operatorname{diag}(-1,1)$, which normalizes $\Gamma_0(N)$ and
induces the involution $(\iota H)[x,y]=H[-x,-y]$.
For each sign, write
$\operatorname{Hom}_{\Gamma_0(N)}^\pm
 \bigl(A[\mathbb P^1(\mathbb Q)]^0,A\bigr)$
for the submodule of modular symbols $H$ satisfying
$H[-x,-y]=\pm H[x,y]$ for all $x,y\in\mathbb P^1(\mathbb Q)$. 

Let $f$ be a normalized cuspidal newform of weight two, level $N$, and trivial
nebentypus. Write
\[
\operatorname{Hom}_{\Gamma_0(N)}^\pm
  \bigl(\mathbb C[\mathbb P^1(\mathbb Q)]^0,\mathbb C\bigr)[f]
\]
for the simultaneous eigenspace on which $T_q$ ($q\nmid N$) and
$U_q$ ($q\mid N$) act with the same eigenvalues as on $f$.
By the Eichler--Shimura isomorphism and newform theory,
$\operatorname{Hom}_{\Gamma_0(N)}^\pm
  \bigl(\mathbb C[\mathbb P^1(\mathbb Q)]^0,\mathbb C\bigr)[f]$
is one-dimensional over $\mathbb C$ for each sign.
Integration of $2\pi i f(z)\,dz$ along paths between cusps, followed by
the projection $(1\pm\iota)/2$, gives a nonzero vector $\omega_f^\pm$, which
therefore spans the corresponding eigenspace:
\[
\omega_f^\pm[x,y]
 =\pi i\left(\int_y^x f(z)\,dz\pm\int_{-y}^{-x} f(z)\,dz\right)
 \qquad (x,y\in\mathbb P^1(\mathbb Q)).
\]

Fix a prime $\ell$ and take $A$ to be the ring of integers of a finite
extension of $\mathbb Q_\ell$, with ramification index $e$ and
uniformizer $\varpi$. Normalize $\operatorname{ord}_\ell(\ell)=1$.
Let $E=\mathbb Q(a_j(f):j\ge1)$ be the Hecke field, where $a_j(f)$ is the
$j$-th Fourier coefficient of $f$. Fix an embedding
$\overline{\mathbb Q}\hookrightarrow\overline{\mathbb Q}_\ell$ and assume that
$\operatorname{Frac}(A)$ contains the image of $E$.
For each sign, choose a period $\Omega_f^\pm\in\mathbb C^\times$ such that
\[
 F^\pm=\frac{\omega_f^\pm}{\Omega_f^\pm}
\]
is an $E$-valued $\ell$-primitive integral modular symbol, meaning
that all its values are $\ell$-integral and at least one is an
$\ell$-adic unit (see \cite[Remark~5.4.10]{Bellaiche2021}).

Let $\chi$ be a primitive Dirichlet character of conductor $M$.
We use the coefficient-twist convention
\[
 L(s,f\otimes\chi^{-1})
 =\sum_{{n}\ge1}\frac{a_{{n}}(f)\chi^{-1}({n})}{{n}^s},
\]
initially for $\operatorname{Re}(s)$ sufficiently large and then by analytic
continuation, with $\chi^{-1}({n})=0$ when $({n},M)>1$.
The algebraic central value is given by
\begin{equation}\label{eq:algebraic-central-value}
L^{\mathrm{alg}}(1,f\otimes\chi^{-1})
 \mathrel{:=}\frac{\tau(\chi)L(1,f\otimes\chi^{-1})}{2\Omega_f^{\chi(-1)}}
 =\frac12\sum_{a\in(\mathbb Z/M\mathbb Z)^\times}\chi(a)
     F^{\chi(-1)}[a/M,\infty]
 \in A[\operatorname{Im}\chi]\qquad(M>2),
\end{equation}
where $\tau(\chi)=\sum_{a\in(\mathbb Z/M\mathbb Z)^\times}\chi(a)e^{2\pi i a/M}$
is the Gauss sum of $\chi$.
The terms indexed by $a$ and $-a$ in the half-sum are equal, so the displayed
value is integral even when $\ell=2$. It belongs to $E(\operatorname{Im}\chi)$,
and we compute its $\ell$-adic valuation using the fixed embedding.

The next two subsections address the following question:
Fix a prime $p$. As $\chi$ ranges over characters of the cyclotomic
$\mathbb Z_p$-extension of $\mathbb Q$, viewed as primitive Dirichlet characters
of conductor $M=p^n$, how does
$\operatorname{ord}_\ell L^{\mathrm{alg}}(1,f\otimes\chi^{-1})$
vary with $n$ and $\chi$?

In the cyclotomic $p$-adic family, the $\ell$-divisibility of the algebraic central
values is closely related to the congruence depth of the associated modular symbol
with respect to boundary symbols.

For a congruence subgroup $G\subseteq\mathrm{SL}_2(\mathbb Z)$,
a boundary symbol on $G$ is a symbol $B$ of the form
\[
 B[x,y]=h({}_{{G}}[x])-h({}_{{G}}[y])
 \qquad(x,y\in\mathbb P^1(\mathbb Q)),
\]
where $h:G\backslash\mathbb P^1(\mathbb Q)\to A$ and ${}_{{G}}[x]$ denotes the
$G$-orbit of $x$.

Write $F=F^+$. Define the $p$-depletion over $\operatorname{Frac}(A)$ by
\[
 F^{[p]}[x,y]=F[x,y]-\frac1p\sum_{b\bmod p}F[x+b/p,y+b/p].
\]
The symbol $F^{[p]}$ is invariant under $\Gamma_1(Np^2)$.
The normalized $p$-depletion is the $A$-valued symbol
\[
 F^\ast=
 \begin{cases}
 pF^{[p]},&p^2\nmid N,\\
 F^{[p]},&p^2\mid N.
 \end{cases}
\]
When $p^2\mid N$, the relation $U_pF=0$ gives $F^{[p]}=F$.
Define 
\begin{equation}\label{eq:depth-depleted-symbol}
 m_\ell(F;p)\mathrel{:=}\sup\left\{
 t\in\mathbb Q_{\ge0}\ \middle|\
 \begin{array}{l}
 F^\ast\equiv B\pmod{\ell^t}\text{ for some boundary symbol }B\\
 \text{on a congruence subgroup of }\mathrm{SL}_2(\mathbb Z)
 \end{array}
 \right\}.
\end{equation}

More generally, for an $A$-valued modular symbol $H$ on a congruence subgroup, let $d_\ell(H)$ denote its boundary
congruence depth, defined by
\begin{equation}\label{eq:depth-symbol-H}
 d_\ell(H)\mathrel{:=}\sup\left\{
 t\in\mathbb Q_{\ge0}\ \middle|\
 \begin{array}{l}
 H\equiv B\pmod{\ell^t}\text{ for some boundary symbol }B\\
 \text{on a congruence subgroup of }\mathrm{SL}_2(\mathbb Z)
 \end{array}
 \right\}.
\end{equation}
Then $m_\ell(F;p)=d_\ell(F^\ast)$.
\par\smallskip\noindent\textit{Remark.}
For $\ell\ne p$, we will show in Lemma~\ref{lem:congruence-depth} that the congruence subgroup in~\eqref{eq:depth-depleted-symbol}
can be taken to be $\Gamma_1(Np^2)$. For $\ell=p$, Lemma~\ref{lem:congruence-depth-at-p} shows that $m_p(F;p)$ is the supremum of the $t\in\mathbb Q_{\ge0}$ for which $F\equiv B\pmod{p^t}$ for some boundary symbol $B$ on $\Gamma_1(N)$.

Take \(\ell=p\), so that \(F\) is a \(p\)-primitive integral plus modular symbol. The following proposition relates $m_p(F;p)$ to a ratio of periods.

\begin{prop}\label{prop:boundary-depth-neron-period}
Let $f$ be the weight-two newform attached to an elliptic curve over
$\mathbb Q$ of conductor $N$.
Let $E$ be the optimal elliptic quotient of $J_1(N)$ attached to $f$.
Let $c_1$ be the Manin
constant of the optimal parametrization $X_1(N)\to E$ with respect to
the N\'eron differential $\omega_{E}$. Then 
\[
m_p(F;p)=\operatorname{ord}_p\!\left(\frac{\Omega_{E}}{2c_1\Omega_f^+}\right).
\]
\end{prop}

\begin{proof}
Put $X=X_1(N)(\mathbb C)$ and $\alpha_f=2\pi i f(z)\,dz$.
Let $j$ be the involution of $X$ induced by
$z\mapsto-\overline z$.
Since $f$ has real Fourier coefficients,
$j^*\alpha_f=\overline{\alpha_f}$.
Thus, by the definition of the plus modular symbol, for every
$C\in H_1(X,\mathbb Z)$,
\[
 F(C)
 =\frac{1}{2\Omega_f^+}
   \left(\int_C\alpha_f+\int_{j_*C}\alpha_f\right)
 =\frac{\operatorname{Re}\int_C\alpha_f}{\Omega_f^+}.
\]
The map
\[
\Gamma_1(N)\longrightarrow H_1(X_1(N)(\mathbb C),\mathbb Z),
\qquad
\gamma\longmapsto\{\gamma\infty,\infty\},
\]
is surjective by \cite[Corollary~2.1.2, p.~12]{Cremona1997}.
Using this surjectivity and Lemma~\ref{lem:congruence-depth-at-p},
which will be proved in Section~\ref{sec:at-p-preliminaries}, we obtain
\[
 m_p(F;p)
 =d_p(F^\ast)
 =d_p(F)
 =\min_{C\in H_1(X,\mathbb Z)}
     \operatorname{ord}_p F(C).
\]

Let $\pi_1:X\to E(\mathbb C)$ be the parametrization induced
by the given optimal quotient $J_1(N)\to E$. Since $E$ is an optimal quotient of $J_1(N)$, the induced map
\[
\pi_{1,*}:H_1(X,\mathbb Z)
\longrightarrow H_1(E(\mathbb C),\mathbb Z)
\]
is surjective (see
\cite[\S3, before Proposition~3.1]{GreenbergVatsal}).  
By the definition of the Manin constant
\[
 \pi_1^*\omega_E=c_1\alpha_f.
\]
Hence, if we denote
\[
 \Lambda_E
 =\left\{
   \int_\delta\omega_E
   \;\middle|\;
   \delta\in H_1(E(\mathbb C),\mathbb Z)
  \right\},
\]
then 
\[
 \left\{
   \int_C\alpha_f
   \;\middle|\;
   C\in H_1(X,\mathbb Z)
  \right\}
 =\frac{1}{c_1}\Lambda_E.
\]
Combining this with the formula for $F(C)$ yields
\[
 F\bigl(H_1(X,\mathbb Z)\bigr)
 =\frac{\operatorname{Re}\Lambda_E}{c_1\Omega_f^+}.
\]

With the convention
$\Omega_E=\int_{E(\mathbb R)}|\omega_E|$,
the standard relation for a real period lattice is (see \cite[\S2.8, p.~30]{Cremona1997})
\[
 \operatorname{Re}\Lambda_E
 =\frac{\Omega_E}{2}\mathbb Z.
\]
Therefore
\[
 F\bigl(H_1(X,\mathbb Z)\bigr)=\mathbb Z\cdot \frac{\Omega_E}{2c_1\Omega_f^+},
 \qquad
\]
which implies that 
\[
 m_p(F;p)
 =\operatorname{ord}_p\!\left(
   \frac{\Omega_E}{2c_1\Omega_f^+}
  \right),
\]
as required.
\end{proof}

\subsection{The case \texorpdfstring{$\ell\ne p$}{ell != p}}
The aim of this section is to determine the $\ell$-adic valuations of
algebraic central $L$-values along the cyclotomic $\mathbb Z_p$-extension
using boundary congruences and Galois averaging.
Theorem~\ref{thm:main-valuation-away-p} shows that these valuations
equal $m_\ell(F;p)$ for all sufficiently ramified twists, assuming
cusp surjectivity, which holds unconditionally for $p=2,3$.

\subsubsection{Main result}

Retain the notation of Section~\ref{sec:cyclotomic-modular-symbols}, with $\ell\ne p$.
Thus $f$ is a normalized weight-two newform of level $N$ and trivial nebentypus,
and $F=F^+$ is its $\ell$-primitive integral plus modular symbol with coefficients in $A$.
We normalize $\operatorname{ord}_\ell(\ell)=1$ and write $m_\ell(F;p)$
for the boundary congruence depth defined in~\eqref{eq:depth-depleted-symbol}.
The algebraic central value $L^{\mathrm{alg}}(1,f\otimes\chi^{-1})$
is normalized as in~\eqref{eq:algebraic-central-value}.

The main result of this section is as follows.

\begin{thm}\label{thm:main-valuation-away-p}
Let $\alpha_1,\ldots,\alpha_r$ be a complete set of representatives of
$(\mathbb Z_p^\times)_{\mathrm{tors}}/\{\pm1\}$, with $\alpha_1=1$.
Let $\chi$ be a character of conductor $p^n$ in the cyclotomic
$\mathbb Z_p$-extension of $\mathbb Q$.
Assume either that $p\in\{2,3\}$ or that Conjecture~\ref{conj:cusp-surjectivity-restated}
holds for this $p$ and these $\alpha_i$.
Then, for $n$ sufficiently large,
\[
\operatorname{ord}_\ell\!\left(L^{\mathrm{alg}}(1,f\otimes\chi^{-1})\right)
=m_\ell(F;p).
\]
\end{thm}

\subsubsection{Preliminaries}\label{sec:away-p-preliminaries}
\newtheorem*{awayremark}{Remark}

For each $m\ge1$, a homomorphism from $\Gamma_1(m)$ to a finite abelian group is zero if
its kernel contains a principal congruence subgroup and every cusp stabilizer. The same criterion will identify the congruence
closure of the cover used in the main proof.

\begin{lem}\label{lem:no-congruence-character}
For every integer $m\ge1$, every homomorphism from $\Gamma_1(m)$ to a finite abelian group is zero if its kernel contains $\Gamma(D)$ for some positive multiple $D$ of $m$
and it vanishes on $\operatorname{Stab}_{\Gamma_1(m)}(x)$ for every $x\in\mathbb P^1(\mathbb Q)$.
\end{lem}
\begin{proof}
Let $\phi:\Gamma_1(m)\to B$ be the homomorphism in the statement, with $B$ written additively. Choose $D$ with $m\mid D$ and $\Gamma(D)\subseteq\ker\phi$. We prove $\phi=0$.

We first factor $\phi$ through reduction modulo $D$ and reduce the proof to the prime-power factors.
Put $G_D=\operatorname{im}(\Gamma_1(m)\to\mathrm{SL}_2(\mathbb Z/D\mathbb Z))$. Then
\[
 \phi:\Gamma_1(m)\longrightarrow G_D
 \xrightarrow{\bar\phi}B,
 \qquad G_D=\prod_{q^t\Vert D}G_q,
\]
where, for $s=\operatorname{ord}_q(m)$,
\[
 G_q=\left\{\begin{pmatrix}a&b\\c&d\end{pmatrix}
 \in\mathrm{SL}_2(\mathbb Z/q^t\mathbb Z):
 a\equiv d\equiv1\pmod{q^s},\ c\equiv0\pmod{q^s}\right\}.
\]
These equalities follow from surjectivity of reduction for $\mathrm{SL}_2(\mathbb Z)$ and the Chinese remainder theorem. Let $\phi_q:G_q\to B$ be the restriction of $\bar\phi$ to the $q$-factor. It suffices to prove $\phi_q=0$ for every $q\mid D$.

We show that $\phi_q$ vanishes on the upper and lower unipotents of $G_q$.
Write
\[
 U(x)=\begin{pmatrix}1&x\\0&1\end{pmatrix},\qquad
 V(y)=\begin{pmatrix}1&0\\y&1\end{pmatrix}.
\]
We prove
\[
 \phi_q(U(x))=\phi_q(V(y))=0
 \qquad(x\in\mathbb Z/q^t\mathbb Z,\ y\in q^s(\mathbb Z/q^t\mathbb Z)).
\]
Over $\mathbb Z$, $U(1)$ fixes $\infty$ and $V(m)$ fixes $0$, so the hypothesis gives $\phi(U(1))=\phi(V(m))=0$.
Their powers are $U(k)$ and $V(km)$. By the Chinese remainder theorem, $k$ can be chosen so that these powers reduce to $U(x)$ or $V(y)$ in the $q$-factor and to the identity in every other factor. This proves the claim.

For $q\mid m$, we show that the upper and lower unipotents generate $G_q$, so $\phi_q=0$.
For $\left(\begin{smallmatrix}a&b\\c&d\end{smallmatrix}\right)\in G_q$, we have $a\equiv1\pmod{q^s}$, so $a\in(\mathbb Z/q^t\mathbb Z)^\times$, and
\[
 \begin{pmatrix}a&b\\c&d\end{pmatrix}
 =V(ca^{-1})\operatorname{diag}(a,a^{-1})U(ba^{-1}),
\]
by $ad-bc=1$. The diagonal factor is
\[
 \operatorname{diag}(a,a^{-1})
 =U(1)V(a-1)U(-a^{-1})V(-a(a-1)).
\]
All lower-unipotent parameters lie in $q^s(\mathbb Z/q^t\mathbb Z)$, so every factor has image zero under $\phi_q$.

For $q\nmid m$, we show that the upper and lower unipotents generate $\mathrm{SL}_2(\mathbb Z/q^t\mathbb Z)$, so $\phi_q=0$.
When $s=0$, the preceding decompositions apply after making $a$ a unit,
if necessary, by left multiplication by
\[
 \begin{pmatrix}0&-1\\1&0\end{pmatrix}=U(-1)V(1)U(-1)
\]
Thus $\phi_q=0$ for every $q\mid D$, proving $\phi=0$.
\end{proof}

For $\ell\ne p$, the following lemma shows that $m_\ell(F;p)$, defined in~\eqref{eq:depth-depleted-symbol}, can be computed at level
$Np^2$ by taking the minimum of $\operatorname{ord}_\ell
F^{[p]}[\gamma\infty,\infty]$ over $\gamma\in\Gamma_1(Np^2)$.

\begin{lem}\label{lem:congruence-depth}
Let $p\ne\ell$ be primes, let $A$ be the ring of integers of a finite extension of $\mathbb Q_\ell$ with uniformizer $\varpi$, and let $F$ be an $A$-valued modular symbol on $\Gamma_1(N)$, where $N\ge1$.
For every integer $m\ge1$ such that $F^{[p]}$ is invariant under $\Gamma_1(m)$ and every integer $h\ge0$, the following three conditions are equivalent:
\begin{itemize}\setlength{\itemsep}{\baselineskip}

\item[(i)] There exists a positive multiple $D$ of $m$ for which
\[
 \Gamma(D)\backslash\mathbb P^1(\mathbb Q)\longrightarrow A/\varpi^hA,
 \qquad {}_{{\Gamma(D)}}[x]\longmapsto F^{[p]}[x,\infty]\bmod\varpi^h
\]
is a well-defined map.
\item[(ii)] The assignment
\[
 \Gamma_1(m)\backslash\mathbb P^1(\mathbb Q)\longrightarrow A/\varpi^hA,
 \qquad {}_{{\Gamma_1(m)}}[x]\longmapsto F^{[p]}[x,\infty]\bmod\varpi^h
\]
is a well-defined map.
\item[(iii)] For every $\gamma\in\Gamma_1(m)$,
\[
 F^{[p]}[\gamma\infty,\infty]\equiv0\pmod{\varpi^h}.
\]
\end{itemize}
Consequently
\[
 m_\ell(F;p)=\min_{\gamma\in\Gamma_1(m)}
                 \operatorname{ord}_\ell F^{[p]}[\gamma\infty,\infty]
\]
for every such $m$.
\end{lem}
\begin{proof}
We prove that the three conditions are equivalent and then deduce the formula for the depth.

Additivity and invariance give
\[
 \begin{aligned}
 F^{[p]}[\gamma x,\infty]
 &=F^{[p]}[x,\infty]+F^{[p]}[\gamma\infty,\infty],\\
 F^{[p]}[\gamma\eta\infty,\infty]
 &=F^{[p]}[\gamma\infty,\infty]+F^{[p]}[\eta\infty,\infty].
 \end{aligned}
\]
Thus $\gamma\mapsto F^{[p]}[\gamma\infty,\infty]$ is a homomorphism on $\Gamma_1(m)$.
If $\gamma$ fixes a cusp $x$, the first equality shows that this homomorphism vanishes at $\gamma$.
The same assertions hold after reduction modulo $\varpi^h$.

We show that (iii) implies (ii) and that (ii) implies (i).
Under condition (iii), the first equality shows that equivalent cusps $x$ and $\gamma x$, $\gamma\in\Gamma_1(m)$, have the same reduced value.
This proves that the map in (ii) is well-defined.
Since $\Gamma(m)\subseteq\Gamma_1(m)$, the map in (i) is then well-defined with $D=m$.

We show that (i) implies (iii) by factoring the reduced homomorphism through a congruence quotient.
Choose $D$ as in (i).
For $\gamma\in\Gamma(D)$, invariance of the reduced function gives
\[
 F^{[p]}[\gamma\infty,\infty]
 \equiv F^{[p]}[\infty,\infty]=0\pmod{\varpi^h}.
\]
The reduced homomorphism therefore factors through a finite group
\[
 \Gamma_1(m)\longrightarrow\Gamma(D)\backslash\Gamma_1(m)
       \longrightarrow (A/\varpi^hA,+),
 \qquad \gamma\longmapsto{}_{\Gamma(D)}[\gamma]
       \longmapsto F^{[p]}[\gamma\infty,\infty]\bmod\varpi^h,
\]
and vanishes on every cusp stabilizer by the first step.
Lemma~\ref{lem:no-congruence-character} shows that this homomorphism vanishes on all of $\Gamma_1(m)$, proving (iii).

Lifting the values of the orbit function in (ii) to $A$ gives an integral
boundary symbol congruent to $F^{[p]}$ at the same precision.
Since \(F^\ast\) is either \(F^{[p]}\) or \(pF^{[p]}\), and \(p\in A^\times\), replacing \(F^\ast\) by \(F^{[p]}\) in the definition of \(m_\ell(F;p)\) does not change the supremum.
The equivalence of (i) and (iii) identifies the congruence depth with
the minimum in the statement: the admissible precisions $h/e$ are
the same at every level, since $D$ can always be replaced by a common
multiple.
\end{proof}

\begin{remark}\label{rem:depth-almost-all-primes}
For fixed $f$ and $p$, the depth $m_\ell(F;p)$ vanishes for all but
finitely many primes $\ell$. To see this, choose a plus symbol for $f$
over a number field, integral and locally primitive away from finitely
many primes after scaling. The depleted symbol $F^{[p]}$ is invariant
under $\Gamma_1(Np^2)$, and the homomorphism $\gamma\mapsto F^{[p]}[\gamma\infty,\infty]$ is nonzero in
characteristic zero, since the depleted cusp form has first Fourier
coefficient $1$. For $\ell\ne p$, Lemma~\ref{lem:congruence-depth}
computes the depth from the values of this homomorphism at the fixed
level $\Gamma_1(Np^2)$. A fixed nonzero value is a unit at all but
finitely many primes, which proves the assertion.
\end{remark}

\subsubsection{Proof of Theorem \ref{thm:main-valuation-away-p}}\label{sec:away-p-proof}

\begin{proof}[Proof of Theorem~\ref{thm:main-valuation-away-p}]
By the modular-symbol formula in Section~\ref{sec:cyclotomic-modular-symbols}, the factor $1/2$ is absorbed by taking one representative of each pair $\{a,-a\}$. It suffices to prove that there exists an integer $n_0$ such that, for every $n\ge n_0$ and every character $\chi$ of the cyclotomic $\mathbb Z_p$-extension of $\mathbb Q$ with $\operatorname{cond}(\chi)=p^n$,
\begin{equation}\label{eq:nv-proof-target}
 \operatorname{ord}_\ell\!\left(
 \sum_{a\in(\mathbb Z/p^n\mathbb Z)^\times/\{\pm1\}}
       \chi(a)F[a/p^n,\infty]\right)=m_\ell(F;p).
\end{equation}

The $p$-depletion of $f$ has a nonzero first Fourier coefficient,
so the homomorphism $\gamma\mapsto F^{[p]}[\gamma\infty,\infty]$ on $\Gamma_1(Np^2)$ is nonzero by Eichler--Shimura.
Lemma~\ref{lem:congruence-depth} therefore gives
$m_\ell(F;p)<\infty$ and $e m_\ell(F;p)\in\mathbb Z_{\ge0}$.

It suffices to prove~\eqref{eq:nv-proof-target} with $F$ replaced by its $p$-depletion $F^{[p]}$ in the character sum. To justify the replacement, we first prove that the two character sums agree.
Let $\chi$ have conductor $p^n$, with $n\ge2$ and $n\ge3$ if $p=2$.
We prove
\begin{equation}\label{eq:nv-depletion-period}
 \sum_{a\in(\mathbb Z/p^n\mathbb Z)^\times/\{\pm1\}}\chi(a)F[a/p^n,\infty]
 =\sum_{a\in(\mathbb Z/p^n\mathbb Z)^\times/\{\pm1\}}\chi(a)F^{[p]}[a/p^n,\infty].
\end{equation}

The translation average commutes with the sign involution, so $F^{[p]}$ is even. By the definition of $F^{[p]}$ and the evenness of $\chi$, $F$, and $F^{[p]}$, it suffices to show
\[
 \sum_{a\in(\mathbb Z/p^n\mathbb Z)^\times}\chi(a)
       \sum_{b\bmod p}\left(F\big|\begin{pmatrix}1&b/p\\0&1\end{pmatrix}\right)[a/p^n,\infty]=0.
\]

For each $b$, the substitution $c=a+bp^{n-1}\bmod p^n$ rewrites the double sum as
\[
 \sum_{c\in(\mathbb Z/p^n\mathbb Z)^\times}\chi(c)F[c/p^n,\infty]
       \sum_{b\bmod p}\chi(1-bc^{-1}p^{n-1}).
\]
As $b$ varies, $1-bc^{-1}p^{n-1}$ runs through $(1+p^{n-1}\mathbb Z_p)/(1+p^n\mathbb Z_p)$.
The character $\chi$ is nontrivial on this group because its conductor is $p^n$, so its sum is zero.

We show that the character sum for $F^{[p]}$ has $\ell$-adic valuation at least $m_\ell(F;p)$.
Take $n>\operatorname{ord}_p(Np^2)$.
By~\eqref{eq:nv-depletion-period}, we now work with $F^{[p]}$ and prove
\[             
 \sum_{a\in(\mathbb Z/p^n\mathbb Z)^\times/\{\pm1\}}\chi(a)F^{[p]}[a/p^n,\infty]
 \in\varpi^{e m_\ell(F;p)}A[\operatorname{Im}\chi].
\]
For $m_\ell(F;p)=0$, the assertion follows from integrality. For $m_\ell(F;p)>0$, Lemma~\ref{lem:congruence-depth} shows that $F^{[p]}[\gamma\infty,\infty]\equiv0\pmod{\varpi^{e m_\ell(F;p)}}$ for every $\gamma\in\Gamma_1(Np^2)$, so
\[
 F^{[p]}[\gamma x,\infty]\equiv F^{[p]}[x,\infty]
       \pmod{\varpi^{e m_\ell(F;p)}}\qquad(\gamma\in\Gamma_1(Np^2)).
\]
For $a,a'\in(\mathbb Z/p^n\mathbb Z)^\times$, if
\[
 a\equiv\pm a'\pmod{p^{\operatorname{ord}_p(Np^2)}},
\]
then
\[
 F^{[p]}[a/p^n,\infty]\equiv F^{[p]}[a'/p^n,\infty]
 \pmod{\varpi^{e m_\ell(F;p)}}.
\]
To see this, first suppose that $a\equiv a'\pmod{p^{\operatorname{ord}_p(Np^2)}}$. The two numerators then have lifts congruent modulo $Np^2$, so their cusps are related by an element of $\Gamma(Np^2)$ and their symbol values agree modulo $\varpi^{e m_\ell(F;p)}$. The identity $F^{[p]}[-x,\infty]=F^{[p]}[x,\infty]$ accounts for the two signs.
For each $v$, let $\widetilde v\in\mathbb Z$ be any lift of $v\in(\mathbb Z/p^{\operatorname{ord}_p(Np^2)}\mathbb Z)^\times/\{\pm1\}$. Grouping the half-sum gives
\[
\begin{aligned}
 &\sum_{a\in(\mathbb Z/p^n\mathbb Z)^\times/\{\pm1\}}\chi(a)F^{[p]}[a/p^n,\infty]\\
 &\quad\equiv
 \sum_{v\in(\mathbb Z/p^{\operatorname{ord}_p(Np^2)}\mathbb Z)^\times/\{\pm1\}}
 F^{[p]}[\widetilde v/p^n,\infty]
 \sum_{\substack{a\in(\mathbb Z/p^n\mathbb Z)^\times/\{\pm1\}\\
                  a\equiv\pm v\ (\bmod p^{\operatorname{ord}_p(Np^2)})}}
                  \chi(a)=0\pmod{\varpi^{e m_\ell(F;p)}}.
\end{aligned}
\]
Indeed, each inner sum is over a coset of the kernel of reduction of sign pairs from level $p^n$ to level $p^{\operatorname{ord}_p(Np^2)}$.
Since $\operatorname{cond}(\chi)=p^n$ and $n>\operatorname{ord}_p(Np^2)$, $\chi$ is nontrivial on this kernel, so each inner sum vanishes.
This proves
\begin{equation}\label{eq:nv-lower-bound}
 \sum_{a\in(\mathbb Z/p^n\mathbb Z)^\times/\{\pm1\}}\chi(a)F^{[p]}[a/p^n,\infty]
       \in\varpi^{e m_\ell(F;p)} A[\operatorname{Im}\chi].
\end{equation}

We compute the normalized trace of the twisted character sum, including the weights on the translated symbols.
Since $\chi$ has $p$-power order and $p\ne\ell$,
$A[\operatorname{Im}\chi]/A$ is unramified.
Let $\mu_{p^\infty}(K)$ denote the group of roots of unity of
$p$-power order in $K=\operatorname{Frac}(A)$. After a finite
unramified extension, we may assume $\mu_p\subset K$ (and $\mu_4\subset K$ if $p=2$). Write $\mu_{p^\infty}(K)=\mu_{p^k}$ and $d=[K(\chi):K]$, where $K(\chi)$ is obtained by adjoining the
values of $\chi$ to $K$. The unramified extension does not change $e$
or the valuations of $F^{[p]}[\gamma\infty,\infty]$ for $\gamma\in\Gamma_1(Np^2)$, so the depth is unchanged.
Take $n\ge2k$.
For every $p$-power root of unity $\eta\in K(\chi)$,
\begin{equation}\label{eq:nv-root-trace}
 d^{-1}\operatorname{Tr}_{K(\chi)/K}(\eta)
 =\begin{cases}\eta,&\eta\in K,\\0,&\eta\notin K.\end{cases}
\end{equation}
To prove~\eqref{eq:nv-root-trace}, let $q$ be the cardinality of the residue
field of $K$. Then $k=\operatorname{ord}_p(q-1)$, with $k\ge2$ if $p=2$.
For $t>k$, Frobenius acts on $\mu_{p^t}$ by $\eta\mapsto\eta^q$, and
$\operatorname{ord}_p(q^{p^j}-1)=k+j$ gives
\[
 \operatorname{Gal}(K(\mu_{p^t})/K)
 =\{a\in(\mathbb Z/p^t\mathbb Z)^\times:a\equiv1\pmod{p^k}\}.
\]
For a primitive $p^t$-th root $\eta$, it follows that
\[
 \operatorname{Tr}_{K(\eta)/K}(\eta)
 =\eta\sum_{j=0}^{p^{t-k}-1}(\eta^{p^k})^j=0.
\]
By transitivity, the trace from $K(\chi)$ to $K$ is also zero, whereas a root in $K$
has trace $d\eta$. The same Galois-group calculation shows that $d$ is
a power of $p$, hence a unit in $A$.

Let $\alpha_1,\ldots,\alpha_r\in(\mathbb Z_p^\times)_{\mathrm{tors}}$ be a complete set of representatives of $(\mathbb Z_p^\times)_{\mathrm{tors}}/\{\pm1\}$, with $\alpha_1=1$.
Write $\mu_{p^k}^{\circ}$ for the set of primitive $p^k$-th roots of unity. For $u\in\mathbb Z_p^\times$, put $\zeta=\chi(1+p^{n-k})\in\mu_{p^k}^{\circ}$. Then
\begin{equation}\label{eq:nv-twisted-trace}
\begin{aligned}
 &d^{-1}\operatorname{Tr}_{K(\chi)/K}\!\left(
 \chi(u)^{-1}\sum_{a\in(\mathbb Z/p^n\mathbb Z)^\times/\{\pm1\}}
 \chi(a)F^{[p]}[a/p^n,\infty]\right)\\
 &=d^{-1}\sum_{a\in(\mathbb Z/p^n\mathbb Z)^\times/\{\pm1\}}
 \operatorname{Tr}_{K(\chi)/K}(\chi(a))F^{[p]}[au/p^n,\infty]\\
 &=\sum_{\delta\in{\{\alpha_1,\ldots,\alpha_r\}}}
 \sum_{b\bmod p^k}\zeta^{b(\delta u)^{-1}}
 \left(F^{[p]}\big|\begin{pmatrix}1&b/p^k\\0&1\end{pmatrix}\right)[\delta u/p^n,\infty].
\end{aligned}
\end{equation}
To see this, note that~\eqref{eq:nv-root-trace} retains exactly the terms indexed by $a=\delta(1+tp^{n-k})$ with $t\in\mathbb Z/p^k\mathbb Z$, and the substitution $b=\delta ut\bmod p^k$ gives the last equality.

Put $M=Np^{2k+2}$ and $\Gamma=\Gamma_1(M)$ so that all translated symbols have the same level:
\[
 \left(F^{[p]}\big|\begin{pmatrix}1&b/p^k\\0&1\end{pmatrix}\right)
 \in\Hom_\Gamma\bigl(A[\mathbb P^1(\mathbb Q)]^0,A\bigr)
 \qquad(b\in\mathbb Z/p^k\mathbb Z).
\]
We now show that
\[
 \exists\,\gamma_0\in\Gamma,\quad
 \exists\,\xi\in\mu_{p^k}^{\circ},
 \qquad
 \sum_{b\bmod p^k}\xi^b \left(F^{[p]}\big|\begin{pmatrix}1&b/p^k\\0&1\end{pmatrix}\right)[\gamma_0\infty,\infty]
 \not\equiv0\pmod{\varpi^{e m_\ell(F;p)+1}A}.
\]

Conjugation by $\begin{psmallmatrix}1&b/p^k\\0&1\end{psmallmatrix}$ sends $\Gamma$ into $\Gamma_1(Np^2)$,
since the diagonal corrections and upper-right correction have denominators dividing $p^{2k}$.
The translation fixes $\infty$, so Lemma~\ref{lem:congruence-depth} gives
\begin{equation}\label{eq:nv-translated-lower}
 \left(F^{[p]}\big|\begin{pmatrix}1&b/p^k\\0&1\end{pmatrix}\right)
 [\gamma\infty,\infty]\equiv0\pmod{\varpi^{e m_\ell(F;p)}}
 \quad(\gamma\in\Gamma,\ b\in\mathbb Z/p^k\mathbb Z).
\end{equation}
To choose $\gamma_0$ in $\Gamma$, we use the depth formula of Lemma~\ref{lem:congruence-depth}: for every $\Gamma_1(m)$ under which $F^{[p]}$ is invariant,
\begin{equation}\label{eq:nv-depth-any-level}
 m_\ell(F;p)=\min_{\gamma\in\Gamma_1(m)}
       \operatorname{ord}_\ell F^{[p]}[\gamma\infty,\infty].
\end{equation}

By~\eqref{eq:nv-depth-any-level}, choose $\gamma_0\in\Gamma$ with
\[
 F^{[p]}[\gamma_0\infty,\infty]\not\equiv0\pmod{\varpi^{e m_\ell(F;p)+1}}.
\]
Note that $U_pF^{[p]}=0$ by $p$-depletion, so
\begin{equation}\label{eq:nv-depletion-zero}
\begin{aligned}
 &\frac1p\sum_{b\bmod p}\left(F^{[p]}\big|\begin{pmatrix}1&b/p\\0&1\end{pmatrix}\right)[x,y]\\
 &{=\frac1p(U_pF^{[p]})[px,py]}=0
 \qquad(x,y\in\mathbb P^1(\mathbb Q)).
\end{aligned}
\end{equation}

To show that at least one weighted sum is nonzero modulo $\varpi^{e m_\ell(F;p)+1}$, we use the following identity:
\[
\begin{aligned}
 &\frac1{p^k}\sum_{\xi\in\mu_{p^k}^{\circ}}
 \sum_{b\bmod p^k}\xi^b
 \left(F^{[p]}\big|\begin{pmatrix}1&b/p^k\\0&1\end{pmatrix}\right)
 [\gamma_0\infty,\infty]\\
 &=\sum_{b\bmod p^k}
 \left(1_{p^k\mathbb Z}(b)-\frac1p1_{p^{k-1}\mathbb Z}(b)\right)
 \left(F^{[p]}\big|\begin{pmatrix}1&b/p^k\\0&1\end{pmatrix}\right)
 [\gamma_0\infty,\infty]\\
 &=F^{[p]}[\gamma_0\infty,\infty]
 -\frac1p\sum_{c\bmod p}
 \left(F^{[p]}\big|\begin{pmatrix}1&c/p\\0&1\end{pmatrix}\right)
 [\gamma_0\infty,\infty]\\
 &=F^{[p]}[\gamma_0\infty,\infty]
 \not\equiv0\pmod{\varpi^{e m_\ell(F;p)+1}}.
\end{aligned}
\]
The first equality uses $\sum_{\xi\in\mu_{p^k}^{\circ}}\xi^b=p^k1_{p^k\mathbb Z}(b)-p^{k-1}1_{p^{k-1}\mathbb Z}(b)$, and the last uses~\eqref{eq:nv-depletion-zero}.
Since $p\in A^\times$, some $\xi\in\mu_{p^k}^{\circ}$ satisfies
\begin{equation}\label{eq:nv-fourier-witness}
 \sum_{b\bmod p^k}\xi^b
       \left(F^{[p]}\big|\begin{pmatrix}1&b/p^k\\0&1\end{pmatrix}\right)[\gamma_0\infty,\infty]
       \not\equiv0\pmod{\varpi^{e m_\ell(F;p)+1}}.
\end{equation}
This is the nonzero quantity that will appear on the right side of the twisted-trace difference~\eqref{eq:nv-trace-difference}.

We construct the cusp cover for the surjectivity conjecture and verify that the torsion directions satisfy its hypotheses.
For $b\in\mathbb Z/p^k\mathbb Z$, write
\[
 H_b=F^{[p]}\big|\begin{pmatrix}1&b/p^k\\0&1\end{pmatrix},
 \qquad
 \Gamma'=\bigcap_{b\in\mathbb Z/p^k\mathbb Z}
 \ker\left(\Gamma\longrightarrow A/\varpi^{e m_\ell(F;p)+1}A,
 \ \gamma\longmapsto H_b[\gamma\infty,\infty]\right).
\]
We verify that $\Gamma'\triangleleft\Gamma$, that $\Gamma'\backslash\Gamma$ is finite abelian, that every cusp stabilizer is contained in $\Gamma'$, and that $\Gamma$ is the congruence closure of $\Gamma'$.
For $\gamma_1,\gamma_2\in\Gamma$, additivity and $\Gamma$-invariance give
\[
 H_b[\gamma_1\gamma_2\infty,\infty]
 =H_b[\gamma_1\gamma_2\infty,\gamma_1\infty]+H_b[\gamma_1\infty,\infty]
 =H_b[\gamma_2\infty,\infty]+H_b[\gamma_1\infty,\infty].
\]
Thus the maps defining $\Gamma'$ are homomorphisms, and
\[
 \Gamma'\triangleleft\Gamma,\qquad
 \Gamma'\backslash\Gamma\hookrightarrow
 \prod_{b\in\mathbb Z/p^k\mathbb Z}A/\varpi^{e m_\ell(F;p)+1}A.
\]

For $x\in\mathbb P^1(\mathbb Q)$ and $\gamma\in\Gamma$ with $\gamma x=x$,
\[
 H_b[\gamma\infty,\infty]
 =H_b[\gamma\infty,\gamma x]+H_b[x,\infty]
 =H_b[\infty,x]+H_b[x,\infty]=0.
\]
Hence ${\operatorname{Stab}_{\Gamma}(x)}\subseteq\Gamma'$ for every $x$. In particular, $\left(\begin{smallmatrix}1&1\\0&1\end{smallmatrix}\right)\in{\operatorname{Stab}_{\Gamma}(\infty)}\subseteq\Gamma'$.

The congruence closure of $\Gamma'$ is normal in $\Gamma$ because
$\Gamma'$ is normal in $\Gamma$ and conjugation by $\Gamma$ preserves
congruence subgroups. The quotient of $\Gamma$ by the congruence
closure of $\Gamma'$ is abelian. The quotient map kills a principal
congruence subgroup and every cusp stabilizer. By
Lemma~\ref{lem:no-congruence-character}, the congruence closure of
$\Gamma'$ is $\Gamma$.
Moreover, $\Gamma'$ is a proper non-congruence subgroup of $\Gamma$:
\eqref{eq:nv-fourier-witness} gives $\gamma_0\notin\Gamma'$, whereas the
congruence closure of $\Gamma'$ is $\Gamma$.

Note that $\alpha_i/\alpha_j\notin\mathbb Q$ for $i\ne j$, since the only rational roots of unity are $\pm1$. Hence $\alpha_1,\ldots,\alpha_r$ satisfy the irrationality hypothesis of Conjecture~\ref{conj:cusp-surjectivity-restated}.
For $p=2,3$, there is only one direction, and Theorem~\ref{thm:cusp-single-restated} supplies
the required surjectivity without a conjectural hypothesis.
Finally, choose $s\ge\max\{k,\operatorname{ord}_p(M)\}$. The level condition in Conjecture~\ref{conj:cusp-surjectivity-restated} holds because the congruence closure of $\Gamma'$ is $\Gamma_1(M)$ and contains $\Gamma(M)$.

Fix a cyclotomic character $\chi$ of conductor $p^n$, where $n\ge\max\{2k,s+1\}$ is sufficiently large.
To prove the valuation equality~\eqref{eq:nv-proof-target}, it suffices, by~\eqref{eq:nv-lower-bound} and~\eqref{eq:nv-depletion-period}, to find integers $v,u_1$ prime to $p$, with $u_1\equiv v\pmod{p^s}$, such that
\[
\begin{split}
 &d^{-1}\operatorname{Tr}_{K(\chi)/K}\!\left(
 (\chi(u_1)^{-1}-\chi(v)^{-1})
 \sum_{a\in(\mathbb Z/p^n\mathbb Z)^\times/\{\pm1\}}
 \chi(a)F^{[p]}[a/p^n,\infty]\right)\\
 &\quad\not\equiv0\pmod{\varpi^{e m_\ell(F;p)+1}A}.
\end{split}
\]
We apply Conjecture~\ref{conj:cusp-surjectivity-restated} to change only the $\delta=1$ contribution in~\eqref{eq:nv-twisted-trace}, so that subtracting the two traces isolates the nonzero sum in~\eqref{eq:nv-fourier-witness}.
To match the weights $\xi^b$, choose an integer $v$ prime to $p$ such that $\zeta^{v^{-1}}=\xi$, where $\zeta=\chi(1+p^{n-k})$.

Consider the cusp projection
\[
 c:\Gamma'\backslash\mathbb P^1(\mathbb Q)
 \longrightarrow\Gamma\backslash\mathbb P^1(\mathbb Q),
 \qquad {}_{{\Gamma'}}[x]\longmapsto{}_{{\Gamma}}[x].
\]
Since $\gamma_0\in\Gamma$, the class ${}_{{\Gamma'}}[\gamma_0(v/p^n)]$ lies in $c^{-1}({}_{{\Gamma}}[v/p^n])$. Applying Conjecture~\ref{conj:cusp-surjectivity-restated} with $u_0=v$, we can therefore choose an integer $u_1\equiv v\pmod{p^s}$ such that
\[
 {}_{{\Gamma'}}[\frac{\delta u_1}{p^n}]
 =\begin{cases}
 {}_{{\Gamma'}}[\gamma_0(v/p^n)],&\delta=1,\\
 {}_{{\Gamma'}}[\delta v/p^n],&\delta\ne1,
 \end{cases}
 \qquad
 \delta\in{\{\alpha_1,\ldots,\alpha_r\}}.
\]
Since $u_1\equiv v\pmod{p^s}$ and $s\ge k$, the weights $\zeta^{b(\delta u_1)^{-1}}$ and $\zeta^{b(\delta v)^{-1}}$ agree.
For each $\delta\in\{\alpha_1,\ldots,\alpha_r\}$ with $\delta\ne1$, the cusps $\delta u_1/p^n$ and $\delta v/p^n$ lie in the same $\Gamma'$-orbit.
The definition of $\Gamma'$ therefore gives, for every $b\in\mathbb Z/p^k\mathbb Z$,
\[
\begin{aligned}
 &\left(F^{[p]}\big|\begin{pmatrix}1&b/p^k\\0&1\end{pmatrix}\right)[\delta u_1/p^n,\infty]\\
 &\quad-\left(F^{[p]}\big|\begin{pmatrix}1&b/p^k\\0&1\end{pmatrix}\right)[\delta v/p^n,\infty]
 \equiv0\pmod{\varpi^{e m_\ell(F;p)+1}}.
\end{aligned}
\]
For $\delta=1$, the difference is
\[
\begin{aligned}
 &\left(F^{[p]}\big|\begin{pmatrix}1&b/p^k\\0&1\end{pmatrix}\right)[u_1/p^n,\infty]
       -\left(F^{[p]}\big|\begin{pmatrix}1&b/p^k\\0&1\end{pmatrix}\right)[v/p^n,\infty]\\
 &\quad\equiv
 \left(F^{[p]}\big|\begin{pmatrix}1&b/p^k\\0&1\end{pmatrix}\right)[\gamma_0(v/p^n),\infty]
       -\left(F^{[p]}\big|\begin{pmatrix}1&b/p^k\\0&1\end{pmatrix}\right)[v/p^n,\infty]\\
 &\quad=\left(F^{[p]}\big|\begin{pmatrix}1&b/p^k\\0&1\end{pmatrix}\right)[\gamma_0\infty,\infty]
                    \pmod{\varpi^{e m_\ell(F;p)+1}},
\end{aligned}
\]
where the last equality follows from additivity and $\Gamma$-invariance of the translated symbol.
Subtracting~\eqref{eq:nv-twisted-trace} at $u=v$ from the same identity at $u=u_1$ now gives
\begin{equation}\label{eq:nv-trace-difference}
\begin{aligned}
 &d^{-1}\operatorname{Tr}_{K(\chi)/K}\!\left(
 (\chi(u_1)^{-1}-\chi(v)^{-1})
 \sum_{a\in(\mathbb Z/p^n\mathbb Z)^\times/\{\pm1\}}
 \chi(a)F^{[p]}[a/p^n,\infty]\right)\\
 &=d^{-1}\sum_{a\in(\mathbb Z/p^n\mathbb Z)^\times/\{\pm1\}}
 \operatorname{Tr}_{K(\chi)/K}(\chi(a))
 \left(F^{[p]}[au_1/p^n,\infty]-F^{[p]}[av/p^n,\infty]\right)\\
 &=\sum_{\delta\in{\{\alpha_1,\ldots,\alpha_r\}}}
 \sum_{b\bmod p^k}\zeta^{b(\delta v)^{-1}}
 \left(F^{[p]}\big|\begin{pmatrix}1&b/p^k\\0&1\end{pmatrix}\right)
 [\delta u_1/p^n,\delta v/p^n]\\
 &\equiv\sum_{b\bmod p^k}\zeta^{bv^{-1}}
 \left(F^{[p]}\big|\begin{pmatrix}1&b/p^k\\0&1\end{pmatrix}\right)
 [\gamma_0\infty,\infty]\\
 &=\sum_{b\bmod p^k}\xi^b
 \left(F^{[p]}\big|\begin{pmatrix}1&b/p^k\\0&1\end{pmatrix}\right)
 [\gamma_0\infty,\infty]
 \not\equiv0\pmod{\varpi^{e m_\ell(F;p)+1}}.
\end{aligned}
\end{equation}
The first equality uses the substitutions $a\mapsto au_1$ and $a\mapsto av$, and the final nonvanishing assertion follows from~\eqref{eq:nv-fourier-witness}.
If the character sum for $F^{[p]}$ belonged to $\varpi^{e m_\ell(F;p)+1}A[\operatorname{Im}\chi]$, the left-hand side of~\eqref{eq:nv-trace-difference} would vanish modulo $\varpi^{e m_\ell(F;p)+1}$, since $d$ is a power of $p\ne\ell$ and hence a unit in $A$.
Thus~\eqref{eq:nv-trace-difference} proves that the character sum for $F^{[p]}$ is not divisible by $\varpi^{e m_\ell(F;p)+1}$.
The cover $\Gamma'\subset\Gamma$ and the directions $\alpha_1,\ldots,\alpha_r$ are fixed, while $v\bmod p^s$ ranges over a finite set. Hence the choice of $u_1$ is possible for every cyclotomic $\chi$ once $n$ is sufficiently large.
Combining the nondivisibility of the character sum for $F^{[p]}$ with~\eqref{eq:nv-lower-bound} and~\eqref{eq:nv-depletion-period}, we obtain
\[
 \sum_{a\in(\mathbb Z/p^n\mathbb Z)^\times/\{\pm1\}}\chi(a)F[a/p^n,\infty]
 \in\varpi^{e m_\ell(F;p)} A[\operatorname{Im}\chi]\setminus\varpi^{e m_\ell(F;p)+1}A[\operatorname{Im}\chi].
\]
The unramified coefficient extensions preserve the valuation, so
\eqref{eq:nv-proof-target} follows, proving Theorem~\ref{thm:main-valuation-away-p}.
\end{proof}

\begin{awayremark}[Cusp labels and homology]
For the compactifications $X_{\Gamma'}$ and $X_\Gamma$ of $\Gamma'\backslash\mathfrak H$ and $\Gamma\backslash\mathfrak H$, the map $X_{\Gamma'}\to X_\Gamma$ is an unramified abelian cover with deck group $D=\Gamma'\backslash\Gamma$.
For $x\in\mathbb P^1(\mathbb Q)$ and $\gamma\in\Gamma$, the monodromy map $H_1(X_\Gamma,\mathbb Z)\twoheadrightarrow D$ sends the class of the loop obtained by projecting a path from $x$ to $\gamma x$ to the cusp label ${}_{{\Gamma'}}[\gamma]\in D$.
\end{awayremark}

\subsection{The case \texorpdfstring{$\ell=p$}{ell = p}}\label{sec:at-p}
We now turn to the $p$-adic valuations of cyclotomic $L$-values and the
associated $\mu$-invariants, using Mazur--Tate polynomials.
Under the respective hypotheses, we obtain a uniform bound for
the difference between the minimum valuation in each sufficiently
large layer and $m_p(F;p)$
(Theorem~\ref{thm:main-cyclotomic-p}), pointwise valuation formulas
in the ordinary and good supersingular cases
(Theorem~\ref{thm:main-valuation-pointwise}), and identities relating
the ordinary and signed $\mu$-invariants to $m_p(F;p)$
(Theorem~\ref{thm:cyclotomic-mu-depth}).

\subsubsection{Main results}\label{sec:at-p-main}
We now take $\ell=p$ in the notation of Section~\ref{sec:cyclotomic-modular-symbols}.
In particular, $F=F^+$ is the $p$-primitive integral plus modular symbol
attached to $f$, with coefficients in $A$, and $\operatorname{ord}_p(p)=1$.
Recall that $m_p(F;p)$ is the boundary congruence depth
in~\eqref{eq:depth-depleted-symbol}, and that
$L^{\mathrm{alg}}(1,f\otimes\chi^{-1})$ is normalized
by~\eqref{eq:algebraic-central-value}.

\begin{thm}\label{thm:main-cyclotomic-p}
Suppose either that $p\in \{2,3\}$ or that Conjecture~\ref{conj:joint-cusp-coverage} holds for a complete set of representatives
$\alpha_1=1,\ldots,\alpha_r$ of $(\mathbb Z_p^\times)_{\mathrm{tors}}/\{\pm1\}$. Then there exists a nonnegative constant $C_{F,p}$ such that, for all sufficiently
large $m$,
\begin{equation}\label{eq:main-valuation-at-p}
m_p(F;p)\leq \min_{\operatorname{ord}(\chi)=p^m}
\operatorname{ord}_p\!\left(L^{\mathrm{alg}}(1,f\otimes\chi^{-1})\right)
\leq m_p(F;p)+C_{F,p},
\end{equation}
where $\chi$ runs over cyclotomic characters of order $p^m$.
\end{thm}

 When $p^2\nmid N$,
the Iwasawa-theoretic structure of the Mazur--Tate polynomials
defined below  gives a finer, pointwise result.

Fix a complete set $\alpha_1=1,\ldots,\alpha_r$ of representatives of
$(\mathbb Z_p^\times)_{\mathrm{tors}}/\{\pm1\}$.
For an integral plus symbol $H$ invariant under $\Gamma_1(N_H)$, put
\[
 S_{H,n}(u)=\sum_{i=1}^r H[\alpha_i u/p^n,\infty]
 \qquad\bigl(u\in(\mathbb Z/p^n\mathbb Z)^\times\bigr).
\]
For $m\ge1$, put
\[
 n_m=\begin{cases}
 m+1,&p\text{ odd},\\
 m+2,&p=2.
 \end{cases}
\]
Then a cyclotomic character of order $p^m$ has conductor $p^{n_m}$. Let $G_m$ be the quotient of $(\BZ/p^{n_m}\BZ)^\times$ by the image of
$(\BZ_p^\times)_{\mathrm{tors}}$ under the natural projection.
Then $|G_m|=p^m$.
Choose $g\in1+p\BZ_p$ for odd $p$, or $g\in1+4\mathbb Z_2$ for $p=2$,
whose image topologically generates $\mathbb Z_p^\times/(\mathbb Z_p^\times)_{\mathrm{tors}}$.
Let $g_m\in G_m$ be the image of $g$, and choose an integer
$u_{m,j}\equiv g^j\pmod{p^{n_m}}$ for $0\le j<p^m$.
The generators $g_m$ are compatible with the natural maps $G_m\to G_{m-1}$ for $m\ge2$.
Define
\begin{equation}\label{eq:mazur-tate-polynomial}
 \Theta_{H,m}(X)=\sum_{j=0}^{p^m-1}S_{H,n_m}(u_{m,j})X^j,
\end{equation}
which is independent of
the choice of $u_{m,j}$.
Then for any cyclotomic character $\chi$ of order $p^m$, we have
\begin{equation}\label{eq:p-polynomial-interpolation}
 \Theta_{F,m}(\chi(g_m))
 =\sum_{a\in(\mathbb Z/p^{n_m}\mathbb Z)^\times/\{\pm1\}}
       \chi(a)F[a/p^{n_m},\infty]
 =L^{\mathrm{alg}}(1,f\otimes\chi^{-1}).
\end{equation}

Let $T=X-1$. Write
$$\Theta_{H,m}(1+T)=\sum_{j=0}^{p^m-1}c_{m,j}T^j,$$
and put
\[\lambda_{H,m}=\min\left\{0\le j<p^m\;\middle|\;
\operatorname{ord}_p(c_{m,j})
=\min_{0\le i<p^m}\operatorname{ord}_p(c_{m,i})\right\}.\]
 We use the convention $\operatorname{ord}_p(0)=+\infty$.

Put
\[
 (VH)[x,y]=H[px,py]\qquad(x,y\in\mathbb P^1(\mathbb Q)).
\]
 When $f$ is ordinary at $p$, let
\[
 F_{\mathrm{ord}}=
 \begin{cases}
 F,&p\mid N,\\
 F-\beta^{-1}VF,&p\nmid N,
 \end{cases}
 \qquad
 N_{\mathrm{ord}}=
 \begin{cases}
 N,&p\mid N,\\
 Np,&p\nmid N,
 \end{cases}
\]
where $\beta=a_p(f)$ if $p\mid N$, and $\beta\in A^\times$ is the unit root of
$X^2-a_p(f)X+p$ if $p\nmid N$. The symbol $F_{\mathrm{ord}}$ is invariant under
$\Gamma_1(N_{\mathrm{ord}})$.

Let
$\beta_p=\operatorname{ord}_p(a_p(f))$, and put $\epsilon_m=+$ when $n_m$ is even and $\epsilon_m=-$ when $n_m$
is odd. Set
\[
q_k=\sum_{\substack{1\le i<k\\i\not\equiv k\;(\mathrm{mod}\,2)}}\varphi(p^i),
\]
 where $\varphi$ is Euler's totient function. For brevity, we sometimes write $\Theta_m=\Theta_{F_{\mathrm{ord}},m}, \lambda_{m}=\lambda_{F_{\mathrm{ord}},m}$ in the ordinary case, and $ \Theta_m=\Theta_{F,m},\lambda_{m}=\lambda_{F,{m}}$
 in the nonordinary case.

\begin{thm}\label{thm:main-valuation-pointwise}
Suppose either that $p\in \{2,3\}$ or that Conjecture~\ref{conj:joint-cusp-coverage} holds for a complete set of representatives
$\alpha_1=1,\ldots,\alpha_r$ of $(\mathbb Z_p^\times)_{\mathrm{tors}}/\{\pm1\}$.
\begin{enumerate}
\item If $f$ is ordinary at $p$ (including $p\parallel N$), then for all sufficiently large $m$ and every cyclotomic character
$\chi$ of order $p^m$, $\lambda_m=\lambda<\infty$ for some nonnegative integer $\lambda$, and
\begin{equation}\label{eq:p-pointwise-ordinary}
\begin{aligned}
\operatorname{ord}_p\!\left(L^{\mathrm{alg}}(1,f\otimes\chi^{-1})\right)
=m_p(F;p)+\frac{\lambda}{\varphi(p^m)}.
\end{aligned}
\end{equation}
\item If $f$ is nonordinary at $p$ and $p\nmid N$, then for all sufficiently large $m$ and every cyclotomic character
$\chi$ of order $p^m$, $\lambda_m=q_m+\lambda^{\epsilon_m}<\infty$ for some integers $\lambda^\pm$, and
\begin{equation}\label{eq:p-pointwise-nonordinary}
\begin{aligned}
&\operatorname{ord}_p\!\left(L^{\mathrm{alg}}(1,f\otimes\chi^{-1})\right)\\
&\quad=m_p(F;p)+\min_{0\le j<m}
\left\{j\beta_p+\frac{q_{m-j}+\lambda^{\epsilon_{m-j}}}{\varphi(p^m)}\right\}.
\end{aligned}
\end{equation}
If $\beta_p=+\infty$, the minimum is taken only at $j=0$,
with the convention $j\beta_p=0$.
\end{enumerate}
\end{thm}

Now we describe the consequences for the
$\mu$-invariants of $p$-adic $L$-functions.

Suppose that $p^2\nmid N$, and put $K=\operatorname{Frac}(A)$.
Fix a topological generator $\gamma$ of $\Gal(\BQ_\infty/\BQ)$,
compatible with the generator used for the Mazur--Tate polynomials.
 If $p\nmid N$, choose a root $\beta$ of
$X^2-a_p(f)X+p$ with $h=\operatorname{ord}_p(\beta)<1$;
if $p\parallel N$, put $\beta=a_p(f)$ and $h=0$.
We may assume that $K$ contains $\beta$.
The construction of Amice--V\'elu \cite{AmiceVelu1975} and Vi\v{s}ik \cite{Vishik1975} gives a
$p$-adic $L$-function $L_p(f,\beta,T)\in K[[T]]$, normalized
using $\Omega_f^+$, which converges for $|T|_p<1$ and has
growth of order at most $h$,
 such that for any non-trivial cyclotomic character $\chi$ of  conductor $p^n$,
 \begin{equation}\label{eq:main-av-interpolation}
 L_p(f,\beta,\chi(\gamma)-1)
 =
 \beta^{-n}\frac{p^n}{\tau(\chi^{-1})}
 \frac{L(1,f\otimes\chi^{-1})}{\Omega_f^+}.
\end{equation}

If $f$ is ordinary at $p$, equivalently
$\operatorname{ord}_p(a_p(f))=0$, then $\beta$ is the unit root, and
\[
 \mathcal L_{\mathrm{ord}}(T):=\tfrac12 L_p(f,\beta,T)
\]
is a bounded  power
series.

If $p\nmid N$ and $a_p(f)=0$, put
\[
 \mathcal L_\rho(T)=\tfrac12 L_p(f,\rho,T)
 \qquad(\rho=\pm\beta).
\]

As in \cite[Theorems~5.1 and~5.6]{Pollack2003},
we define the bounded signed power
series $\mathcal L^\pm(T)$ by
\begin{equation}\label{eq:main-signed-decomposition}
 \mathcal L_\rho(T)=
 \begin{cases}
  \mathcal L^+(T)\log_p^+(T)
   +\rho\mathcal L^-(T)\log_p^-(T),&p\text{ odd},\\[3pt]
  \mathcal L^+(T)\log_2^-(T)
   +\dfrac{\rho}{2}\mathcal L^-(T)\log_2^+(T),&p=2
 \end{cases}
\end{equation}
for $\rho=\pm \beta$,
where
\[
 \log_p^+(T)=\frac1p\prod_{j\ge1}
                  \frac{\Phi_{p^{2j}}(1+T)}p,
 \qquad
 \log_p^-(T)=\frac1p\prod_{j\ge1}
                  \frac{\Phi_{p^{2j-1}}(1+T)}p.
\]
$\log_p^\pm(T)\in \BQ_p[[T]]$ are the  half-logarithms defined in \cite[Section 4]{Pollack2003}.

For a nonzero bounded power series $G(T)=\sum_{j\ge0}b_jT^j$, put
\[
 \mu(G)=\min_j\operatorname{ord}_p(b_j),
\]
and set $\mu(0)=+\infty$. Write
\[
 \mu_{\mathrm{ord}}=\mu(\mathcal L_{\mathrm{ord}}),\qquad
 \mu^\pm=\mu(\mathcal L^\pm).\]

\begin{thm}\label{thm:cyclotomic-mu-depth}
Suppose either that $p\in \{2,3\}$ or that
Conjecture~\ref{conj:joint-cusp-coverage} holds for a complete set of representatives $\alpha_1=1,\ldots,\alpha_r$ of $(\mathbb Z_p^\times)_{\mathrm{tors}}/\{\pm1\}$.
If $f$ is ordinary at $p$, then
\[
 \mu_{\mathrm{ord}}=m_p(F;p).
\]
If $p\nmid N$ and $a_p(f)=0$, then
\[
 \mu^+=\mu^-=m_p(F;p).
\]
\end{thm}
\begin{prop}\label{prop:irreducible-boundary-depth-zero}
Let $F$ be a primitive integral modular symbol attached
to $f$, with coefficients in $A$. Let $\varpi$ be a uniformizer
of $A$, and put $\kappa=A/\varpi A$.
If the residual Galois representation
\[
 \bar\rho_f:G_{\mathbb Q}\longrightarrow
 \mathrm{GL}_2(\kappa)
\]
is absolutely irreducible, then
\[
 m_p(F;p)=0.
\]
\end{prop}

\begin{proof}
By Lemma~\ref{lem:congruence-depth-at-p}, we have
$m_p(F;p)=d_p(F)$. Suppose, for a contradiction, that
$d_p(F)>0$. The fixed-level criterion gives
\[
 F[\gamma\infty,\infty]\equiv0\pmod{\varpi}
 \qquad(\gamma\in\Gamma_1(N)).
\]
Put $\overline F=F\bmod\varpi$.
Since $F$ is primitive, $\overline F\ne0$.
By additivity and $\Gamma_1(N)$-invariance, we have
\[
 \overline F[\gamma x,x]
 =\overline F[\gamma\infty,\infty]=0
 \qquad(\gamma\in\Gamma_1(N)).
\]
Thus $\overline F[x,y]$ depends only on the
$\Gamma_1(N)$-cusp classes of $x$ and $y$.

We compute the action of $T_q$ on $\overline F$
for a prime $q\equiv1\pmod N$ with $q\nmid Np$.
The standard representatives for $T_q$ are
\[
 \begin{pmatrix}q&0\\0&1\end{pmatrix},
 \qquad
 \begin{pmatrix}1&j\\0&q\end{pmatrix}
 \quad(0\le j<q).
\]
By \cite[Lemma~3.2]{Cremona1992}, each standard representative
of $T_q$ preserves every $\Gamma_1(N)$-cusp class when
$q\equiv1\pmod N$. It follows that
\[
 T_q\overline F=(q+1)\overline F.
\]
The Hecke eigenvalue relation also gives
\[
 T_q\overline F=\overline{a_q(f)}\,\overline F.
\]
As $\overline F\ne0$, we obtain the congruence
\[
 a_q(f)\equiv q+1\pmod\varpi.
\]

Now restrict to primes $q\equiv1\pmod{Np}$.
The characteristic polynomial of the residual representation $\bar\rho_f(\operatorname{Frob}_q)$  is
\[
 \det\!\left(X-\bar\rho_f(\operatorname{Frob}_q)\right)
 =X^2-\overline{a_q(f)}X+\overline q =(X-1)^2
 \qquad\text{in }\kappa[X].
\]

Put $L=\mathbb Q(\zeta_{Np})$. By the Chebotarev density theorem,
 every element of
\[
 P=\bar\rho_f(G_L)
\]
has characteristic polynomial $(X-1)^2$ over $\kappa$, and therefore is unipotent and has order
dividing $p$. Since $P$ is finite, Cauchy's theorem implies
that $P$ is a $p$-group.
Let $V=\overline\kappa^{\,2}$.
A finite $p$-group acting on a nonzero vector space in
characteristic $p$ has a nonzero fixed vector, so $V^P\ne0$.
Moreover, since $G_L$ is normal in $G_{\mathbb Q}$, $V^P$
is $G_{\mathbb Q}$-stable.
Absolute irreducibility forces $V^P=V$.

Thus $\bar\rho_f$ is trivial on $G_L$ and factors through
the abelian group $\operatorname{Gal}(L/\mathbb Q)$. However,
over $\overline\kappa$, commuting matrices have a common
eigenvector. This contradicts absolute irreducibility of $\bar\rho_f$.
Hence $d_p(F)=0$, and therefore $m_p(F;p)=0$.
\end{proof}
\begin{cor}\label{cor:main-cyclotomic-mu-irreducible}
Under the hypotheses of Theorem~\ref{thm:main-valuation-pointwise},
suppose moreover that the residual Galois representation $\bar\rho_f$
 is absolutely irreducible. Then $\mu_{\mathrm{ord}}=0$ if $f$ is ordinary at $p$,
and $\mu^+=\mu^-=0$ if $p\nmid N$ and $a_p(f)=0$.
\end{cor}

When $f$ is associated to an elliptic curve $E/\BQ$,
Mazur--Swinnerton-Dyer \cite{MazurSwinnertonDyer1974}
and Mazur--Tate--Teitelbaum \cite{MazurTateTeitelbaum1986}
constructed $p$-adic $L$-functions $\CL_p(E,T)$
in the ordinary case (including good ordinary and multiplicative reduction),
while Pollack \cite[Section~5.2]{Pollack2003}
constructed signed $p$-adic $L$-functions $\CL_p^\pm(E,T)$
in the good supersingular case with $a_p(E)=0$.
These functions are normalized using the N\'eron periods of $E$.
With our normalization,
\[
  \mathcal L_{\mathrm{ord}}(T)
  =\frac{\Omega_E}{2\Omega_f^+}\,\CL_p(E,T),
  \qquad
  \mathcal L^\pm(T)
  =\frac{\Omega_E}{2\Omega_f^+}\,\CL_p^\pm(E,T),
\]
where $\Omega_E=\int_{E(\mathbb R)}|\omega_E|$ is the
real N\'eron period of $E$.

The following conjectures on the vanishing of $\mu$-invariants
are due to Greenberg (see \cite[Conjectures~1.11 and~1.13]{Greenberg1999})
and Pollack \cite[Conjecture~6.3]{Pollack2003}
in the ordinary and supersingular cases, respectively.

\begin{conj}\label{conj:main-elliptic-mu}
Let $E/\BQ$ be an elliptic curve of conductor $N$, and let $p$
be a prime of good reduction or multiplicative reduction.
\begin{enumerate}
\item If $E$ has good ordinary or multiplicative reduction at $p$, then there exists a $\BQ$-isogenous elliptic curve $E'$ such that
\[
  \mu\bigl(\CL_p(E',T)\bigr)=0.
\]
\item If $E$ has supersingular reduction at $p$ with $a_p(E)=0$,
then
\[
  \mu\bigl(\CL_p^+(E,T)\bigr)
  =0=\mu\bigl(\CL_p^-(E,T)\bigr).
\]
\end{enumerate}
\end{conj}
\begin{cor}\label{cor:main-elliptic-mu}
    Suppose either that $p\in \{2,3\}$ or that
Conjecture~\ref{conj:joint-cusp-coverage} holds for a complete set of representatives $\alpha_1=1,\ldots,\alpha_r$ of $(\mathbb Z_p^\times)_{\mathrm{tors}}/\{\pm1\}$. Then Conjecture~\ref{conj:main-elliptic-mu} holds.
\end{cor}
\begin{proof}
Let $E_0$ be the optimal elliptic quotient of $J_1(N)$ attached to $f$,
and let $c_1$ be its Manin constant. Since $p^2\nmid N$,
\cite[Theorem~2.13]{Cesnavicius2018} gives $\operatorname{ord}_p(c_1)=0$.
By Proposition~\ref{prop:boundary-depth-neron-period},
\[
 m_p(F;p)=\operatorname{ord}_p\!\left(\frac{\Omega_{E_0}}{2\Omega_f^+}\right).
\]
Theorem~\ref{thm:cyclotomic-mu-depth} and the period comparison formulas
above therefore imply $\mu(\CL_p(E_0,T))=0$ in the ordinary case and
$\mu(\CL_p^\pm(E_0,T))=0$ in the supersingular case.
Taking $E'=E_0$ proves the ordinary assertion.

In the supersingular case, $E[p]$ is irreducible
(see \cite[Remark~5.5]{Pollack2003}), so $E$ and $E_0$ are linked by a
$\BQ$-isogeny of degree prime to $p$.
For such an isogeny, $\operatorname{ord}_p(\Omega_E/\Omega_{E_0})=0$.
Thus the signed $p$-adic $L$-functions for $E$ and $E_0$ agree up to
multiplication by a $p$-adic unit, and the assertion follows for $E$ as well.
\end{proof}

\subsubsection{Preliminaries}\label{sec:at-p-preliminaries}

We show how to compute the boundary congruence depth on $\Gamma_1(N)$ and verify that
ordinary stabilization and normalized depletion preserve the depth.

\begin{lem}\label{lem:congruence-depth-at-p}
For every $A$-valued modular symbol $H$ invariant under $\Gamma_1(N_H)$,
where $N_H\ge1$, we have
\begin{equation}\label{eq:fixed-level-depth-at-p}
 d_p(H)=\min_{\gamma\in\Gamma_1(N_H)}
 \operatorname{ord}_p H[\gamma\infty,\infty].
\end{equation}
Moreover,
\begin{equation}\label{eq:normalized-depletion-depth}
 d_p(F^\ast)=d_p(F),
\end{equation}
and if $f$ is ordinary at $p$, then $d_p(F_{\mathrm{ord}})=d_p(F)$.
\end{lem}

\begin{proof}
We first prove the fixed-level criterion~\eqref{eq:fixed-level-depth-at-p}.
For an integer $h\ge1$, define
\[
 c_H:\Gamma_1(N_H)\longrightarrow A/\varpi^hA,
 \qquad \gamma\longmapsto H[\gamma\infty,\infty]\bmod\varpi^h.
\]
By the additivity and invariance of $H$, we have
\[
 H[\gamma x,\infty]=H[x,\infty]+H[\gamma\infty,\infty]
 \qquad\bigl(\gamma\in\Gamma_1(N_H),\ x\in\mathbb P^1(\mathbb Q)\bigr).
\]
Consequently, $c_H$ is a homomorphism and vanishes on every cusp stabilizer.
If $H\equiv B\pmod{\varpi^h}$ for a boundary symbol $B$ on a congruence
subgroup, choose a positive multiple $D$ of $N_H$ such that $B$ is a boundary symbol
on $\Gamma(D)$. Then $c_H|_{\Gamma(D)}=0$, and
Lemma~\ref{lem:no-congruence-character} gives $c_H=0$ on $\Gamma_1(N_H)$.

Conversely, if $c_H=0$, then $H[x,\infty]\bmod\varpi^h$ is constant on
$\Gamma_1(N_H)$-orbits. Choose lifts
\[
 b:\Gamma_1(N_H)\backslash\mathbb P^1(\mathbb Q)\longrightarrow A,
 \qquad b({{}_{\Gamma_1(N_H)}[x]})\equiv H[x,\infty]\pmod{\varpi^h}.
\]
The boundary symbol
$B[x,y]=b({{}_{\Gamma_1(N_H)}[x]})-b({{}_{\Gamma_1(N_H)}[y]})$ satisfies
$B[x,y]\equiv H[x,y]\pmod{\varpi^h}$ by additivity, which completes the proof of~\eqref{eq:fixed-level-depth-at-p}.
The $A$-valued homomorphism $\gamma\mapsto F[\gamma\infty,\infty]$ on $\Gamma_1(N)$ is nonzero by Eichler--Shimura,
so $d_p(F)<\infty$.

We next prove $d_p(VH)=d_p(H)$.
Put $g=\operatorname{diag}(p,1)$, so $(VH)[x,y]=H[gx,gy]$ and
$(V^{-1}H)[x,y]=H[g^{-1}x,g^{-1}y]$.
For every integer $D\ge1$, matrix conjugation gives
\[
 g\Gamma(pD)g^{-1}\subseteq\Gamma(D),\qquad
 g^{-1}\Gamma(pD)g\subseteq\Gamma(D).
\]
If $B[x,y]=b(x)-b(y)$ with $b$ invariant under $\Gamma(D)$, then
$b\circ g$ and $b\circ g^{-1}$ are invariant under $\Gamma(pD)$.
Thus $VB$ and $V^{-1}B$ are integral boundary symbols on $\Gamma(pD)$.
Applying both pullbacks to boundary congruences gives
\[
 d_p(VH)\ge d_p(H),\qquad
 d_p(H)=d_p(V^{-1}VH)\ge d_p(VH).
\]

We compute depths of sums on a common group of the form $\Gamma_1(n)$.
If $H$ is invariant under $\Gamma_1(N_H)$, then
\[
 g\Gamma_1(pN_H)g^{-1}\subseteq\Gamma_1(N_H),
\]
so $VH$ is invariant under $\Gamma_1(pN_H)$.
In particular, $F,VF,V^2F$ and, in the ordinary case,
$F_{\mathrm{ord}},VF_{\mathrm{ord}}$ are invariant under $\Gamma_1(Np^2)$.
More generally, for $H_i$ invariant under $\Gamma_1(N_i)$, take
$n=\operatorname{lcm}(N_1,N_2)$ in~\eqref{eq:fixed-level-depth-at-p}.
By~\eqref{eq:fixed-level-depth-at-p}, we have
\[
 \begin{aligned}
 d_p(aH)&=\operatorname{ord}_p(a)+d_p(H)\qquad(0\ne a\in A),\\
 d_p(H_1+H_2)&\ge\min\{d_p(H_1),d_p(H_2)\}.
 \end{aligned}
\]
If $d_p(H_1)<d_p(H_2)$, choose $\gamma\in\Gamma_1(n)$ such that $\operatorname{ord}_p H_1[\gamma\infty,\infty]=d_p(H_1)$.
The value $H_2[\gamma\infty,\infty]$ has greater valuation, so equality holds
for the depth of $H_1+H_2$. Interchanging $H_1$ and $H_2$ covers the other
case of unequal depths.

We now prove $d_p(F_{\mathrm{ord}})=d_p(F)$ in the ordinary case.
The case $p\mid N$ follows from $F_{\mathrm{ord}}=F$.
Suppose $p\nmid N$, and put
\[
 \Gamma=\Gamma_1(N),\qquad
 J=\Gamma\cap g^{-1}\Gamma g=\Gamma_1(N)\cap\Gamma_0(p).
\]
Fix $h\ge1$ such that $F_{\mathrm{ord}}$ is congruent to a boundary symbol modulo $\varpi^h$,
and let $c=c_F:\Gamma\to A/\varpi^hA$.
Since $g\infty=\infty$, the definition of $F_{\mathrm{ord}}$ gives
\[
 F_{\mathrm{ord}}[\gamma\infty,\infty]
 =F[\gamma\infty,\infty]-\beta^{-1}F[g\gamma g^{-1}\infty,\infty]
 \qquad(\gamma\in J).
\]
It follows from~\eqref{eq:fixed-level-depth-at-p} that
\[
 c(\gamma)=\beta^{-1}c(g\gamma g^{-1})
 \qquad(\gamma\in\Gamma_1(Np)).
\]
Since $p\nmid N$, the Chinese remainder theorem shows that reduction of the upper-left entry modulo $p$ induces an isomorphism
$\Gamma_1(Np)\backslash J\simeq\mathbb F_p^\times$. Hence,
\[
 (p-1)\bigl(c(\gamma)-\beta^{-1}c(g\gamma g^{-1})\bigr)=0.
\]
Multiplication by $p-1$ is invertible on the finite $p$-group $A/\varpi^hA$,
so the two homomorphisms agree on $J$.

To extend these homomorphisms to a larger group, define
\[
 \Lambda=\left\{\eta\in\mathrm{SL}_2(\mathbb Z[1/p]):
 \eta\bmod N\in
 \left\{\begin{pmatrix}1&b\\0&1\end{pmatrix}:b\in\mathbb Z/N\mathbb Z\right\}
 \right\}.
\]
The group $\Lambda$ has finite index in $\mathrm{SL}_2(\mathbb Z[1/p])$,
and $g\Lambda g^{-1}=\Lambda$ because $p$ is invertible modulo $N$.
The upper unipotents with parameters in $\mathbb Z[1/p]$ and the lower
unipotents with parameters in $N\mathbb Z[1/p]$ belong to $\Lambda$.
The parameter sets are dense in $\mathbb Q_p$, and the upper and lower root
groups generate $\mathrm{SL}_2(\mathbb Q_p)$.
Hence $\Lambda$ is dense in $\mathrm{SL}_2(\mathbb Q_p)$.

Let $v_0$ and $v_1$ be the adjacent vertices of the Bruhat--Tits tree represented
by $\mathbb Z_p^2$ and $g^{-1}\mathbb Z_p^2$, respectively.
Since $\mathbb Z[1/p]\cap\mathbb Z_p=\mathbb Z$ and $g\Lambda g^{-1}=\Lambda$,
\[
 \operatorname{Stab}_\Lambda(v_0)=\Gamma,\qquad
 \operatorname{Stab}_\Lambda(v_1)=g^{-1}\Gamma g,\qquad
 \operatorname{Stab}_\Lambda([v_0,v_1])=J.
\]
The group $\mathrm{SL}_2(\mathbb Q_p)$ preserves vertex type and is transitive
on edges. Vertex and edge stabilizers are open, so density of $\Lambda$
implies that the quotient consists of a single edge. The action is without inversion.
By \cite[Chapter~I, \S4.1, Theorem 6]{SerreTrees}, we have
\[
 \Lambda=\Gamma*_{J}g^{-1}\Gamma g,
\]
the free product with amalgamation over $J$.
The two homomorphisms agree on $J$, so they extend to a homomorphism
\[
 \psi:\Lambda\longrightarrow A/\varpi^hA,\qquad
 \begin{cases}
 \psi(\gamma)=c(\gamma),\\
 \psi(g^{-1}\gamma g)=\beta^{-1}c(\gamma)
 \end{cases}
 \quad(\gamma\in\Gamma).
\]

The subgroup $\ker\psi$ has finite index in
$\mathrm{SL}_2(\mathbb Z[1/p])$.
For $\mathbb Q$ and $S=\{\infty,p\}$, Serre's theorem
\cite[\S2.6, Corollary~3, p.~499]{SerreCover} gives an integer $d_0\ge1$,
coprime to $p$, such that
\[
 \ker\!\left(\mathrm{SL}_2(\mathbb Z[1/p])
       \longrightarrow\mathrm{SL}_2(\mathbb Z/d_0\mathbb Z)\right)
 \subseteq\ker\psi.
\]
Taking $D=\operatorname{lcm}(d_0,N)$ gives
$\Gamma(D)\subseteq\ker\psi\cap\Gamma=\ker c$.
Since $c$ vanishes on every cusp stabilizer,
Lemma~\ref{lem:no-congruence-character} implies that $c=0$.
Consequently, $d_p(F_{\mathrm{ord}})\le d_p(F)$.
Conversely, the equality $d_p(VF)=d_p(F)$ and the inequality for the depth of a sum proved above imply
$d_p(F-\beta^{-1}VF)\ge d_p(F)$. Therefore $d_p(F_{\mathrm{ord}})=d_p(F)$.

Finally, we compute the depth of $F^\ast$ using the Hecke relations.
If $p^2\mid N$, then $U_pF=0$ and $F^\ast=F$.
If $p\parallel N$, then
\[
 F^\ast=pF-a_p(f)VF,\qquad a_p(f)=\pm1.
\]
The depths of $pF$ and $a_p(f)VF$ are $d_p(F)+1$ and $d_p(F)$,
respectively, so $d_p(F^\ast)=d_p(F)$.

When $p\nmid N$, the $T_p$ relation reads
\[
 F^\ast=pF-a_p(f)VF+V^2F.
\]
If $a_p(f)=0$, the depths of $pF$ and $V^2F$ are $d_p(F)+1$ and $d_p(F)$.
If $a_p(f)\ne0$ is not a unit, then $pF-a_p(f)VF$ has depth at least
$d_p(F)+\min\{1,\operatorname{ord}_p(a_p(f))\}>d_p(F)$.
Thus $d_p(F^\ast)=d_p(F)$ holds in both nonordinary cases.
If $a_p(f)$ is a unit, by the equality $\beta+p/\beta=a_p(f)$, we have
\[
 F^\ast=pF_{\mathrm{ord}}-\beta VF_{\mathrm{ord}}.
\]
The depths of $pF_{\mathrm{ord}}$ and $\beta VF_{\mathrm{ord}}$ are
$d_p(F_{\mathrm{ord}})+1$ and $d_p(F_{\mathrm{ord}})$, respectively.
Therefore $d_p(F^\ast)=d_p(F_{\mathrm{ord}})=d_p(F)$.
\end{proof}

\subsubsection{Proof of Theorems \ref{thm:main-cyclotomic-p}, \ref{thm:main-valuation-pointwise} and \ref{thm:cyclotomic-mu-depth}}
\label{sec:at-p-pointwise-proof}\label{sec:at-p-layer-proof}

\begin{proof}
  When $p=2$ or $3$, the torsion quotient $(\mathbb Z_p^\times)_{\mathrm{tors}}/\{\pm1\}$ is trivial,
  so the required surjectivity follows from
Theorem~\ref{thm:single-cusp-coverage}. Under our hypotheses, we may therefore choose a complete set $\alpha_1=1,\ldots,\alpha_r$ of representatives of
$(\mathbb Z_p^\times)_{\mathrm{tors}}/\{\pm1\}$ for which Conjecture~\ref{conj:joint-cusp-coverage} holds.

Put $d=m_p(F;p)$.  We take $H=F_{\mathrm{ord}}$ if $f$ is ordinary at $p$ and
$H=F$ otherwise. We will prove
$\mu(\Theta_{H,m})\le d$ for all sufficiently large $m$. By Lemma~\ref{lem:congruence-depth-at-p}, we have $ d_p(H)=d$. Let $h=ed+1\in\mathbb Z_{\ge1}$,
$\Gamma=\Gamma_1(N_H)$ and define
\[
 c_H:\Gamma\longrightarrow(A/\varpi^hA,+),\qquad
 \gamma\longmapsto H[\gamma\infty,\infty]\bmod\varpi^h,
 \qquad \Gamma'_h=\ker c_H.
\]
Then the group $\Gamma'_h$ is normal in $\Gamma$ with finite abelian quotient, and
by the identity
\[
 H[\gamma x,\infty]-H[x,\infty]=H[\gamma\infty,\infty]
 \qquad(\gamma\in\Gamma,\ x\in\mathbb P^1(\mathbb Q)),
\]
 $\Gamma'_h$ contains all cusp stabilizers.
 It follows
from Lemma~\ref{lem:no-congruence-character} that $\Gamma$ is the smallest congruence
subgroup containing $\Gamma'_h$.
 Choose $\gamma_0\in\Gamma$ such that
\[
 H[\gamma_0\infty,\infty]\not\equiv0\pmod{\varpi^{ed+1}}.
\]

We apply  Conjecture~\ref{conj:cusp-surjectivity-restated} with $M=N_H$, $s\ge\max\{1,\operatorname{ord}_p(N_H)\}$,
and the fixed  class $1\bmod p^s$. Since the only rational roots of unity are $\pm1$,
$\alpha_i/\alpha_j\notin\mathbb Q$ for
$i\ne j$.
Hence,
for $n$ sufficiently large, Conjecture~\ref{conj:cusp-surjectivity-restated}
 supplies an integer $u_1\equiv1\pmod{p^s}$ such that
\[
 \begin{aligned}
 {{}_{\Gamma'_h}[u_1/p^n]}&={{}_{\Gamma'_h}[\gamma_0(1/p^n)]},\\
 {{}_{\Gamma'_h}[\alpha_i u_1/p^n]}&={{}_{\Gamma'_h}[\alpha_i/p^n]}
                    &&(2\le i\le r).
 \end{aligned}
\]
Then we have
\begin{equation}\label{eq:p-tame-average-difference}
 \begin{aligned}
 {S_{H,n}(u_1)-S_{H,n}(1)}
 &\equiv\sum_{i=1}^r H[\alpha_i u_1/p^n,\alpha_i/p^n]\\
 &\equiv H[\gamma_0(1/p^n),1/p^n]\\
 &\equiv H[\gamma_0\infty,\infty]
   \not\equiv0\pmod{\varpi^{ed+1}}.
 \end{aligned}
\end{equation}
Taking $n=n_m$, the two coefficients $S_{H,n}(u_1)$ and $S_{H,n}(1)$ cannot both have
valuation greater than $d$. Thus
\begin{equation}\label{eq:p-coefficient-upper}
 \mu(\Theta_{H,m})\le d.
\end{equation}

 For $p\nmid a$ and $n$ sufficiently large, the Hecke relations imply
\begin{equation}\label{eq:p-fibre-sums}
 \sum_{b\bmod p}S_{H,n}(a+bp^{n-1})
 =\begin{cases}
 \beta S_{H,n-1}(a),&H=F_{\mathrm{ord}},\\
 a_p(f)S_{F,n-1}(a)-S_{F,n-2}(a),
       &H=F,\ p\nmid N,\\
 0,&H=F,\ p^2\mid N.
 \end{cases}
\end{equation}

Suppose first that $H=F_{\mathrm{ord}}$. By  \cite[Lemma~3.2]{Cremona1992}, the cusps $(a+bp^n)/p^{n+1}$, with $b\bmod p$,
belong to one $\Gamma_1(N_H)$-orbit. Combining this with
Lemma~\ref{lem:congruence-depth-at-p} and the Hecke relation above,
we obtain, for $n$ sufficiently large,
\[
 H[a/p^n,\infty]
 \equiv(p/\beta)H[a/p^{n+1},\infty]\pmod{p^d}.
\]
Since $\beta$ is a unit, iterating this congruence shows that the left side is zero modulo $p^d$. Therefore, $\mu(\Theta_{H,m})\geq d$.

Suppose now that $p\nmid N$ and $f$ is nonordinary. All cusps $a/p^n$ with $p\nmid a$
belong to one $\Gamma_1(N)$-orbit for each $n$.
Write $C_n$ for their common value under $F[\,\cdot\,,\infty]$ modulo $p^d$. Then
\[
 C_n=a_p(f)C_{n+1}-pC_{n+2}.
\]
Since $a_p(f)$ is not a unit, repeated substitution in this recurrence yields $C_n=0$
modulo $p^d$. Thus $\mu(\Theta_{H,m})\geq d$ in this case as well. Together with~\eqref{eq:p-coefficient-upper}, this proves
\begin{equation}\label{eq:p-coefficient-content}
 \mu(\Theta_{H,m})=d\quad\text{if $f$ is ordinary, or $p\nmid N$ and $f$ is nonordinary}.
\end{equation}

Suppose $f$ is ordinary at $p$.
 By ~\eqref{eq:p-fibre-sums}, we have
\[
 \Theta_{m+1}\equiv\beta\Theta_m
       \pmod{X^{p^m}-1}.
\]
For a cyclotomic character $\chi$ of order $p^m$,
we have
\[
 \Theta_m(\chi(g_m))
 =\Theta_{F,m}(\chi(g_m))
 =L^{\mathrm{alg}}(1,f\otimes\chi^{-1}).
\]
Hence under the canonical identification
\[
 A[[T]]\simeq
 \varprojlim_m A[T]/\bigl((1+T)^{p^m}-1\bigr),
\]
the power series $\CL_{\ord}$ corresponds to the compatible system
\[
 \bigl(\beta^{-n_m}\Theta_m(1+T)\bigr)_m.
\]
By \cite[Lemma 3.1]{PollackWeston2011}, $\mu_\ord=\mu(\Theta_m)=d$ for all sufficiently large $m$. This proves the ordinary part of Theorem~\ref{thm:cyclotomic-mu-depth}. Part (1) of Theorem~\ref{thm:main-valuation-pointwise} follows from the Weierstrass preparation theorem
(see, for example, \cite[proof of Proposition~6.9, p.~551]{Pollack2003}).

Suppose $p\nmid N$ and $f$ is nonordinary at $p$. By \cite[Theorem~4.1 and its proof]{PollackWeston2011}, there exist constants
$\lambda^+$ and $\lambda^-$ such that, for all sufficiently large $k$,
\begin{equation}\label{eq:p-nonordinary-stable-degrees}
 \lambda_k=q_k+\lambda^{\epsilon_k}.
\end{equation}
The Hecke relation~\eqref{eq:p-fibre-sums}
implies the congruence
\begin{equation}\label{eq:p-three-term-relation}
 \Theta_k(X)\equiv a_p(f)\Theta_{k-1}(X)
 -\Phi_{p^{k-1}}(X)\Theta_{k-2}(X)
 \pmod{X^{p^{k-1}}-1}.
\end{equation}
By \eqref{eq:p-coefficient-content},
for $k$ sufficiently large, we have
\[
 \mu(\Theta_k)=\mu(\Theta_{k-1})=\mu(\Theta_{k-2})=d.
\]
Hence
\[
 R_k(X):=
 \frac{\Theta_k(X)-a_p(f)\Theta_{k-1}(X)
       +\Phi_{p^{k-1}}(X)\Theta_{k-2}(X)}
      {X^{p^{k-1}}-1}
 \in A[X],
 \qquad \mu(R_k)\ge d.
\]

The following argument also applies when $p=2$.
Divide~\eqref{eq:p-three-term-relation} by $\varpi^{ed}$ and reduce
modulo $\varpi$, with $X=1+T$.
In degrees less than $p^{k-1}$, the right side is
$-T^{\varphi(p^{k-1})}(\varpi^{-ed}\Theta_{k-2}(1+T))$.
Since $\lambda_{k-2}<p^{k-2}$, this gives
\[
 \lambda_k=\varphi(p^{k-1})+\lambda_{k-2}<p^{k-1}.
\]
The same recurrence holds for $q_k$, proving that $\lambda_k-q_k$
is eventually constant for each parity of $k$.

Fix a primitive $p^m$-th root $\zeta=\chi(g_m)$.
Choose $k_0$ sufficiently large that
$\mu(\Theta_k)=d$ and
$\lambda_k=q_k+\lambda^{\epsilon_k}<p^{k-1}$
for all $k\ge k_0$.
By the Weierstrass preparation theorem
(cf.~\cite[proof of Proposition~6.9]{Pollack2003}),
for $k=k_0,k_0+1$ and $m$ sufficiently large,
\[
 \operatorname{ord}_p\Theta_k(\zeta)
 =d+\frac{\lambda_k}{\varphi(p^m)}.
\]
Since $ \mu(R_k)\ge d$, we have
\begin{equation}\label{eq:p-recursion-error-bound}
 \operatorname{ord}_p\bigl((\zeta^{p^{k-1}}-1)R_k(\zeta)\bigr)
 \ge d+\frac{p^{k-1}}{\varphi(p^m)}
 >d+\frac{\lambda_k}{\varphi(p^m)}.
\end{equation}
For $k_0+2\le k\le m$, we have
\begin{equation}\label{eq:p-evaluated-three-term}
 \Theta_k(\zeta)
 =a_p(f)\Theta_{k-1}(\zeta)
  -\Phi_{p^{k-1}}(\zeta)\Theta_{k-2}(\zeta)
  +(\zeta^{p^{k-1}}-1)R_k(\zeta),
\end{equation}
and
\begin{equation}\label{eq:p-cyclotomic-multiplier}
 \operatorname{ord}_p\Phi_{p^{k-1}}(\zeta)
 =\frac{\varphi(p^{k-1})}{\varphi(p^m)},
\end{equation}
so if $a_p(f)=0$, then by induction,
\[
 \operatorname{ord}_p\Theta_m(\zeta)
 =d+\frac{q_m+\lambda^{\epsilon_m}}{\varphi(p^m)}.
\]

Now suppose $\beta_p<+\infty$. Let
\begin{equation}\label{eq:p-successive-degree-comparison}
D_k:= \frac{\lambda_k-\lambda_{k-1}}{\varphi(p^m)}
 =\frac{p^{k-m}}{p+1}
  +O\!\left(\frac1{\varphi(p^m)}\right)
 \qquad(k_0+2\le k\le m).
\end{equation}
After enlarging $k_0$ and then taking $m$ sufficiently large,
we have $D_{k_0+2}<\beta_p$, and the $D_k$ are strictly
increasing and distinct from $\beta_p$.
For the latter assertion, write $q_k=(p^k-c_k)/(p+1)$, where
$c_k=1$ for even $k$ and $c_k=p$ for odd $k$.
If $\beta_p=p^{k-m}/(p+1)$, then
\[
 \varphi(p^m)(D_k-\beta_p)
 =\lambda^{\epsilon_k}-\lambda^{\epsilon_{k-1}}
   +\frac{c_{k-1}-c_k}{p+1}\ne0,
\]
since the last term is not an integer.
The remaining values $p^{-j}/(p+1)$, $j\ge0$, are uniformly separated
from the fixed positive number $\beta_p$, so
\eqref{eq:p-successive-degree-comparison} excludes equality for large $m$.
Let $t$ be the first index in the range $k_0+2\le t\le m$ satisfying
$D_{t}>\beta_p$,
and put $t=m+1$ if none exists.
By induction as before,
\begin{equation}\label{eq:p-valuations-before-switch}
 \operatorname{ord}_p\Theta_k(\zeta)
 =d+\frac{\lambda_k}{\varphi(p^m)}
 \qquad(k_0\le k<t).
\end{equation}

If $t\le m$, then
\[
 \operatorname{ord}_p\Theta_t(\zeta)
 =d+\frac{\lambda_{t-1}}{\varphi(p^m)}+\beta_p.
\]
Moreover, $\beta_p\le p^{t-m}/(p+1)$ for $m$ sufficiently large.
Thus, for $t<k\le m$,
\[
 \operatorname{ord}_p\Phi_{p^{k-1}}(\zeta)
 =p^{k-m-1}\ge p^{t-m}>2\beta_p.
\]
By induction again, we have
\[
 \operatorname{ord}_p\Theta_k(\zeta)
 =d+\frac{\lambda_{t-1}}{\varphi(p^m)}
   +(k-t+1)\beta_p
 \qquad(t\le k\le m).
\]

To prove \eqref{eq:p-pointwise-nonordinary},
note that for $m$ sufficiently large, there exists an integer
$1\le J\le m-k_0-2$ such that
$D_{m-J}<\beta_p$ and $J\beta_p>3$. For $J<j<m$, we then have
\[
 j\beta_p+
 \frac{q_{m-j}+\lambda^{\epsilon_{m-j}}}{\varphi(p^m)}
 >2>
 \frac{q_m+\lambda^{\epsilon_m}}{\varphi(p^m)}.
\]
Hence it suffices to consider $0\le j\le J$.
For $0\le j< J$, the difference
\[
 \begin{aligned}
 &\left((j+1)\beta_p+
 \frac{q_{m-j-1}+\lambda^{\epsilon_{m-j-1}}}{\varphi(p^m)}\right)
 -\left(j\beta_p+
 \frac{q_{m-j}+\lambda^{\epsilon_{m-j}}}{\varphi(p^m)}\right)\\
 &\qquad=
 \beta_p-\frac{\lambda_{m-j}-\lambda_{m-j-1}}{\varphi(p^m)}.
 \end{aligned}
\]
 is negative for $j<m-t+1$ and positive
for $j\ge m-t+1$. Thus
\[
 \min_{0\le j<m}
 \left\{
 j\beta_p+
 \frac{q_{m-j}+\lambda^{\epsilon_{m-j}}}{\varphi(p^m)}
 \right\}
 =(m-t+1)\beta_p+
 \frac{\lambda_{t-1}}{\varphi(p^m)},
\]
which completes the proof of Theorem~\ref{thm:main-valuation-pointwise}.

We now prove the nonordinary part of Theorem~\ref{thm:cyclotomic-mu-depth}, where $a_p(f)=0$. By \cite[ Lemma~4.8]{Pollack2003}, the half-logarithms satisfy the following identities for $\zeta$ of order $p^m$:
\[
 \begin{aligned}
 \log_p^-(\zeta-1)=0,\qquad
 \operatorname{ord}_p\log_p^+(\zeta-1)
   &=\frac{q_m}{\varphi(p^m)}-\frac{m+1}{2}
       &&(m\text{ odd}),\\
 \log_p^+(\zeta-1)=0,\qquad
 \operatorname{ord}_p\log_p^-(\zeta-1)
   &=\frac{q_m}{\varphi(p^m)}-\frac{m+2}{2}
       &&(m\text{ even}).
 \end{aligned}
\]
Combining these identities with~\eqref{eq:main-av-interpolation} and~\eqref{eq:main-signed-decomposition}, we obtain
\begin{equation}\label{eq:p-signed-value-comparison}
 \operatorname{ord}_p L^{\mathrm{alg}}(1,f\otimes\chi^{-1})
 =\frac{q_m}{\varphi(p^m)}
  +\operatorname{ord}_p\mathcal L^{\epsilon_m}(\zeta-1).
\end{equation}

By the Weierstrass preparation theorem, there exist nonnegative integers $\lambda_{\mathrm{an}}^{\pm}$ such that
for $m$ sufficiently large,
\[
 \operatorname{ord}_p\mathcal L^{\epsilon_m}(\zeta-1)
 =\mu^{\epsilon_m}
  +\frac{\lambda_{\mathrm{an}}^{\epsilon_m}}{\varphi(p^m)}.
\]
Therefore, by Equations~\eqref{eq:p-pointwise-nonordinary} and
\eqref{eq:p-signed-value-comparison}, letting $m$ tend to infinity through each parity, we have
$\mu^+=\mu^-=d$,  which completes the proof of Theorem \ref{thm:cyclotomic-mu-depth}.

Next, we prove Theorem~\ref{thm:main-cyclotomic-p}.

By Lemma~\ref{lem:congruence-depth-at-p}, $F$ is congruent to a boundary symbol modulo $p^d$
on $\Gamma_1(N)$.
 Write
\[
 \Theta_{F,m}(X)=\sum_{j=0}^{p^m-1}a_{m,j}X^j,
 \qquad a_{m,j}=S_{F,n_m}(u_{m,j}).
\]
Take $m$ sufficiently large that $n_m-1\ge\operatorname{ord}_p(N)$. Since $g^{p^{m-1}}\equiv1\pmod{p^{n_m-1}}$,
\cite[Lemma~3.2]{Cremona1992} shows that, for $1\le i\le r$, $0\le j<p^{m-1},\ 0\le b<p$, the cusps $\alpha_iu_{m,j+bp^{m-1}}/p^{n_m}$ and $\alpha_iu_{m,j}/p^{n_m}$ lie in the same $\Gamma_1(N)$-orbit.
The boundary congruence therefore implies
\[
 a_{m,j+bp^{m-1}}\equiv a_{m,j}\pmod{p^d}
 \qquad(0\le j<p^{m-1},\ 0\le b<p).
\]

Let $\chi$ be a
cyclotomic character of order $p^m$, and put $\zeta=\chi(g_m)$. Using $\sum_{b=0}^{p-1}\zeta^{bp^{m-1}}=0$, we obtain
\begin{equation}\label{eq:p-primitive-average}
 \begin{aligned}
 L^{\mathrm{alg}}(1,f\otimes\chi^{-1})
 &=\sum_{j=0}^{p^{m-1}-1}\zeta^j
        \sum_{b=0}^{p-1}a_{m,j+bp^{m-1}}\zeta^{bp^{m-1}}\\
 &=\sum_{j=0}^{p^{m-1}-1}\zeta^j
        \sum_{b=0}^{p-2}
        \bigl(a_{m,j+bp^{m-1}}-a_{m,j+(p-1)p^{m-1}}\bigr)
                       \zeta^{bp^{m-1}}.
 \end{aligned}
\end{equation}
Each coefficient difference has valuation at least $d$, so
\begin{equation}\label{eq:p-value-lower-bound}
 \operatorname{ord}_p L^{\mathrm{alg}}(1,f\otimes\chi^{-1})\ge d.
\end{equation}

To complete the proof of Theorem~\ref{thm:main-cyclotomic-p}, it remains to find a constant $C_{F,p}>0$ such that, for each sufficiently large $m$,
some cyclotomic character $\chi$ of order $p^m$ satisfies
\[
 \operatorname{ord}_p L^{\mathrm{alg}}(1,f\otimes\chi^{-1})\le d+C_{F,p}.
\]
If $p^2\nmid N$, the pointwise formulas just proved give this bound
for every such $\chi$: the ordinary correction tends to zero, and the
$j=0$ term in~\eqref{eq:p-pointwise-nonordinary} is bounded because
$q_m/\varphi(p^m)$ is bounded and $\lambda^\pm$ are fixed.

Suppose now that $p^2\mid N$. The relation~\eqref{eq:p-fibre-sums} implies
\begin{equation}\label{eq:p-additive-factor}
 \Theta_m(X)=(X^{p^{m-1}}-1)Q_m(X),
 \qquad Q_m\in A[X],\quad \deg Q_m<\varphi(p^m).
\end{equation}
It follows from~\eqref{eq:p-coefficient-upper} that
$\mu(Q_m)=\mu(\Theta_m)\le d$ for $m$ sufficiently large.
For a primitive $p^m$-th root $\zeta$,
\begin{equation}\label{eq:p-additive-evaluation}
 \operatorname{ord}_p\Theta_m(\zeta)
 =\frac{1}{p-1}+\operatorname{ord}_p Q_m(\zeta).
\end{equation}

Choose an integral
$\mathbb Z_p$-basis $\omega_1,\ldots,\omega_t$ of $A$.
Write
\[
 Q_m(1+T)=\sum_{i=1}^t\omega_i R_{m,i}(T),
 \qquad R_{m,i}\in\mathbb Z_p[T],\quad \deg R_{m,i}<\varphi(p^m).
\]
Then at least one polynomial $R_{m,i}$ satisfies $\mu(R_{m,i})\leq d$.
Consequently, $\operatorname{ord}_p R_{m,i}(\zeta-1)<d+1$.

The matrix $(\sigma(\omega_i))_{\sigma,i}$, where $\sigma$ ranges over
the embeddings of $K$ into $\overline{\mathbb Q}_p$, is invertible.
Its inverse has entries of valuation at least $-C_K$ for a constant
$C_K\ge0$ independent of $m$.
Applying the inverse matrix to the system of equations
\[
 Q_m^\sigma(\zeta)
 =\sum_{i=1}^t\sigma(\omega_i)R_{m,i}(\zeta-1)
\]
shows that there exists $\sigma$ such that
$\operatorname{ord}_p Q_m^\sigma(\zeta)<d+1+C_K$.
Extend $\sigma$ to an automorphism of $\overline{\mathbb Q}_p$ and put
$\zeta'=\sigma^{-1}(\zeta)$. Then $\zeta'$ is also a primitive $p^m$-th root of unity and satisfies
$\operatorname{ord}_p Q_m(\zeta')<d+1+C_K$.
Choose $\chi$ with $\chi(g_m)=\zeta'$.
Combining
\eqref{eq:p-polynomial-interpolation} and
\eqref{eq:p-additive-evaluation}, we may take
$C_{F,p}=1+C_K+1/(p-1)$, which completes the proof of
Theorem~\ref{thm:main-cyclotomic-p}.
\end{proof}

\section{Residual distributions and homology generation}
\label{sec:residual-distributions-homology}
We apply cusp distribution from Section~\ref{sec:cusp-equidistribution}
to residual modular symbols and to homology generation, identifying
reduced symbol values with labels in finite cusp covers.
In Section~\ref{sec:mazur-rubin}, the single-coordinate cusp
equidistribution conjecture implies joint equidistribution among the
admissible residual values (Theorem~\ref{thm:mr-prime-power}).
Under the classical hypotheses at odd $\ell$, this yields the
prime-power case of the Mazur--Rubin conjecture
(Corollary~\ref{cor:mr-prime-power-classical}).
Unconditionally, our single-coordinate cusp coverage theorem shows that
every admissible tuple occurs in each sufficiently large layer
(Theorem~\ref{thm:mr-residual-coverage}).

In Section~\ref{sec:sun-homology-generation}, we deduce a joint homology
generation result from joint cusp coverage
(Theorem~\ref{thm:sun-joint-homology}), and prove a single-coordinate
generation result unconditionally (Theorem~\ref{thm:single-homology}).

\subsection{Residual distributions and the Mazur--Rubin conjecture}
\label{sec:mazur-rubin}

In this subsection we study the joint distribution of finitely many integral
modular symbols modulo prime powers at reduced fractions $a/p^n$ as $n$
tends to infinity. This is a prime-power analogue of the Mazur--Rubin conjecture
(\S\ref{sec:mr-classical-comparison}). Assuming the single-coordinate
cusp equidistribution conjecture, we prove joint equidistribution among
the admissible residual symbol values
(Theorem~\ref{thm:mr-prime-power}, \S\ref{sec:mr-proofs}).
Unconditionally, we show that every admissible value occurs in each
sufficiently large layer
(Theorem~\ref{thm:mr-residual-coverage}, \S\ref{sec:mr-proofs}).
Finally, we explain how, under the classical
hypotheses at odd $\ell$, our equidistribution result yields the
prime-power denominator case of the Mazur--Rubin conjecture
(\S\ref{sec:mr-classical-comparison}).
\subsubsection{Main results}
\label{sec:mr-main-results}

Let $p$ and $\ell$ be arbitrary primes, and let $A$ be the ring of
integers of a finite extension of $\mathbb Q_\ell$, with uniformizer
$\varpi$. Let $G=\Gamma_1(M)$, where $M\ge1$.  Fix an integer
$d\ge1$ and symbols
\[
 \Phi_1,\ldots,\Phi_d\in\operatorname{Hom}_G
 \bigl(A[\mathbb P^1(\mathbb Q)]^0,A\bigr).
\]
The action of $G$ on $A$ is trivial.
Put $\boldsymbol\Phi=(\Phi_1,\ldots,\Phi_d)$, with evaluation
defined coordinatewise, 
and define
\[
 c_{\boldsymbol\Phi}:G\longrightarrow(A^d,+),\qquad
 \gamma\longmapsto\boldsymbol\Phi[\gamma\infty,\infty].
\]

Fix an integer $k\ge1$ and put $R_k=A/\varpi^kA$.
Write $\overline{\boldsymbol\Phi}$ for the  reduction
of $\boldsymbol\Phi$ modulo $\varpi^k$. Set
\[
 D_{\boldsymbol\Phi,k}=\operatorname{im}(c_{\boldsymbol\Phi}\bmod\varpi^k).
\]
Fix an integer $s\ge\max\{1,\operatorname{ord}_p(M)\}$ and let $u_0$ be   an integer
prime to $p$. For integers $n\ge s$, put
\[
 x_n=u_0/p^n,\qquad
 U_n=\{u\bmod p^n:u\equiv u_0\pmod{p^s}\},\qquad
 \mathcal A_n=\overline{\boldsymbol\Phi}[x_n,\infty]+D_{\boldsymbol\Phi,k}.
\]
Let $\mathbf1_{\mathcal A_n}$ denote the indicator function of this coset.

Our first main result deduces joint equidistribution on the admissible coset $\mathcal A_n$
from single-coordinate cusp equidistribution.

\begin{thm}\label{thm:mr-prime-power}
Assume Conjecture~\ref{conj:cusp-equidistribution-restated} for
 $r=1$. Then
\begin{equation}\label{eq:mr-ball-distribution}
 \max_{\mathbf b\in R_k^d}\left|
 \frac{\#\{u\in U_n:\overline{\boldsymbol\Phi}[u/p^n,\infty]=\mathbf b\}}{p^{n-s}}
 -\frac{\mathbf1_{\mathcal A_n}(\mathbf b)}{|D_{\boldsymbol\Phi,k}|}
 \right|\longrightarrow0  \quad (n\ra \infty).
\end{equation}
In particular, if $D_{\boldsymbol\Phi,k}=R_k^d$, then for every $\mathbf b\in R_k^d$,
\begin{equation}\label{eq:mr-tower-distribution}
 \frac{\#\{u\bmod p^n:(u,p)=1,\
 \overline{\boldsymbol\Phi}[u/p^n,\infty]=\mathbf b\}}{\varphi(p^n)}
 \longrightarrow |R_k|^{-d}\quad (n\ra \infty).
\end{equation}
\end{thm}

The single-coordinate surjectivity theorem
(Theorem~\ref{thm:cusp-single-restated}) shows unconditionally that
for all sufficiently large $n$, every element of $\mathcal A_n$ occurs:

\begin{thm}\label{thm:mr-residual-coverage}
For $n$ sufficiently large,
\[
 \{\overline{\boldsymbol\Phi}[u/p^n,\infty]:u\in U_n\}=\mathcal A_n.
\]
\end{thm}

The proofs of these two theorems are given in
Section~\ref{sec:mr-proofs}.
In Section~\ref{sec:mr-classical-comparison}, we verify the
condition $D_{\boldsymbol\Phi,k}=R_k$ for the classical N\'eron-normalized symbols in the $d=1$ case.

\begin{remark}\label{rem:mr-signed-independence}
For $d=2$, take $\Phi_1=\Phi^+$ and $\Phi_2=\Phi^-$ satisfying
$\Phi^\pm[-x,-y]=\pm\Phi^\pm[x,y]$ for all
$x,y\in\mathbb P^1(\mathbb Q)$.
Let $j=\operatorname{diag}(-1,1)$, which normalizes $G$ and fixes $\infty$.
Then $c_{\Phi^\pm}(j\gamma j^{-1})=\pm c_{\Phi^\pm}(\gamma)$.
Thus $D_{\boldsymbol\Phi,k}$ is stable under $(a,b)\mapsto(a,-b)$.
If $\ell$ is odd, taking half the sum and difference of $(a,b)$ and $(a,-b)$ shows that
\[
 D_{\boldsymbol\Phi,k}=D_{\Phi^+,k}\times D_{\Phi^-,k}.
\]
Consequently, under the hypothesis of Theorem~\ref{thm:mr-prime-power},
the plus and minus values are asymptotically independent on each fixed residue class \(u_0+p^s\mathbb Z_p\subset\mathbb Z_p^\times\), with uniform marginals on their respective admissible cosets.
\end{remark}

\subsubsection{Proof of the main results}
\label{sec:mr-proofs}

Additivity and $G$-invariance give
\begin{equation}\label{eq:mr-period-translation}
 \boldsymbol\Phi[\gamma x,\infty]
 =\boldsymbol\Phi[x,\infty]+c_{\boldsymbol\Phi}(\gamma)
 \qquad(\gamma\in G,\ x\in\mathbb P^1(\mathbb Q)).
\end{equation}
Taking $x=\delta\infty$ shows that $c_{\boldsymbol\Phi}$ is a homomorphism.
If $\gamma$ fixes a cusp $x$, the same identity gives
$c_{\boldsymbol\Phi}(\gamma)=0$; in particular, translation by $1$ lies in its kernel.
 Put
\[
 K_{\boldsymbol\Phi,k}=\ker(c_{\boldsymbol\Phi}\bmod\varpi^k).
\]
Then $K_{\boldsymbol\Phi,k}$ is normal in $G$, with finite abelian
quotient $D_{\boldsymbol\Phi,k}$, and contains every cusp stabilizer.
The congruence closure of $K_{\boldsymbol\Phi,k}$ is normal in $G$,
since $K_{\boldsymbol\Phi,k}$ is normal and conjugation by $G$ preserves
congruence subgroups. Applying Lemma~\ref{lem:no-congruence-character}
to the resulting abelian congruence quotient shows that this closure is $G$.

Let
\[
 c_{K_{\boldsymbol\Phi,k}}:
 K_{\boldsymbol\Phi,k}\backslash\mathbb P^1(\mathbb Q)
 \longrightarrow G\backslash\mathbb P^1(\mathbb Q)
\]
be the natural projection. 
The following map is a bijection:
\begin{equation}\label{eq:mr-fibre-identification}
 \begin{aligned}
 c_{K_{\boldsymbol\Phi,k}}^{-1}({}_G[x_n])\xrightarrow{\sim}\mathcal A_n,\quad
 {}_{K_{\boldsymbol\Phi,k}}[\gamma x_n]&\longmapsto
 \overline{\boldsymbol\Phi}[\gamma x_n,\infty]
 =\overline{\boldsymbol\Phi}[x_n,\infty]
 +(c_{\boldsymbol\Phi}(\gamma)\bmod\varpi^k).
 \end{aligned}
\end{equation}
For $u\in U_n$, ${}_G[u/p^n]={}_G[x_n]$, as shown in
Section~\ref{sec:cusp-conjectures}.
For each $\mathbf b\in\mathcal A_n$, let $y_{n,\mathbf b}$ be the unique
 point in $c_{K_{\boldsymbol\Phi,k}}^{-1}({}_G[x_n])$ corresponding to $\mathbf b$ under~\eqref{eq:mr-fibre-identification}.
Then
\[
 \{u\in U_n:\overline{\boldsymbol\Phi}[u/p^n,\infty]=\mathbf b\}
 =\{u\in U_n:{}_{K_{\boldsymbol\Phi,k}}[u/p^n]=y_{n,\mathbf b}\}.
\]
Thus Conjecture~\ref{conj:cusp-equidistribution-restated} with $r=1$ implies~\eqref{eq:mr-ball-distribution}, while
Theorem~\ref{thm:cusp-single-restated} implies
Theorem~\ref{thm:mr-residual-coverage}.

If $D_{\boldsymbol\Phi,k}=R_k^d$, then 
\(\mathcal A_n
=\overline{\boldsymbol\Phi}[u_0/p^n,\infty]+D_{\boldsymbol\Phi,k}
=R_k^d\). Therefore
~\eqref{eq:mr-tower-distribution} follows from 
~\eqref{eq:mr-ball-distribution}
and the identity
\[
\begin{aligned}
&\frac{\#\{u\bmod p^n:p\nmid u,\ 
 \overline{\boldsymbol\Phi}[u/p^n,\infty]=\mathbf b\}}
 {\varphi(p^n)}\\
&=\frac1{\varphi(p^s)}
 \sum_{u_0\in(\mathbb Z/p^s\mathbb Z)^\times}
 \frac{\#\{u\bmod p^n:u\equiv u_0\pmod{p^s},\
 \overline{\boldsymbol\Phi}[u/p^n,\infty]=\mathbf b\}}
 {p^{n-s}}.
\end{aligned}
\]

\subsubsection{Relation to the Mazur--Rubin conjecture}
\label{sec:mr-classical-comparison}

Let $E/\mathbb Q$ be an elliptic curve of conductor $N$, with associated
newform $f_E$. Let $\omega_E$ be a N\'eron differential, and choose generators
$\gamma_E^\pm$ of the $\pm1$ eigenspaces of complex conjugation in
$H_1(E(\mathbb C),\mathbb Z)$ so that the periods
\[
 \Omega_E^\pm=\int_{\gamma_E^\pm}\omega_E
\]
satisfy $\Omega_E^+>0$ and $\Omega_E^-\in i\mathbb R_{>0}$.
Using the notation of Section~\ref{sec:cyclotomic-modular-symbols}, define
\begin{equation}\label{eq:mr-symbol-normalization}
 F_E^\varepsilon
 =-\frac{\omega_{f_E}^\varepsilon}{\Omega_E^\varepsilon}
 =-\frac{\Omega_{f_E}^\varepsilon}{\Omega_E^\varepsilon}F^\varepsilon,
 \qquad
 m_E^\varepsilon(x)=F_E^\varepsilon[x,\infty]
 \quad\bigl(x\in\mathbb P^1(\mathbb Q),\ \varepsilon\in\{+,-\}\bigr).
\end{equation}
The minus sign reflects integration from $x$ to $\infty$, and the
signed projection is $(1+\varepsilon\iota)/2$, as in
Section~\ref{sec:cyclotomic-modular-symbols}; in particular,
$m_E^\varepsilon(\infty)=0$. See also \cite[\S1.3]{LeeSun}
for the formulation in terms of N\'eron-normalized modular symbols.
Thus $F_E^\varepsilon[x,y]=m_E^\varepsilon(x)-m_E^\varepsilon(y)$.
To apply Theorem~\ref{thm:mr-prime-power},
we take $G=\Gamma_1(N)$, $A=\mathbb Z_\ell$, $d=1$, and
$\Phi_1=F_E^\varepsilon$, so that $\Phi_1[x,\infty]=m_E^\varepsilon(x)$;
the required integrality is verified below.
For $q\ge2$, let
\[
 \Sigma_q=\{a/q:0<a<q,\ (a,q)=1\}.
\]

We state the Mazur--Rubin conjecture in odd residual characteristic
\cite[Conjecture~B]{LeeSun} in the normalization above.

\begin{conj}
\label{conj:mazur-rubin-residual}
Let $\ell$ be an odd prime at which $E$ has good ordinary reduction, and assume
that $E[\ell]$ is irreducible. For every $\varepsilon\in\{+,-\}$ and
$b\in\mathbb F_\ell$,
\begin{equation}\label{eq:mr-all-denominators}
 \lim_{q\to\infty}
 \frac{\#\{x\in\Sigma_q:m_E^\varepsilon(x)\equiv b\pmod\ell\}}
 {\varphi(q)}
 =\frac1\ell.
\end{equation}
\end{conj}

To apply Theorem~\ref{thm:mr-prime-power} under the single-coordinate
cusp equidistribution conjecture, it remains to verify that
$F_E^\varepsilon$ is integral and $D_{F_E^\varepsilon,k}=\mathbb Z/\ell^k\mathbb Z$ for every $k\ge1$.
The following lemma establishes these properties under the hypotheses of the conjecture above.

\begin{lem}\label{lem:mr-integral-periods}
Assume that $\ell$ is odd, that $E$ has good ordinary reduction at $\ell$,
and that $E[\ell]$ is irreducible. Then for each $\varepsilon\in\{+,-\}$, the symbol $F_E^\varepsilon$ is $\mathbb Z_\ell$-valued, and
the image of the map
\[
 c_{F_E^\varepsilon}:G\longrightarrow(\BZ_\ell,+),\qquad
 \gamma\longmapsto F_E^\varepsilon[\gamma\infty,\infty]
\]
contains an $\ell$-adic unit.
 In particular,
\[
 D_{F_E^\varepsilon,k}=\mathbb Z/\ell^k\mathbb Z
 \qquad(k\ge1).
\]
\end{lem}

\begin{proof}
Fix $\varepsilon\in\{+,-\}$. Since $\ell$ is odd, irreducibility of
$E[\ell]$ implies absolute irreducibility
\cite[\S3.3, p.~198]{Serre1987}.
By Proposition~\ref{prop:irreducible-boundary-depth-zero}, applied with
$p=\ell$, and~\eqref{eq:fixed-level-depth-at-p},
\[
 \min_{\gamma\in G}\operatorname{ord}_\ell
 F^\varepsilon[\gamma\infty,\infty]=0.
\]
Applying the period comparison method in the proof of
Proposition~\ref{prop:boundary-depth-neron-period} to either sign and using
a prime-to-$\ell$ isogeny from the optimal quotient to $E$, we obtain
(see also \cite[Proposition~(3.1), Remark~(3.4)]{GreenbergVatsal})
\[
 \frac{\Omega_{f_E}^\varepsilon}{\Omega_E^\varepsilon}
 \in\mathbb Z_\ell^\times.
\]
Hence the symbol $F_E^\varepsilon$ is $\mathbb Z_\ell$-valued, and 
the image of $c_{F_E^\varepsilon}$ contains an $\ell$-adic unit. Therefore

\[
 D_{F_E^\varepsilon,k}=\mathbb Z/\ell^k\mathbb Z
 \qquad(k\ge1).
\]
\end{proof}

Combining the surjectivity of the reduced maps in Lemma~\ref{lem:mr-integral-periods}
with Theorem~\ref{thm:mr-prime-power} gives the following prime-power
case of the Mazur--Rubin conjecture.

\begin{cor}
\label{cor:mr-prime-power-classical}
Let $E/\mathbb Q$ be an elliptic curve of conductor $N$, and let $\ell$
be an odd prime at which $E$ has good ordinary reduction. Fix a prime $p$.
Assume that $E[\ell]$ is irreducible and that
Conjecture~\ref{conj:cusp-equidistribution-restated} holds for $r=1$. 
Then, for every integer $k\ge1$, $\varepsilon\in\{+,-\}$,
and $b\in\mathbb Z/\ell^k\mathbb Z$,
\begin{equation}\label{eq:mr-prime-power-classical}
 \lim_{n\to\infty}
 \frac{\#\{x\in\Sigma_{p^n}:
 m_E^\varepsilon(x)\equiv b\pmod{\ell^k}\}}{\varphi(p^n)}
 =\frac1{\ell^k}.
\end{equation}
\end{cor}

\begin{proof}
Apply Theorem~\ref{thm:mr-prime-power} with $A=\mathbb Z_\ell$
 and $\Phi_1=F_E^\varepsilon$, using
Lemma~\ref{lem:mr-integral-periods} and the identity
$F_E^\varepsilon[x,\infty]=m_E^\varepsilon(x)$.
\end{proof}

For $k=1$, this is just Conjecture~\ref{conj:mazur-rubin-residual}
restricted to the sequence $q=p^n$.

\begin{remark}
The joint case of
Conjecture~\ref{conj:cusp-equidistribution-restated}
likewise implies joint equidistribution of residual
modular-symbol values in several directions.

An analogous cusp equidistribution statement for arbitrary
denominators $q$ would imply
Conjecture~\ref{conj:mazur-rubin-residual} for odd $\ell$.
\end{remark}

\subsection{Joint cusp coverage and homology generation}
\label{sec:sun-homology-generation}

In this subsection we study the generation of integral homology by
modular symbols with prime-power denominators. As in
Section~\ref{sec:mazur-rubin}, we identify reduced symbol values with
labels in a finite cusp cover. Assuming joint cusp coverage, we obtain
joint homology generation (Theorem~\ref{thm:sun-joint-homology}).
The single-coordinate coverage theorem also implies the unconditional
homology generation result in Theorem~\ref{thm:single-homology}.

\subsubsection{Main results}
\label{sec:homology-main-results}
Let $N\ge1$, and let $p$ and $\ell$ be primes with $p\nmid N$. Put
\[
 G=\Gamma_0(N),\qquad H=H_1(X_0(N),\mathbb Z),\qquad B=H/\ell H.
\]
For cusps $a,b$ in the same $G$-orbit, let $\{a,b\}\in H$ denote
the class of the projected path oriented from $a$ to $b$.
The quotient description of the compact modular curve gives the
surjective homomorphism
\[
 c_H:G\longrightarrow H,\qquad
 \gamma\longmapsto\{0,\gamma(0)\},
\]
and we set $\Gamma'=\ker(c_H\bmod\ell)$. Let $\Gamma$ be the congruence
closure of $\Gamma'$. The homomorphism $c_H$ kills every cusp stabilizer:
a loop around a cusp becomes null-homologous after compactification.
Since $\Gamma'\triangleleft G$, its congruence closure $\Gamma$ is also
normal in $G$. Thus $\Gamma'\triangleleft\Gamma$, and the quotient
$\Gamma'\backslash\Gamma$ is a subgroup of $B$.

Joint cusp coverage yields the following result toward
Sun's conjecture \cite[Conjecture~8]{Sun2007}.

\begin{thm}\label{thm:sun-joint-homology}
Suppose that $\ell\nmid\varphi(N)$ and that
Conjecture~\ref{conj:joint-cusp-coverage} holds for a complete
set of representatives $\alpha_1,\ldots,\alpha_r$ of
$(\mathbb Z_p^\times)_{\mathrm{tors}}/\{\pm1\}$. Then, for all
sufficiently large $n$, the tuples
\[
 \left(\{0,\alpha_i u/p^n\}\right)_{i=1}^r,
 \qquad u\in(\mathbb Z/p^n\mathbb Z)^\times,
\]
generate $H^r\otimes_{\mathbb Z}\mathbb Z_\ell$. Here each numerator
$\alpha_i u$ is read modulo $p^n$.
\end{thm}

In a single coordinate, Theorem~\ref{thm:cusp-single-restated}
yields the following unconditional homology generation result.

\begin{thm}\label{thm:single-homology}
Suppose that $\ell\nmid\varphi(N)$. For all sufficiently large $n$,
the symbols $\{0,u/p^n\}$ with
$u\in(\mathbb Z/p^n\mathbb Z)^\times$ generate
$H\otimes_{\mathbb Z}\mathbb Z_\ell$.
\end{thm}

\subsubsection{Proof of the main results}
\label{sec:homology-proofs}
\begin{proof}[Proof of Theorems~\ref{thm:sun-joint-homology} and~\ref{thm:single-homology}]
We first show that $\Gamma=\Gamma_0(N)$.
Let $Q$ be an
abelian congruence quotient of $\Gamma_0(N)$ whose quotient map kills every cusp
stabilizer. Choose a multiple $M$ of $N$ such that the quotient map
factors through reduction modulo $M$. By the Chinese remainder
theorem, vanishing on the stabilizers at $\infty$ and $0$ implies that the quotient map kills every
local upper unipotent and every local lower unipotent whose lower
entry is divisible by the local part of $N$. At primes not dividing
$N$, these unipotents generate the full local factor. At a prime
$q\mid N$, any matrix in the local factor has a unit in its upper
left entry and is a product of a lower unipotent, a diagonal matrix,
and an upper unipotent. Writing $U(x)$ and $V(x)$ for the upper and
lower unipotents with off-diagonal entry $x$, respectively, the identity
\[
 U(1)V(t)=V\bigl(t/(1+t)\bigr)
 \operatorname{diag}(1+t,(1+t)^{-1})U\bigl(1/(1+t)\bigr)
 \qquad (t\equiv0\bmod q^{\operatorname{ord}_q(N)})
\]
shows that the diagonal principal units at the local level of $N$ also
map to the identity in $Q$. Consequently, the quotient map factors through the lower
right entry modulo $N$, and $Q$ has order dividing $\varphi(N)$. The quotient
$\Gamma\backslash\Gamma_0(N)$ is a quotient of $B$, so it is trivial
under the hypothesis $\ell\nmid\varphi(N)$.

Since $p\nmid N$, every $b/p^n$ with $p\nmid b$ represents a cusp
in the $\Gamma_0(N)$-orbit of $0$. With $0$ as the base cusp, its label
for the cover defined by $\Gamma'$ is $\{0,b/p^n\}\bmod\ell$ in $B$.
Translation by $1$ lies in $\ker c_H$, so the homology class is
independent of the representative of $b\bmod p^n$.
We apply cusp coverage with level $N$, $s=1$, and $u_0=1$;
these choices are permitted since $p\nmid N$.
For the joint assertion, ratios of distinct $\alpha_i$ are irrational,
since the only rational roots of unity are $\pm1$. Joint cusp
surjectivity therefore implies that the tuples of labels exhaust $B^r$ for all
sufficiently large $n$. For the single-coordinate assertion,
Theorem~\ref{thm:cusp-single-restated} with $\alpha_1=1$ shows that the
labels exhaust $B$, without a conjectural assumption.
For $p=2$, the group $(\mathbb Z_2^\times)_{\mathrm{tors}}/\{\pm1\}$
is trivial, so the joint assertion reduces to this single-coordinate case.
In each case,
the $\mathbb Z_\ell$-span of the displayed classes therefore surjects
onto the reduction modulo $\ell$ of the finite free target module.
Nakayama's lemma gives the asserted generation over $\mathbb Z_\ell$.
\end{proof}

\begingroup
\renewcommand{\addcontentsline}[3]{}
\subsection*{Acknowledgements}
The authors are grateful to Ye Tian, Ashay Burungale and Junwon Lee for their continuous encouragement and numerous helpful discussions.

During the preparation of this paper, W.H. was partially supported  by the NSFC grant
No. 12501019.

\subsection*{Use of AI tools} ChatGPT was used for exploratory computations, editing and reorganization. The authors are responsible for the mathematical arguments and the final text.
\par
\endgroup

\end{document}